\documentclass{amsart}[12pt]

\usepackage{amsfonts,amssymb,amsmath,amsthm}
\usepackage{amsaddr}

\usepackage{graphicx}
\usepackage{epstopdf}
\usepackage{caption}
\usepackage{subcaption}
\usepackage{color}
\usepackage{marginnote}
\usepackage{float}
\usepackage{mathtools}
\usepackage[pdfpagelabels]{hyperref}

\newtheorem{thm}{Theorem}[section]
\newtheorem{defi}{Definition}[section]

\newtheorem{lem}{Lemma}[section]
\newtheorem{cor}{Corollary}[section]
\newtheorem{rem}{Remark}[section]

\newcommand{\beg}{\begin}
\newcommand{\bea}{\beg{eqnarray}}
\newcommand{\eea}{\end{eqnarray}}

\def\lb{\label}

\newcommand{\Sp}{\mathrm{Sp}}

\newcommand{\ga}{\gamma}

\newcommand{\lmd}{\lambda}

\newcommand{\vr}{\varrho}

\newcommand{\I}{\mathcal{I}}

\newcommand{\lan}{\langle}
\newcommand{\ran}{\rangle}

\begin{document}

\title[Morse Index for homographic solutions]
{Morse indices of homographic solutions
in the Newtonian $N$-body problem}

\author{Xijun Hu$^{1}$ \quad
Yuwei Ou$^{1}$ \quad
Guowei Yu$^{2}$ \quad
Chang Zhang$^{1}$}

\address{
$^{1}$ School of Mathematics, Shandong University,
Jinan, Shandong, People's Republic of China\\
$^{2}$ Chern Institute of Mathematics and LPMC,
Nankai University, Tianjin, People's Republic of China
}

\email{xjhu@sdu.edu.cn}
\email{ywou@sdu.edu.cn}
\email{yugw@nankai.edu.cn}
\email{czhang@mail.sdu.edu.cn}

\date{}

\begin{abstract}
For a given planar central configuration of the Newtonian
$N$-body problem, we study the Morse indices of the corresponding
homographic solutions. In the parabolic and hyperbolic cases, we use blow-up
transformations to obtain Sturm-Liouville operators on the
real line. For hyperbolic solutions of eccentricity $e>1$,
we compute the Morse indices of the scalar operators associated
with the normal variations and obtain the limits of the
degeneracy curves as $e\to1^+$.
By the Meyer and Schmidt \cite{MS05}, the planar linearized system
with fixed center of mass splits into the Kepler part and
the essential part. We prove that the Kepler part has Morse
index zero for every eccentricity. Moreover, we give a
sufficient condition under which the Morse index of the
essential part is zero for all $e\geq0$.
As applications, we consider the Lagrange configurations,
the equal mass square and the regular $(1+3)$-gon.
\end{abstract}

\maketitle

\bigskip

\noindent{\bf AMS Subject Classification:}  70F10, 70F16, 53D12, 34B24, 37J46

\bigskip

\noindent{\bf KeyWords:} homographic solutions, central configurations, Sturm-Liouville operators, Morse index, Maslov index, hyperbolic solution, parabolic solution.

\tableofcontents

\section{Introduction and main results}

Consider the Newtonian $N$-body problem in $\mathbb R^3$. Let $m_i>0$
and $q_i\in\mathbb R^3$ be the mass and the position of the $i$th body,
respectively. The equations of motion are
\begin{equation}\label{1.1}
 m_i\ddot q_i=\frac{\partial U}{\partial q_i}(q),\qquad i=1,\ldots,N,
\end{equation}
where $q=(q_1,\ldots,q_N)$ and
\[
 U(q)=\sum_{1\le i<j\le N}\frac{m_i m_j}{|q_i-q_j|}
\]
is the negative of the potential energy. We always fix the center of
mass at the origin. Let
\[
 \mathbb E=\Bigl\{q\in(\mathbb R^3)^N:\sum_{i=1}^N m_iq_i=0\Bigr\},
 \qquad \mathbb E^*=\mathbb E\setminus\Delta,
\]
where $\Delta=\{q:q_i=q_j\text{ for some }i\ne j\}$ is the collision set.
Denote by $I(q)=\sum_{i=1}^N m_i|q_i|^2$ the moment of inertia.

A \textbf{central configuration (CC)} is a solution $a\in\mathbb E^*$ of
\begin{equation}\label{1.2}
 \frac{\partial U}{\partial q_i}(a)=-\lambda m_i a_i,\qquad i=1,\ldots,N,
\end{equation}
for some constant $\lambda$. By the homogeneity of $U$, we have
$\lambda=U(a)/I(a)$. The normalized central configurations are
the critical points of $U$ restricted to
$\mathcal E=\{q\in\mathbb E^*:I(q)=1\}$.

It is well known that a planar central configuration of the
Newtonian $N$-body problem gives rise to a family of homographic
solutions. In such a solution, each particle moves on a Keplerian orbit while the totality of the particles undergoes a homographic motion. More precisely, let $a\in\mathcal E$ be a planar central
configuration. Without loss of generality we assume that
the points $a_i$ lie in the $xy$-plane. The corresponding
 \textbf{homographic solutions} of \eqref{1.1} are of the form
\[
 q_i(t)=r(t)\tilde R(\theta(t))a_i,\qquad i=1,\ldots,N,
\]
where
\[
 \tilde R(\theta)=\operatorname{diag}(R(\theta),1),\qquad
 R(\theta)=\begin{pmatrix}
  \cos\theta & -\sin\theta\\
  \sin\theta &  \cos\theta
 \end{pmatrix}.
\]
In fact, substituting the above expression into \eqref{1.1} and using
\eqref{1.2}, we obtain the Kepler problem
\begin{equation}\label{kepler}
 \ddot r=\frac{\mathcal J^2}{r^3}-\frac{\lambda}{r^2},\qquad
 r^2\dot\theta=\mathcal J,
\end{equation}
where $\mathcal J$ is the angular momentum. In this paper we assume
$\mathcal J>0$. Taking the true anomaly $\theta$ as the independent
variable, we have
\[
 r=\frac{\mathfrak p}{1+e\cos\theta},\qquad
 \mathfrak p=\frac{\mathcal J^2}{\lambda},\qquad
 e=\sqrt{1+\frac{2H\mathcal J^2}{\lambda^2}},
\]
where $H=\frac12\sum_{i=1}^N m_i|\dot q_i|^2-U(q)$ is the energy.

For $e=0$ the motion is circular and is usually called a relative
equilibrium (\textbf{RE}). Following Meyer and Schmidt \cite{MS05}, we call
the solution with $0<e<1$ an elliptic relative equilibrium (\textbf{ERE}).
For $e=1$ and $e>1$, we call it a parabolic relative equilibrium (\textbf{PRE})
and a hyperbolic relative equilibrium (\textbf{HRE}), respectively. In the last
two cases the solution is defined on $\mathbb R$ and
$r(t)\to+\infty$ as $t\to\pm\infty$. More precisely,
\[
 \lim_{t\to\pm\infty}\theta(t)=
 \begin{cases}
  \pm\pi,& e=1,\\
  \pm\theta^*(e),&e>1,
 \end{cases}
 \qquad \theta^*(e)=\arccos(-1/e).
\]

The Morse indices of RE and ERE have been studied in connection with
their linear stability. We refer to Hu and Sun \cite{Husun2009} for RE,
and to Hu, Long and Sun \cite{HLS14} and Zhou and Long \cite{zhou2017maslov} for the elliptic Lagrange and Euler solutions,
respectively. Hu and Ou \cite{huou2016collision} introduced the collision
index to study the linear stability of ERE as $e\to1^-$.

Both PRE and HRE are doubly asymptotic solutions in the sense of
Hu, Ou and Yu \cite{HOY21}. Let $\lambda_1(a)$ be the smallest
eigenvalue of $D^2(U|_{\mathcal E})(a)$ with respect to the mass inner
product $\langle x,y\rangle_M=\sum_{i=1}^N m_i x_i\cdot y_i$.
Since $q(t)/r(t)$ tends to a rotation of $a$ as $t\to\pm\infty$,
it follows from \cite[Theorem 1.1]{HOY21} that the Morse index of
an HRE is finite for each $e>1$, whereas that of the PRE is infinite if $\lambda_1(a)<-\frac18 U(a).$

Hu, Ou and Yu \cite[Theorem 1.2]{HOY21} also computed the Morse
indices of homothetic solutions $q(t)=r(t)a$, for which the angular
momentum vanishes. In particular, if $\lambda_1(a)\ge-U(a)/8$, any
such solution with nonnegative energy has Morse index zero.

In this paper we study the Morse indices of homographic solutions
with nonzero angular momentum, in particular those of PRE and HRE.

Let us first recall the definition of the Morse index. For any finite
interval $[t_1,t_2]$, the Lagrangian action functional is given by
\[
 \mathcal A(q;t_1,t_2)=\int_{t_1}^{t_2}
 \left(\frac12\sum_{i=1}^N m_i|\dot q_i|^2+U(q)\right)dt.
\]
For a solution $q$ of \eqref{1.1}, denote by $m^-(q;t_1,t_2)$ the
maximal dimension of a subspace of $H^1_0([t_1,t_2],\mathbb E)$ on
which $d^2\mathcal A(q;t_1,t_2)$ is negative definite.

\begin{defi}[{\cite[Definition 1.3]{HOY21}}]\label{def morse index}
Let $q$ be a PRE or an HRE. We define its Morse index by
\[
 m^-(q)=\lim_{j\to\infty}m^-(q;t_j^-,t_j^+),
 \qquad t_j^-<t_j^+,\quad t_j^\pm\to\pm\infty.
\]
\end{defi}

The Morse index $m^-(q)$ is well defined and independent of the
choice of the sequences $\{t_j^\pm\}$ (see \cite[Remark 1.2]{HOY21}).

Let $\gamma(t,t_1)$ be the fundamental
solution of the linearized Hamiltonian system along $(p(t),q(t))$,
where $p_i=m_i\dot q_i$ and $\gamma(t_1,t_1)=I_{6N-6}$.
By the Morse index theorem \cite{HS09}, we have
\begin{equation}\label{eq:intro-dirichlet}
 m^-(q;t_1,t_2)+(3N-3)
 =\mu\bigl(V_d,\gamma(t,t_1)V_d\,;[t_1,t_2]\bigr),
\end{equation}
where $V_d=\mathbb R^{3N-3}\times\{0\}$ is the Dirichlet subspace
and $\mu$ denotes the Maslov index (see Appendix \ref{sec:app-Maslov}).

Let $\hat{\mathcal E}=\mathcal E\cap(\mathbb R^2\times\{0\})^N$.
Then a planar central configuration $a\in\hat{\mathcal E}$ is also
a critical point of $U|_{\hat{\mathcal E}}$.

\begin{defi}\label{morse CC}
The \emph{planar Morse index} of $a$, denoted by $\mathcal M(a)$, is
the Morse index of $U|_{\hat{\mathcal E}}$ at $a$, that is,
\[
 \mathcal M(a):=m\bigl(D^2(U|_{\hat{\mathcal E}})(a)\bigr),
\]
where $m$ denotes the number of negative eigenvalues counted with
multiplicity. A planar central configuration $a$ is said to be
\emph{minimal} if $\mathcal M(a)=0$.
\end{defi}

We denote the planar and spatial parts of the linearized
system along $q(t)$ by PLCC and SLCC, respectively. Following Meyer
and Schmidt \cite{MS05} and Hu, Ou and Tang \cite{HOT}, we write the
corresponding Sturm--Liouville operators in terms of the true anomaly
$\theta$ as
\begin{equation}\label{eq:intro-lcc}
 \begin{aligned}
  \mathfrak A(\mathcal R_{\mathcal P},e)
  &=-\frac{d^2}{d\theta^2}I_{2N}-2\mathbb J\frac{d}{d\theta}
        +\frac{\mathcal R_{\mathcal P}}{1+e\cos\theta},\\
  \mathcal A(\mathcal R_{\mathcal S},e)
  &=-\frac{d^2}{d\theta^2}I_N-I_N
        +\frac{\mathcal R_{\mathcal S}}{1+e\cos\theta}.
 \end{aligned}
\end{equation}
Here $\mathbb J=\operatorname{diag}(J_2,\ldots,J_2)$ with $J_2=\left(\begin{smallmatrix}0&-1\\1&0\end{smallmatrix}\right)$.
As we shall see in Section \ref{sec-homographic}, the PLCC splits into the center of mass,
Kepler and essential parts, with
\[
 \mathcal R_{\mathcal P}=\operatorname{diag}(\mathcal R_c,\mathcal R_k,\mathcal R_{ess}),
 \qquad \mathcal R_c=I_2,\quad \mathcal R_k=\operatorname{diag}(3,0).
\]
Here $\mathcal R_{ess}$ is a symmetric
$(2N-4)\times(2N-4)$ matrix, and $\mathcal M(a)=m(\mathcal R_{ess})$.

By Lemma \ref{spatial sub system}, the spatial system splits into $N$ subsystems,
each equivalent to a \textbf{sta-Hill equation} of the form
\[
 \mathcal A_{\beta,e}x=0,\qquad
 \mathcal A_{\beta,e}=-\frac{d^2}{d\theta^2}-1+
                 \frac{\beta}{1+e\cos\theta},
\]
where $\beta$ is the corresponding eigenvalue of $\mathcal R_{\mathcal S}$.

Since the center of mass is fixed, we omit the block $\mathcal R_c$
and the equation corresponding to the vertical translation $(\beta=1)$.
Denote the remaining eigenvalues of $\mathcal R_{\mathcal S}$ by
$\beta_1,\ldots,\beta_{N-1}$, counted with multiplicity.

For RE and ERE, we consider periodic boundary conditions on $[0,2\pi]$.
For PRE and HRE, the coefficients in \eqref{eq:intro-lcc} are singular at
$\theta=\pm\pi$ and $\theta=\pm\theta^*(e)$, respectively. To deal with these singularities, we introduce the blow-up transformations, which are slight modifications of the McGehee and hyperbolic McGehee
transformations in \cite[Sections 2.2 and 2.3]{HOY21}.
The corresponding time rescalings are given by
\[
 d\theta=\sqrt{1+\cos\theta}\,d\tau_1\quad(e=1),\qquad
 d\theta=(1+e\cos\theta)\,d\tau_2\quad(e>1).
\]
Then $\tau_1\to\pm\infty$ as $\theta\to\pm\pi$,
and $\tau_2\to\pm\infty$ as $\theta\to\pm\theta^*(e)$.

Let $\mathfrak R(\theta)=\operatorname{diag}(R(\theta),\ldots,R(\theta))$.
For $e=1$, the transformed operators are
\begin{equation}\label{eq:intro-parabolic}
 \medmuskip=3mu \thickmuskip=4mu
 \begin{aligned}
 \mathcal A^p(\mathcal R_{\mathcal P})
 &=\left(-\frac{d^2}{d\tau_1^2}+\frac18-\frac{15}{16}q(\tau_1)^2\right)I_{2N}
 +\mathfrak R(\theta(\tau_1))\mathcal R_{\mathcal P}
             \mathfrak R^T(\theta(\tau_1)),\\
 \mathcal A^p_\beta&=-\frac{d^2}{d\tau_1^2}
 +\frac18-\frac{15}{16}q(\tau_1)^2+\beta,
 \end{aligned}
\end{equation}
where $q(\tau_1)=\sqrt 2/\cosh(\sqrt 2\,\tau_1/2)$. For $e>1$, we obtain
\begin{equation}\label{eq:intro-hyperbolic}
 \medmuskip=3mu \thickmuskip=4mu
 \begin{aligned}
 \mathcal A^h(\mathcal R_{\mathcal P})
 &=\left(-\frac{d^2}{d\tau_2^2}+\frac{e^2-1}{4}-\frac34 q_e(\tau_2)^2\right)I_{2N}
 +q_e(\tau_2)\mathfrak R(\theta(\tau_2))\mathcal R_{\mathcal P}
                 \mathfrak R^T(\theta(\tau_2)),\\
 \mathcal A^h_{\beta,e}&=-\frac{d^2}{d\tau_2^2}
 +\frac{e^2-1}{4}-\frac34 q_e(\tau_2)^2+q_e(\tau_2)\beta,
 \end{aligned}
\end{equation}
where $q_e(\tau_2)=(e^2-1)/(e\cosh(\sqrt{e^2-1}\,\tau_2)-1)$.
In both cases $\theta(0)=0$. The planar operators are self-adjoint on
$L^2(\mathbb R,\mathbb R^{2N})$ with domain $W^{2,2}(\mathbb R,\mathbb R^{2N})$,
and the scalar operators are self-adjoint on $L^2(\mathbb R)$ with
domain $W^{2,2}(\mathbb R)$.

Let $\mathcal A$ be a Sturm--Liouville operator on $\mathbb R$ and
$z'=JBz$ the associated Hamiltonian system. Denote by
$\mathcal M_\infty(\mathcal A)$ the limit of the Dirichlet indices on
finite intervals and by $\mu_\infty(B)$ the asymptotic Maslov index of
the unstable subspaces relative to the Dirichlet subspace.
Under assumptions (L1) and (L2) of Section 5, \mbox{Theorem \ref{index thm 1} gives}
\begin{equation}\label{eq:intro-maslov}
 m(\mathcal A)=\mathcal M_\infty(\mathcal A)=\mu_\infty(B).
\end{equation}
The proof uses properties of the Maslov index and the Morse index
formula of Yang and Xing \cite[Theorem 1.2]{YX25}. Ou and Zhang \cite[Theorem 1.1]{oz26} showed that, under (L1), the formula still holds if $JB(\pm\infty)$ are hyperbolic. The operators in \eqref{eq:intro-hyperbolic} satisfy (L1) and (L2).
For the operators in \eqref{eq:intro-parabolic}, these conditions hold if
$\mathcal R_{\mathcal P}+\frac18I_{2N}>0$ and $\beta>-\frac18$,
respectively.

\begin{figure}[htbp]
 \centering
 \captionsetup{width=0.92\linewidth}
 \includegraphics[width=0.98\linewidth]{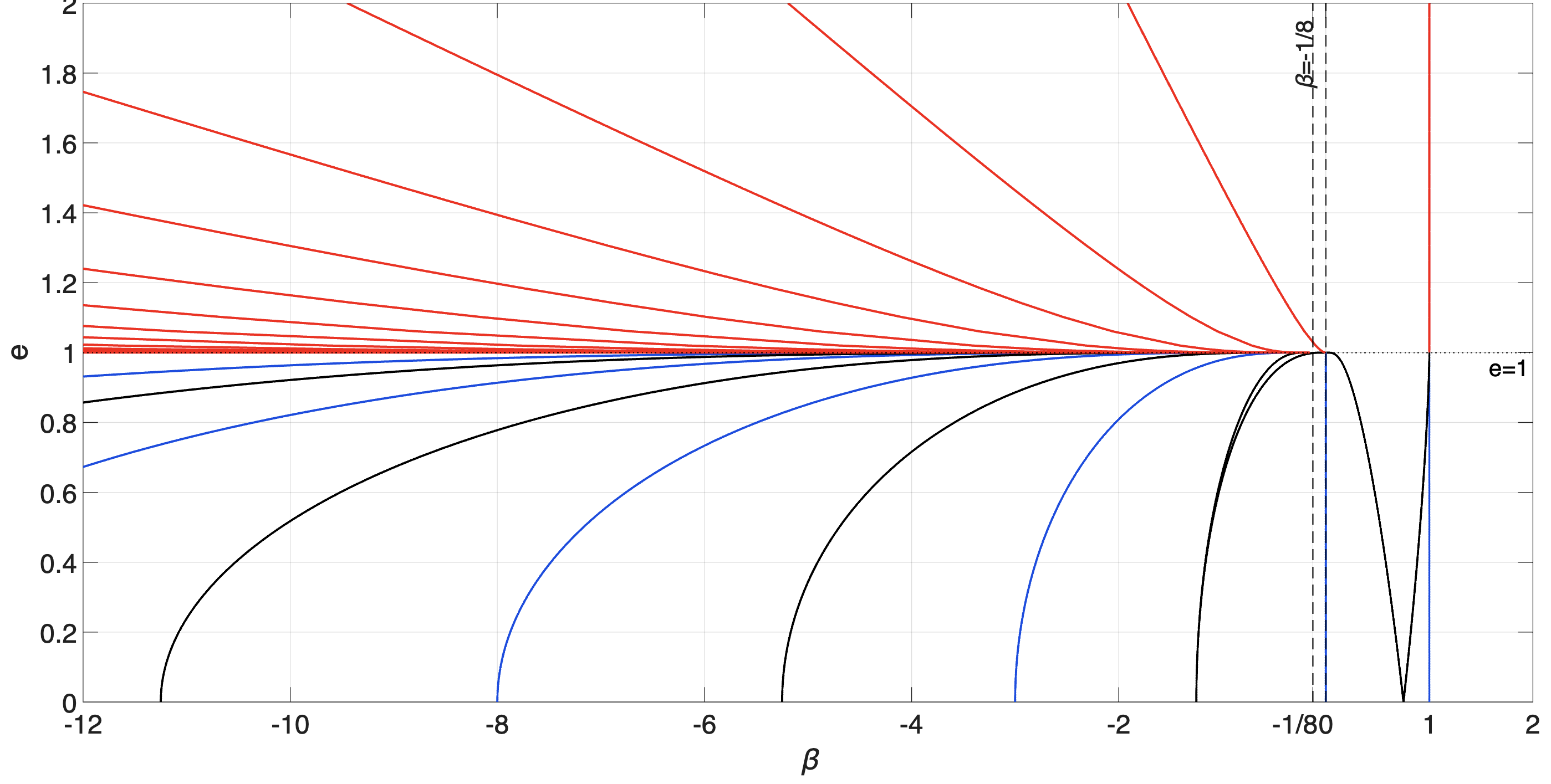}
 \caption{Degeneracy curves of the sta-Hill operator. For $0\le e<1$,
 the black and blue curves correspond to the eigenvalues $-1$ and $1$
 of the monodromy matrix, respectively. For $e>1$, the red curves are
 $\beta=\beta_j(e)$ in Theorem \ref{thm:intro-hyperbolic}.}
 \label{picture of dege-curves}
\end{figure}

The transformations in Section 4 preserve the Maslov index on
corresponding finite intervals. Under the above assumptions, by \eqref{eq:intro-dirichlet}
and the additivity of the Maslov index, we obtain the following
decomposition of the Morse index for PRE and HRE.
\begin{equation}\label{eq:intro-sum}
 m^-(q)=
 \begin{cases}
 m(\mathcal A^p(\mathcal R_k))+
 m(\mathcal A^p(\mathcal R_{ess}))
 +\displaystyle\sum_{j=1}^{N-1}m(\mathcal A^p_{\beta_j}),&e=1,\\[5pt]
 m(\mathcal A^h(\mathcal R_k))+
 m(\mathcal A^h(\mathcal R_{ess}))
 +\displaystyle\sum_{j=1}^{N-1}m(\mathcal A^h_{\beta_j,e}),&e>1.
 \end{cases}
\end{equation}
We first consider the spatial part. By \eqref{eq:intro-sum},
it suffices to study the Morse indices of the sta-Hill operators.
The sta-Hill equation also arises in the spatial anisotropic Kepler
problem \cite{HOQ26spatialkepler}, the Gutzwiller-type anisotropic
Kepler problem \cite{HOQY26gutzwiller} and the spatial isosceles
three-body problem \cite{2026ech,2025isosceles}.
Hu, Ou and Tang \cite{HOT} studied this operators for $0\le e<1$
and computed $m(\mathcal A^p_\beta)$ for $e=1$.
In particular, $m(\mathcal A^p_\beta)=2$ for $-1/8\le\beta<0$
and $m(\mathcal A^p_\beta)=+\infty$ for $\beta<-1/8$.
For $e>1$, $m(\mathcal A^h_{\beta,e})$ is finite for every
$\beta\in\mathbb R$. We have the following result
(see Figure \ref{picture of dege-curves}).

\begin{thm}\label{thm:intro-hyperbolic}\label{spatial main thm}
There exist real-analytic functions $\beta_j:(1,+\infty)\to\mathbb R$,
$j=0,1,\ldots$, such that for each $e>1$,
\[
 1=\beta_0(e)>\beta_1(e)>\beta_2(e)>\cdots,\qquad
 \lim_{j\to\infty}\beta_j(e)=-\infty.
\]
The operator $\mathcal A^h_{\beta,e}$ is degenerate if and only if
$\beta=\beta_j(e)$ for some $j$. Moreover,
$\dim\ker\mathcal A^h_{\beta_j(e),e}=1$ and
\[
 m(\mathcal A^h_{\beta,e})=
 \begin{cases}
  0,&\beta\ge1,\\
  j,&\beta_j(e)\le\beta<\beta_{j-1}(e),\quad j\ge1.
 \end{cases}
\]
As $e\to1^+$, we have
\[
 \lim_{e\to1^+}\beta_1(e)=0,\qquad
 \lim_{e\to1^+}\beta_j(e)=-\frac18,\quad j\ge2,
\]
and
\[
 \lim_{e\to1^+}m(\mathcal A^h_{\beta,e})=
 \begin{cases}
  2,&-\frac18<\beta<0,\\
  +\infty,&\beta<-\frac18.
 \end{cases}
\]
\end{thm}

It follows from \eqref{eq:intro-sum} and Theorem \ref{thm:intro-hyperbolic}
that if $\mathcal R_{\mathcal S}$ has an eigenvalue less than $-1/8$,
then the Morse index of the HRE generated by $a$ tends to infinity
as $e\to1^+$.

If $a$ is noncollinear, then $\mathcal R_{\mathcal S}$ has at least
two zero eigenvalues by Lemma \ref{spatial sub system eigen}. Since $m(\mathcal A^p_0)=
m(\mathcal A^h_{0,e})=1$ for $e>1$ (see Theorem \ref{par-beta=1} and Lemma \ref{hyp-beta=1}),
we obtain from \eqref{eq:intro-sum} that
$m^-(q)\ge2$ for both PRE and HRE.

We now turn to the planar part. For convenience of notation, let
$m(\mathcal A(\mathcal R_k,e))$
and $m(\mathcal A(\mathcal R_{ess},e))$ denote the Morse indices of the
Kepler and essential blocks in \eqref{eq:intro-lcc} for $0\le e<1$,
in \eqref{eq:intro-parabolic} for $e=1$ and in
\eqref{eq:intro-hyperbolic} for $e>1$.

\begin{thm}\label{thm 2}\label{thm:intro-kepler}
The Morse index of every circular, elliptic, parabolic or hyperbolic
solution of the planar Kepler problem is zero. More precisely,
\[
 m(\mathcal A(\mathcal R_k,e))=0,\qquad \forall\,e\ge0,
\]
where $\mathcal R_k=\operatorname{diag}(3,0)$.
\end{thm}

\begin{rem}
The case $0\le e<1$ was proved by Hu, Long and Sun \cite{HLS14}.
We prove the parabolic and hyperbolic cases in Section 7.1.
\end{rem}

Thus the planar Morse index is determined by the essential
part. In the circular case, we study the relationship
between the planar Morse indices of a relative equilibrium
and the corresponding central configuration. By Theorem \ref{RE morse index}, we have
\[
 \mathcal M(a)=m(\mathcal R_{ess})\le
 m(\mathfrak A(\mathcal R_{ess},0))
 =m(\mathcal A(\mathcal R_{ess},0)).
\]
We ask whether the planar Morse index of the corresponding RE is zero if $a$ is a minimal central configuration.

The regular $(1+3)$-gon gives a negative answer. It consists of three
unit masses at the vertices of an equilateral triangle and a central
mass $m_c$. By Theorem \ref{(1+3) e=0}, if
\[
 \frac{729+352\sqrt3}{4317}<m_c\le\frac{81+64\sqrt3}{249},
\]
then $\mathcal M(a)=0$, while $m(\mathfrak A(\mathcal R_{ess},0))=2$.
By lower semicontinuity, the planar Morse index of the ERE is at least
two for all sufficiently small $e>0$. The numerical results in Figure \ref{the (1+3)-gon}
suggest that a minimal central configuration may also give rise to PRE
and HRE with positive planar Morse index.

To give a sufficient condition under which the planar Morse index
is zero for all $e\ge0$, we recall the following definition of
Hu and Ou \cite{huou2016collision}.

\begin{defi}\label{def:intro-strong}
We call a planar central configuration $a$ a \emph{strong minimizer}
if $\lambda_{\min}(\mathcal R_{ess})>1$, where $\lambda_{\min}$
denotes the smallest eigenvalue.
\end{defi}

\begin{thm}\label{thm 3}\label{thm:intro-comparison}\label{smk}
Let $a$ be a planar central configuration with $N\ge3$.
If there exist $\lambda\in[0,1]$ and planar rotations
$R_j=R(\theta_j)$ with constant angles $\theta_j$, $1\le j\le N-2$,
such that
\[
 \mathcal R_{ess}\ge \lambda\bigoplus_{j=1}^{N-2}
 (R_j\mathcal R_k R_j^T)+(1-\lambda)I_{2N-4},
\]
then $m(\mathcal A(\mathcal R_{ess},e))=0$ for every $e\ge0$.
In particular, the planar Morse index of any RE, ERE, PRE or HRE
generated by a strong minimizer is zero.
\end{thm}

Theorem \ref{thm:intro-comparison} applies to the Lagrange central
configurations, the square with four equal masses and the regular
$(1+3)$-gon with $0<m_c\le m_*$, where $m_*\approx0.2449847$.
In the Lagrange case, $\beta_1=\beta_2=0$. It follows from
\eqref{eq:intro-sum} that both PRE and HRE have Morse index zero in
the plane and two in space.

The paper is organized as follows. In Section \ref{sec-homographic} we decompose the linearized system along a homographic solution. In Section 3 we study RE and ERE and compare the Morse indices of a central configuration
and its RE. In Sections 4 and 5 we introduce the blow-up transformations
and prove the Morse index theorem on the real line, respectively.
We prove Theorem \ref{thm:intro-hyperbolic} in Section \ref{index s p} and
Theorems \ref{thm:intro-kepler} and \ref{thm:intro-comparison} in Section \ref{index s plane}.

\section{The linearized system along a homographic solution}\label{sec-homographic}
Let $a\in\hat{\mathcal E}$ be a planar central configuration and let
$q(t)$ be a homographic solution generated by $a$, with
$q_i(t)=r(t)\tilde R(\theta(t))a_i$ for $i=1,\ldots,N$.
Before fixing the center of mass, the linearized Hamiltonian system has dimension $6N$. Following Hu, Ou and Tang \cite{HOT}, we decompose it into a $4N$ dimensional planar system and a $2N$ dimensional spatial system. We first recall the following
formula for a symplectic change of coordinates.

\begin{lem}(\cite[lemma 2.3]{HOY21}) \label{sym trans}
Let $R(\tau)$ be a path of symplectic matrices depending on $\tau$. If
$\xi'(\tau)=J B(\tau)\xi(\tau)$, then $\eta(\tau)=R(\tau)\xi(\tau)$ satisfies $\eta'(\tau)=J\Phi_R(B)(\tau)\eta(\tau)$, where
\[
\Phi_R(B)(\tau) := -JR'(\tau)R^{-1}(\tau) + R^{-T}(\tau)B(\tau)R^{-1}(\tau).
\]
In particular, when $R(\tau)$ is a constant matrix, $\Phi_R(B)(\tau) = R^{-T}B(\tau)R^{-1}.$
\end{lem}

\textbf{(I) Planar part:} 

Based on the work of Meyer and Schmidt in \cite{MS05}, we use some symplectic transformations and take the true anomaly as the independent variable. Let $x(t)=(p(t),q(t))^T$ be the homographic solution. Here $q, p$ denote the planar components of the position and momentum. Its linearized Hamiltonian system has fundamental solution $ \hat \gamma(t, t_1)$, satisfying
\begin{equation}\label{linear}
    \dot{\hat {\gamma}}(t, t_1) = J_{4N} \hat B(t)\hat\gamma(t, t_1), \quad  \hat\gamma(t_1, t_1) = I.
\end{equation}
where \[\hat B(t)=H''(x(t))=\begin{pmatrix} 
M^{-1} & 0 \\ 
0 & -D^2 U(q(t)) 
\end{pmatrix},\quad M=diag(m_1I_2,m_2I_2,\dots,m_NI_2). \]

Choose $A$ as in \cite{MS05}, with $\mathbb{J}A = A\mathbb{J}, A^\mathcal{T}MA = I_{2N}$ and let
$q=AX,p=A^{-\mathcal{T}}Y$. Set $\tilde{U}(X)=U(AX)$. In these coordinates, the linearized Hamiltonian system is
\[
\dot{\xi}(t) = J_{4N} \tilde{B}(t)\xi(t), \quad \tilde{B}(t) = \begin{pmatrix} I_{2N} & 0 \\ 0 & -D^2\tilde{U}(X(t)) \end{pmatrix},
\]
Let $\mathfrak{R}(\theta)=diag(R(\theta),\dots,R(\theta))$, $R(\theta)=cos(\theta)I_2+sin(\theta)J_2$. and set
\[
R(t) = \frac{1}{\sqrt{\mathcal{J}}} \begin{pmatrix} r(t)\mathfrak{R}(\theta(t))^T & -\dot{r}(t)\mathfrak{R}(\theta(t))^T \\ 0 & \frac{\mathcal{J}}{r(t)}\mathfrak{R}(\theta(t))^T \end{pmatrix}.
\]
Let $\eta(\theta) = R(t(\theta))\xi(t(\theta)), dt = \frac{r^2}{\mathcal{J}} \, d\theta$, by Lemma \ref{sym trans}, we have 
\[
\frac{d\eta}{d\theta} = J_{4N} B(\theta)\eta, \quad \text{where }B(\theta) = \frac{r(t(\theta))^2}{\mathcal{J}} \Phi_R(\tilde{B})(t(\theta)),
\]
Using $r = \frac{\mathfrak{p}}{1 + e \cos\theta},  \mathcal{J}^2 = \lambda\mathfrak{p}, \ddot{r} = \frac{\mathcal{J}^2}{r^3} - \frac{\lambda}{r^2}$, a direct calculation gives
\[
B(\theta) = \begin{pmatrix} I & -\mathbb{J} \\ \mathbb{J} & I - \frac{\mathcal{R}_\mathcal{P}}{1 + e \cos\theta} \end{pmatrix}, \quad \mathcal{R}_\mathcal{P} = I + \frac{1}{\lambda} A^T D^2 U(a) A.
\] 

We denote its fundamental solution by $\gamma(\theta)$, that is,

\bea \dot{\ga}(\theta)=J_{4N}B(\theta)\ga(\theta),  \quad  \ga(0)=I_{4N}, \label{ga3e}
\eea
For the above choice of $A$, the matrix $B(\theta)$ has the following decomposition, \[B(\theta)=B_{c}(\theta)\diamond B_{k}(\theta)\diamond B_{ess}(\theta)\] with
$$
B_{c}(\theta)=\left( \begin{array}{cccc} I_{2} & -\mathbb{J}_{1} \\
\mathbb{J}_{1} & I_{2}-\frac{\mathcal{R}_{c}}{1+e\cos\theta}
\end{array}\right),\ \  B_{k}(\theta)=\left( \begin{array}{cccc} I_{2} & -\mathbb{J}_{1} \\
\mathbb{J}_{1} & I_{2}-\frac{\mathcal{R}_{k}
}{1+e\cos\theta}
\end{array}\right),
$$ and
$$
B_{ess}(\theta)=\left( \begin{array}{cccc} I_{k} & -\mathbb{J}_{k/2} \\
\mathbb{J}_{k/2} & I_{k}-\frac{\mathcal{R}_{ess}
}{1+e\cos\theta}
\end{array}\right).
$$
we denote by $J_{2j}=\left( \begin{array}{cccc}0_j& -I_j \\
I_j & 0_j \end{array}\right)$, $\mathbb{J}_{k/2}=diag(J_2,\cdots,J_2)_{k\times k}$, the $\mathcal{R}_{ess}$ is determined by the central configuration $a$, $k=2N-4$ and
\bea \label{ess}
\mathcal{R}_{c}=I_{2},\ \ \mathcal{R}_{k}=\left( \begin{array}{cccc} 3 & 0 \\
0 & 0
\end{array}\right),\ \
\mathcal{R}_{ess}=I_{k}+\mathcal{D}_{ess},\ \ \label{hess}
\eea
with $\mathcal{D}_{ess}=\frac{1}{\lambda}A^\mathcal{T}D^2U(a)A\big|_{w\in\mathbb{R}^{k}}$ 
and  $\lambda=\frac{U(a)}{I(a)}$. In \cite{MS05}, $B_{c}(\theta)$  refers to the motion of center of masses in the motion plane of the homographic solution, $B_{k}(\theta)$ is the linear system of the planar Kepler solution which corresponds to the first integrals of the energy and the angular momentum, $B_{ess}(\theta)$ is the essential part in the planar. In the following section, 
we denote by $\gamma_{c}(\theta), \gamma_{k}(\theta)$ and $\gamma_{ess}(\theta)$ the fundamental solutions corresponding to system $B_{c}(\theta)$, $B_{k}(\theta)$ and $B_{ess}(\theta)$, respectively.

As mentioned in \cite{Husun2009}, $D^2 U|_{\hat{\mathcal{E}}}(a)$ has a trivial eigenvalue 0, which comes from the rotation invariant, and after modulo rotational symmetry, according to \cite{huou2016collision}, with respect to the mass matrix $M$ inner product $\langle x, y \rangle_M = x^T M y$, we have 
\begin{equation} \label{eq;Ress}
    \mathcal{R}_{ess} = \frac{1}{U(a)} A^{-1} D^2 U|_{\hat{\mathcal{E}}}(a) A \big|_{w \in \mathbb{R}^k}
\end{equation}
Hence, we have 
\bea
    \mathcal{M}(a)=m(\mathcal{R}_{ess})
\eea


\textbf{(II) Spatial part:} 

Similarly, as shown in \cite{HOT}, the fundamental solution $\gamma_S(\theta)$ of the spatial subsystem satisfies
\bea\label{spatial system}
    \dot{\gamma}_{\mathcal{S}}(\theta)=JB_{\mathcal{S}}(\theta)\gamma_{\mathcal{S}}(\theta),   \quad  \ga_{\mathcal{S}}(0)=I_{2N},
    \eea
    where
$$
B_{\mathcal{S}}(\theta)=\left(\begin{matrix}
		I_N&0\\0&I_N-\frac{\mathcal{R}_{\mathcal{S}}}{1+e\cos\theta}
	\end{matrix}
	\right).\label{decom B}
$$
Here $\mathcal{R}_{\mathcal{S}}$ is given as below and determined by the central configuration $a$, 
\begin{equation}
    \label{eq;R_S}    \mathcal{R}_{\mathcal{S}}=I_{N}+\mathcal{D}_{\mathcal{S}}, \quad D_{\mathcal{S}}=\frac{1}{\lambda}\tilde{M}^{-\frac{1}{2}}C(a)\tilde{M}^{-\frac{1}{2}}
\end{equation}
with  $\tilde{M}=diag(m_1,m_2,\dots,m_N)$ and
$C(a)=(v_{ik}(a))_{N\times N}$,
$$v_{kk}(a)=-\sum_{i\neq k}\frac{m_im_k }{||a_{i}-a_{k}||^{3}},\ \ v_{ik}(a)=\frac{m_im_k }{||a_{i}-a_{k}||^{3}}.$$
Moreover, for the spatial part, \cite{HOT} give us the following useful Lemmas,
\begin{lem}\cite[Lemma 2]{HOT}\label{spatial sub system eigen}
    For the spatial system (\ref{spatial system}), $\mathcal{R}_{\mathcal{S}}$ has at least one eigenvector of eigenvalue $1$.
    For collinear central configurations, $\mathcal{R}_{\mathcal{S}}$ has at least one eigenvector of eigenvalue $0$, while for noncollinear planar central configurations, $\mathcal{R}_{\mathcal{S}}$ has at least two eigenvectors of eigenvalue $0$.
\end{lem}
 \begin{lem}\cite[Corollary 1]{HOT}\label{spatial sub system}
The spatial system (\ref{spatial system}) can be decomposed into $N$ subsystems which have the following form
\bea\label{dec spatial system}
    \dot{\xi}_{\beta,e}(\theta)=J_{2}B_{\beta,e}(\theta)\xi_{\beta,e}(\theta),\;
    \xi_{\beta,e}(0)=I_{2},
    \eea
	where$$B_{\beta,e}(\theta)=\left(\begin{matrix}
		1&0\\0&1-\frac{\beta}{1+e\cos\theta}
	\end{matrix}
	\right),$$
where $\beta$ is the eigenvalues of  $\mathcal{R}_{\mathcal{S}}$.
\end{lem}

The Hamiltonian system in \eqref{dec spatial system} is equivalent
to the \textbf{sta-Hill equation}
\begin{equation}\label{eq:sta-hill-second-order}
 \frac{d^2x}{d\theta^2}+\left(1-\frac{\beta}{1+e\cos\theta}\right)x=0.
\end{equation}

The eigenvalue $\beta=1$ corresponds to the vertical
translation. Since the center of mass is fixed, we omit
this subsystem together with the planar block $B_c$.
Thus the fundamental solution of the reduced system
is given by
\begin{equation}\label{eq:orbit-morse-decomposition}
\gamma_k(\theta)\diamond\gamma_{ess}(\theta)
\diamond\xi_{\beta_1,e}(\theta)\diamond\cdots
\diamond\xi_{\beta_{N-1},e}(\theta).
\end{equation}
Since the symplectic transformations preserve the
Dirichlet boundary conditions, it follows from
\eqref{eq:intro-dirichlet} and the additivity of the
Maslov index that the Morse index on any finite interval
is the sum of those of the above subsystems.
By Definition \ref{def morse index}, the same holds
for PRE and HRE.



\section{The Morse indices of RE and ERE}
\subsection{The Sturm-Liouville operator of RE and ERE}
In order to study the Morse index of \textbf{RE}($e=0$) or \textbf{ERE}($0<e<1$), one can see that the planar system (\ref{ga3e}) corresponds to the  Sturm-Liouville operator 
\bea\label{planar operator1}
\mathfrak{A}(\mathcal{R}_{\mathcal{P}},e):= -\frac{d^2}{d\theta ^2}I-2\mathbb{J}\frac{d}{d\theta}+\frac{\mathcal{R}_{\mathcal{P}}}{1+e \cos\theta},
\eea
where $\mathcal{R}_{\mathcal{P}}=\mathcal{R}_{c}\diamond\mathcal{R}_{k}\diamond\mathcal{R}_{ess}$. It's a self-adjoint operator on
$L^{2}([0,2\pi],\mathbb{C}^{2N})$ 
with domain
\[
D_{N}(2\pi,\omega)=\{x\in W^{2,2}([0,2\pi],\mathbb{C}^{2N})\;|\;x(2\pi)=\omega x(0),\;\dot{x}(2\pi)=\omega\dot{x}(0)\}.
\]
where $\omega \in \mathbb{U}:=\{z\in \mathbb{C}:|z|=1\}$. Moreover, $\mathfrak{A}(\mathcal{R}_{\mathcal{P}},e)$ is similar to the following operator
\bea\label{planar operator2}
\mathcal{A}(\mathcal{R}_{\mathcal{P}},  e):= -\frac{d^2}{d\theta ^2}I-I+\frac{\mathfrak{R}(\theta)\mathcal{R}_{\mathcal{P}}\mathfrak{R}^{\mathcal{T}}(\theta)}{1+e \cos\theta},
\eea
where $\mathfrak{R}(\theta)=diag(R(\theta),\dots,R(\theta))$, $R(\theta)=cos(\theta)I_2+sin(\theta)J_2$. Similarly, the sub-spatial system (\ref{dec spatial system}) corresponding to the \textbf{sta Hill operator} 
\bea\label{spatial operator}
\mathcal{A}_{\beta,e}:= -\frac{d^2}{d\theta ^2}-1+\frac{\beta}{1+e \cos\theta},
\eea
where $\beta$ is determined by $\mathcal{R}_{\mathcal{S}}$. It's also a self-adjoint operator on
$L^{2}([0,2\pi],\mathbb{C})$ with 
domain
\[
\mathcal{D}(2\pi,\omega)=\{x\in W^{2,2}([0,2\pi],\mathbb{C})\;|\;x(2\pi)=\omega x(0),\;\dot{x}(2\pi)=\omega\dot{x}(0)\},
\]
We set $\nu_{\omega}(\mathcal{A}(\mathcal{R}_{\mathcal{P}},e))=\dim\ker(\mathcal{A}(\mathcal{R}_{\mathcal{P}},e))$, $\nu_{\omega}(\mathcal{A}_{\beta,e})=\dim\ker(\mathcal{A}_{\beta,e})$ and denote by $\phi_{\omega}(\mathcal{A}(\mathcal{R}_{\mathcal{P}},e))$, $\phi_{\omega}(\mathcal{A}_{\beta,e})$ their $\omega$-Morse index, in particular $$\phi_{1}(\mathcal{A}(\mathcal{R}_{\mathcal{P}}, e))=m(\mathcal{A}(\mathcal{R}_{\mathcal{P}}, e)).$$ Moreover, we have the following relation.
\begin{lem}(\cite{Lon4})
\[
\phi_{\omega}(\mathcal{A}(\mathcal{R}_{\mathcal{P}}, e))=i_{\omega}(\gamma),\; \nu_{\omega}(\mathcal{A}(\mathcal{R}_{\mathcal{P}}, e))=\nu_{\omega}(\gamma),
\]
\[
\phi_{\omega}(\mathcal{A}_{\beta,e})=i_{\omega}(\xi_{\beta,e}),\; \nu_{\omega}(\mathcal{A}_{\beta,e})=\nu_{\omega}(\xi_{\beta,e}),
\]
where $i_{\omega}(\gamma)$, $i_{\omega}(\xi_{\beta,e})$ and $\nu_{\omega}(\gamma)$, $\nu_{\omega}(\xi_{\beta,e})$ are the $\omega$-Maslov index
and the Nullity of $\gamma$, $\xi_{\beta,e}$, respectively.
\end{lem}
\begin{rem} \label{ell-kep}
Also, we denote by $\mathcal{A}(\mathcal{R}_{c}, e), \mathcal{A}(\mathcal{R}_{k}, e)$ and $\mathcal{A}(\mathcal{R}_{ess}, e)$ the Sturm-Liouville operator corresponding to $B_{c}(\theta
)$, $B_{k}(\theta)$ and $B_{ess}(\theta)$, respectively.
Moreover, from \cite{HLS14}, we know that
\[
m(\mathcal{A}(\mathcal{R}_{c}, e))=0,\;m(\mathcal{A}(\mathcal{R}_{k}, e))=0.
\]
Therefore,
\[
m(\mathcal{A}(\mathcal{R}_{\mathcal{P}},e))=m(\mathcal{A}(\mathcal{R}_{ess},e)).
\]
\end{rem}




There are many works on the study of the Morse index of some special RE and ERE, which is closely related to their linear stability. The most typical three-body ERE are the Lagrange solution and the Euler solution. The study of the stability of  the Lagrange solution has a long history. From Gascheau \cite{G1843} in 1843 for a circle Lagrange solution to Danby \cite{Dan64} in 1964 for the elliptic case. In \cite{MS05}, Meyer and Schmidt give a nice symplectic reduction of the ERE and study the bifurcation diagrams of the Lagrange solution. In \cite{HS09} and \cite{HLS14}, Hu, Long and Sun study the linear stability of the Lagrangian solution via the Maslov-type index theory and gave a complete analytical description of the bifurcation diagrams of \cite{MS05} for Lagrange solution.
Zhou and Long in \cite{zhou2017maslov} studied the stability of Euler solution with a similar method. Hu and Ou in \cite{huou2016collision} develop the collision index to study the bifurcation diagram of Euler solution for the limit case (i.e $e\rightarrow1$). For the regular $(1+n)$-gon ERE, the study of its stability can be traced back to J.Maxwell. For RE, Maxwell first proved that for $n\geq3$, it is linearly stable for the mass of the particle located at the center is sufficiently large. But, Moeckel \cite{Moe95} found a mistake in the calculation of Maxwell, and showed that the regular $(1+n)$-gon is linearly stable for sufficiently large center mass only when $n\geq7$. For $3\leq n\leq 6$, no matter how large the center mass is, it is not stable. Furthermore, for $n\geq 7$, Roberts in \cite{R98} found a value $h_n$ that is proportional to $n^3$, and the regular $(1+n)$-gon is stable if and only if the center mass is greater $h_n$.
For the ERE case , the linear stability of the regular $(1+n)$-gon was first studied by Hu, Long and Ou in \cite{HLO20}, they showed that for $n\geq 8$ and any eccentricity $e\in[0,1)$, the regular $(1+n)$-gon ERE is linearly stable when the central mass is large enough. Later in \cite{OS23}, Ou and Sun also proved that the regular $(1+7)$-gon is linearly stable when the central mass is large enough.
\subsection{The relationship between the Morse index of CC and RE}\label{CC and RE}

In this subsection, we relate the planar Morse index $\mathcal{M}(a)=m(\mathcal{R}_{ess})$ of a central configuration to the Morse index of the RE it generates and give a necessary and sufficient condition for its Morse index to be zero.

\begin{thm} \label{RE morse index}
    For the relative equilibrium (RE), we have
\[
\begin{aligned}
&m(\mathcal{A}(\mathcal{R}_{ess},0))=m(\mathcal{R}_{ess})+ \sum_{k=1}^{+\infty} m(\mathfrak{A}(\mathcal{R}_{ess},0)|_{\hat{V_k}}),\\
&\nu_{1}(\mathcal{A}(\mathcal{R}_{ess},0))=\dim\ker(\mathcal{R}_{ess})+ \sum_{k=1}^{+\infty} \nu_{1}(\mathfrak{A}(\mathcal{R}_{ess},0)|_{\hat{V_k}}).
\end{aligned}
    \]
where $\mathfrak{A}(\mathcal{R}_{ess},0)$ is given by (\ref{planar operator1}) and $\hat{V_k}=V_k \oplus V_{-k}$ for $k \geq1$,   $V_k=\{e^{k\mathbb{J}\theta} \xi_k:\xi_k \in\mathbb{R}^{2N-4}\}$.
\end{thm}
\begin{proof} Recall that $\mathcal{A}(\mathcal{R}_{ess},0)$ is similar to
\[\mathfrak{A}(\mathcal{R}_{ess},0):= -\frac{d^2}{d\theta ^2}I-2\mathbb{J}\frac{d}{d\theta}+\mathcal{R}_{ess}\]
Let $\mathcal{R}_{ess}=\mathcal{R}_1+\mathcal{R}_2$, where

\[\mathcal{R}_1=\frac{\mathcal{R}_{ess}-\mathbb{J}\mathcal{R}_{ess}\mathbb{J}}{2}, \qquad \mathcal{R}_2=\frac{\mathcal{R}_{ess}+\mathbb{J}\mathcal{R}_{ess}\mathbb{J}}{2}\]

Let $x(\theta) \in \mathcal{D}_{N-2}(2\pi,1)$ has the Fourier expansion $x(\theta)=\sum_{k \in \mathbb{Z}} e^{k\mathbb{J}\theta} \xi_k$, $\xi_k \in \mathbb{R}^{2N-4}$. Since $\mathcal{R}_1\mathbb{J}=\mathbb{J}\mathcal{R}_1$, $\mathcal{R}_2\mathbb{J}=-\mathbb{J}\mathcal{R}_2$, then $\mathcal{R}_2V_k \subseteq V_{-k}$, $\mathcal{R}_2V_{-k} \subseteq V_k$, $\mathcal{R}_1V_k \subseteq V_k$, $\mathcal{R}_1 V_{-k} \subseteq V_{-k}$, then $\hat{V_k}$ is the invariant subspace of $\mathfrak{A}(\mathcal{R}_{ess},0)$. Therefore,
\[m(\mathfrak{A}(\mathcal{R}_{ess},0))=\sum_{k=0}^{+\infty} m(\mathfrak{A}(\mathcal{R}_{ess},0)|_{\hat{V_k}}),\;
\nu_{1}(\mathfrak{A}(\mathcal{R}_{ess},0))= \sum_{k=0}^{+\infty} \nu_{1}(\mathfrak{A}(\mathcal{R}_{ess},0)|_{\hat{V_k}})
\]
For $k=0$, $\hat{V_0}=\text{Span}\{\xi_0:\xi_0 \in\mathbb{R}^{2N-4}\} $, $\mathfrak{A}(\mathcal{R}_{ess},0)|_{\hat{V_0}}= \mathcal{R}_{ess}$, hence 
$m(\mathfrak{A}(\mathcal{R}_{ess},0)|_{\hat{V_0}})= m(\mathcal{R}_{ess}),$
$\nu_{1}(\mathfrak{A}(\mathcal{R}_{ess},0)|_{\hat{V_0}})= \dim\ker(\mathcal{R}_{ess}).$
This completes the proof.
\end{proof}
\begin{thm}\label{min-cen-con}
    $m(\mathfrak{A}(\mathcal{R}_{ess},0))=0$ if and only if $\mathcal{R}_{ess}$ and $\begin{pmatrix}
     3I+\mathcal{R}_1 & \mathcal{R}_2\\
     \mathcal{R}_2& -I+\mathcal{R}_1
 \end{pmatrix}$ is positive semi-definite.
\end{thm}
\begin{proof}
For $k=0$, $\hat{V_0}=\text{Span}\{\xi_0\}$ and for $k \neq 0$, $\hat{V_k}= Span\{e^{k\mathbb{J}\theta} \xi_k, e^{-k\mathbb{J}\theta} \xi_{-k} \}$,
\begin{equation*}
    \begin{aligned}
 &\qquad  \langle \mathfrak{A}(\mathcal{R}_{ess},0)(e^{k\mathbb{J}\theta} \xi_k
 +e^{-k\mathbb{J}\theta} \xi_{-k}), (e^{k\mathbb{J}\theta} \xi_k+ e^{-k\mathbb{J}\theta} \xi_{-k})\rangle
\\&= \langle (-\frac{d^2}{d\theta ^2}I-2\mathbb{J}\frac{d}{d\theta}+\mathcal{R}_{ess})(e^{k\mathbb{J}\theta} \xi_k
 +e^{-k\mathbb{J}\theta} \xi_{-k}), (e^{k\mathbb{J}\theta} \xi_k+ e^{-k\mathbb{J}\theta} \xi_{-k})\rangle
 \\ &= \langle (k^2+2k)e^{k\mathbb{J}\theta} \xi_k+(k^2-2k)e^{-k\mathbb{J}\theta} \xi_{-k}+ e^{k\mathbb{J}\theta} \mathcal{R}_1\xi_k+e^{-k\mathbb{J}\theta}\mathcal{R}_2\xi_k\\&\qquad \qquad+ e^{-k\mathbb{J}\theta}\mathcal{R}_1 \xi_{-k}+e^{k\mathbb{J}\theta} \mathcal{R}_2\xi_{-k}, e^{k\mathbb{J}\theta} \xi_k+ e^{-k\mathbb{J}\theta} \xi_{-k}\rangle\\&=2\pi(k^2+2k)\langle\xi_k,\xi_k\rangle+2\pi(k^2-2k)\langle\xi_{-k},\xi_{-k}\rangle+2\pi\langle \mathcal{R}_1\xi_k,\xi_k\rangle+2\pi\langle \mathcal{R}_2\xi_k,\xi_{-k}\rangle \\&\qquad \qquad+
 2\pi\langle \mathcal{R}_1\xi_{-k},\xi_{-k}\rangle+2\pi\langle \mathcal{R}_2\xi_{-k},\xi_{k}\rangle
 \\&= 2\pi\langle \begin{pmatrix}
     (k^2+2k)I+\mathcal{R}_1 & \mathcal{R}_2\\
     \mathcal{R}_2& (k^2-2k)I+\mathcal{R}_1
 \end{pmatrix}
 \begin{pmatrix}
     \xi_k\\\xi_{-k}
 \end{pmatrix},\begin{pmatrix}
     \xi_k\\\xi_{-k}
 \end{pmatrix} \rangle 
    \end{aligned}
\end{equation*}
This shows 
\begin{equation}
    \mathfrak{A}(\mathcal{R}_{ess},0)|_{\hat{V_k}}= \begin{pmatrix}
     (k^2+2k)I+\mathcal{R}_1 & \mathcal{R}_2\\
     \mathcal{R}_2& (k^2-2k)I+\mathcal{R}_1
 \end{pmatrix}
\end{equation}

If $k=1$, 
\[\mathfrak{A}(\mathcal{R}_{ess},0)|_{\hat{V_1}}= \begin{pmatrix}
     3I+\mathcal{R}_1 & \mathcal{R}_2\\
     \mathcal{R}_2& -I+\mathcal{R}_1
 \end{pmatrix}\]

We claim that if $\mathfrak{A}(\mathcal{R}_{ess},0)|_{\hat{V_0}}=\mathcal{R}_{ess}$ is positive semi-definite, then $\mathfrak{A}(\mathcal{R}_{ess},0)|_{\hat{V_k}}$ is positive semi-definite for $k \geq 2$. Indeed, let $P=\frac{1}{\sqrt2}\begin{pmatrix}
    I &I\\
    -I&I
\end{pmatrix}$, then 
\[P^T \begin{pmatrix}
  \mathcal{R}_1   & \mathcal{R}_2\\
  \mathcal{R}_2& \mathcal{R}_1
\end{pmatrix} P= \begin{pmatrix} \mathcal{R}_1 -\mathcal{R}_2 &0 \\
0&\mathcal{R}_1 +\mathcal{R}_2
\end{pmatrix}\]
Since $\mathcal{R}_1 -\mathcal{R}_2=\mathbb{J}^T\mathcal{R}_{ess}\mathbb{J}$, $\mathcal{R}_1+\mathcal{R}_2=\mathcal{R}_{ess}$, this implies $\mathcal{R}_{ess}=\mathcal{R}_1+\mathcal{R}_2$ is positive semi-definite if and only if $\begin{pmatrix}
  \mathcal{R}_1   & \mathcal{R}_2\\
  \mathcal{R}_2& \mathcal{R}_1
\end{pmatrix}$
is positive semi-definite. Since $k^2+2k \geq 0$, $k^2-2k\geq0$ for $k \geq 2$, we obtain the result. Therefore,  $m(\mathfrak{A}(\mathcal{R}_{ess},0))=0$ if and only if $\mathcal{R}_{ess}$ and $\begin{pmatrix}
     3I+\mathcal{R}_1 & \mathcal{R}_2\\
     \mathcal{R}_2& -I+\mathcal{R}_1
 \end{pmatrix}$ are positive semi-definite. This completes the proof.
\end{proof}

\section{Blow up transformations for PRE and HRE}

For $0 \leq e < 1$, the linearized system in the true anomaly is regular and periodic. However, for PRE and HRE, it is singular at $\theta = \pm\pi$ and $\theta = \pm\theta^*(e)$, respectively, where $\theta^*(e) = \arccos(-1/e)$. Mart\'inez, Sam\`a and Sim\'o \cite{MSS} introduced a blow up technique to study singular-limit linear periodic systems as $e \to 1^-$. Through a suitable change of variables and time rescaling, the singular problem is transformed into a regular limiting system described by heteroclinic orbits. Motivated by their work, we introduce blow up transformations for PRE and HRE to obtain Sturm--Liouville operators on the real line.

We first recall the fact about the Maslov index is invariant under some suitable symplectic transformation.

\begin{lem} \label{tran inva}
For any $\tau^{*} < \tau^{**} $, the Maslov index is invariant under the transformation given in Lemma \ref{sym trans}, provided that $R(\tau)V_d=V_d,\forall \tau\in \mathbb{R}$. That is,
\[
\mu\bigl(V_d,
\gamma(\tau,\tau^{*})V_d;
[\tau^{*},\tau^{**}]\bigr)=\mu\bigl(V_d,
\hat{\gamma}(\tau,\tau^{*})V_d;
[\tau^{*},\tau^{**}]\bigr)
,
\]
In addition, if $\sup_{\tau\le T} (\|R(\tau)\|+\|R^{-1}(\tau)\|) <+\infty$
for some $T\in\mathbb R$, then 
 \[
    \mu(V_d,V^u(\tau);\tau\in[\tau^{*},\tau^{**}]) = \mu(V_d,\tilde V^u(\tau);\tau\in[\tau^{*},\tau^{**}])
    \]
where $\hat{\gamma}(\tau,\tau^{*})=R(\tau)\gamma(\tau,\tau^{*})R^{-1}(\tau^{*})$ and $V^u(\tau), \tilde{V}^u(\tau)$ denote the unstable subspaces of the linear Hamiltonian system associated to $B$ and $\Phi_{R}(B)$ respectively. 
\end{lem}
\begin{proof}
      Since $\hat{\gamma}(\tau,\tau^{*})=R(\tau)\gamma(\tau,\tau^{*})R^{-1}(\tau^{*}), \tilde{V}^u(\tau) = R V^u(\tau)$, $RV_d = V_d$, the symplectic invariant property of Maslov index implies 
the result.
\end{proof}

Hu, Ou and Yu \cite{HOY21} used McGehee coordinates for collision and parabolic solutions and introduced hyperbolic McGehee coordinates for hyperbolic solutions. We briefly recall the McGehee coordinates transformations for the Kepler motion \eqref{kepler}. For the parabolic case, set
\[
u = r^{3/2}\frac{d\theta}{dt}, \quad v = r^{1/2}\frac{dr}{dt}, \quad dt = r^{3/2}\, d\tau_{pm}.
\]

For the hyperbolic case, set
\[
u_h = r\frac{d\theta}{dt}, \quad v_h = \frac{dr}{dt}, \quad dt = r\, d\tau_{\mathrm{hm}}.
\]

With $I(a) = 1$ and $\lambda = U(a)$, the estimates in \cite[Lemma 2.1, 2.2, 2.7]{HOY21} give
\begin{equation}
 \lim_{\tau_{pm} \to \pm \infty} v(\tau_{pm})= \pm \sqrt{2\lmd}, \;\; \lim_{\tau_{pm} \to \pm \infty} u(\tau_{pm})=0.
\end{equation}
and
\begin{equation}
\lim_{\tau_{hm} \to \pm \infty} v_h(\tau_{hm}) = \pm \sqrt{2H}, \;\; \lim_{\tau_{hm} \to \pm \infty} u_h(\tau_{hm}) = 0.
\end{equation}
where $H > 0$ is the energy in the hyperbolic case. Here $t$ is the physical time, while $\tau_{pm}$ and $\tau_{hm}$ are the new time variables, both tending to $\pm\infty$ as $t \to \pm\infty$.

 In the following, we use slightly modified McGehee and hyperbolic McGehee coordinates to regularize the linearized systems for PRE and HRE, respectively. 
 
\subsection{The parabolic case}\label{sec-blow}

Let $q=(1+\cos\theta)^{1/2}$, $Q=-2\frac{dq}{d\theta}$ and change the time variable to $\tau_1$, where
$d\theta=q d\tau_1$. In fact,  compared with the MeGehee coordinate introduced above, direct computation show that
 \[ q=\lambda^{-\frac{1}{2}}u,\, Q=\lambda^{-\frac{1}{2}}v,\, d \tau_1=\lambda^{\frac{1}{2}}d\tau_{pm},  \]

We use $x'=
\frac{dx}{d\tau_1}$, $\dot{x}=\frac{dx}{d\theta}$ and assume $\theta(\tau_{1})=0$, when $\tau_{1}=0$, then 
linear system (\ref{ga3e}) has the following form,

\textbf{(i) The planar part:}
\bea \frac{d\ga^{p}(\tau_{1})}{d\tau_{1}}=J\mathcal{B}^p(\tau_{1})\ga^{p}(\tau_{1}),  \quad  \ga^{p}(0)=I_{4N}, \label{blow planar pa ham}
\eea
where
\[\mathcal{B}^p(\tau_{1})=\left( \begin{array}{cccc} qI_{2N} & -q\mathbb{J}_{N}\\
q\mathbb{J}_{N}& qI_{2N}-q^{-1} \mathcal{R}_{\mathcal{P}}
\end{array}\right),    \]
with $\mathcal{R}_{\mathcal{P}}=\text{diag}\{I_{2},\mathcal{R}_{k},\mathcal{R}_{ess}\}$.
Following \cite{MSS},  we have
\bea \lb{pars} q'=-\frac{1}{2}qQ, \quad
Q'=\frac{q^2}{2},\quad \theta'(\tau_{1})=q(\tau_{1}),\ \
 \frac{Q^2}{2}+\frac{q^2}{2}-1=0.  \eea 
The solution is given by \bea
q(\tau_1)=\sqrt{2}/\cosh(\frac{\sqrt{2}\tau_1}{2}), \quad
Q(\tau_1)=\sqrt{2}\tanh(\frac{\sqrt{2}\tau_1}{2}). \lb{ps} \eea
\begin{figure}[htbp]
\centering
\includegraphics[width=0.7\textwidth]{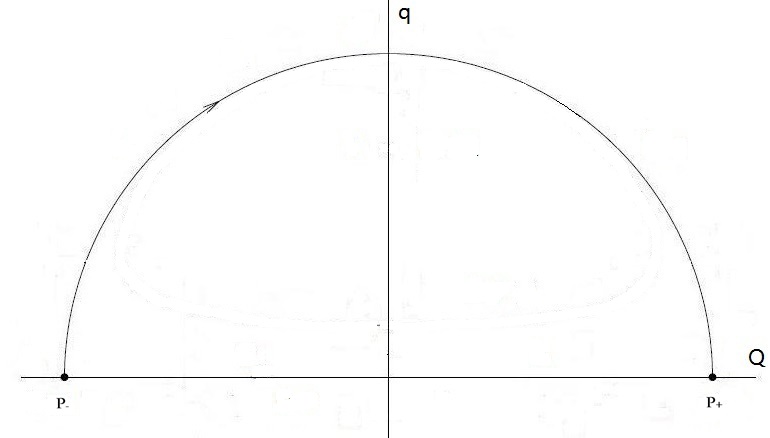}
\caption{Phase portrait of (\ref{pars}) with two
equilibria $P_\pm=(\pm\sqrt{2},0)$ in $(Q,q)$ coordinates.}
\label{picture of Blowup}
\end{figure}
Let $\tilde{S}^{p}(\tau_{1})=diag(q^{\frac{1}{2}}I,q^{-\frac{1}{2}}I)$, then
$\tilde{\ga}^{p}(\tau_{1})=\tilde{S}^{p}(\tau_{1})\ga^{p}(\tau_{1})\tilde{S}^{p}(0)^{-1}$ satisfies
\bea\label{blow-1}
\frac{d\tilde{\ga}^{p}}{d\tau_{1}}(\tau_{1})=J\tilde{\mathcal{B}}^{p}(\tau_{1})\tilde{\ga}^{p}(\tau_{1}),\;\tilde{\ga}^{p}(0)=I_{4N},
\eea
where \[\tilde{\mathcal{B}}^{p}(\tau_{1}):=\Phi_{\tilde{S}^{p}}(\mathcal{B}^p)= \left( \begin{array}{cccc} I_{2N} & \frac{Q}{4}I_{2N}-q\mathbb{J}_{N} \\
\frac{Q}{4}I_{2N}+q\mathbb{J}_{N} & q^2I_{2N}-\mathcal{R}_{\mathcal{P}} \end{array}\right).\]
Moreover, let $$\hat{S}^{p}(\tau_1)=\left( \begin{array}{cc}
\mathfrak{R}(\theta(\tau_1))  & \frac{Q}{4}\mathfrak{R}(\theta(\tau_1)) \\
  0   &  \mathfrak{R}(\theta(\tau_1))
\end{array}\right),$$ then $\hat{\ga}^{p}(\tau_{1})=\hat{S}^{p}(\tau_{1})\tilde{\ga}^{p}(\tau_{1})\hat{S}^{p}(0)^{-1}$ satisfies
\bea\label{blow-2}
\frac{d\hat{\ga}^{p}}{d\tau_{1}}(\tau_{1})=J\hat{\mathcal{B}}^{p}(\tau_{1})\hat{\ga}^{p}(\tau_{1}),\;\hat{\ga}^{p}(0)=I_{4N},
\eea
where
\[\hat{\mathcal{B}}^{p}(\tau_1)=\Phi_{\hat{S}^{p}}(\tilde{\mathcal{B}}^{p})= \left( \begin{array}{cccc} I_{2N} & 0 \\ 0 & \frac{15}{16}q^2(\tau_1)I_{2N}-\frac{1}{8}I_{2N}-\mathfrak{R}(\theta(\tau_1))\mathcal{R}_{\mathcal{P}}\mathfrak{R}^T(\theta(\tau_{1})) \end{array} \right).\]
One can see that the Sturm-Liouville operator corresponding to Hamiltonian system \eqref{blow-2} is
\begin{equation}\label{par-pla-oper}
    \mathcal{A}^p(\mathcal{R}_{\mathcal{P}}) = -\frac{d^2}{d\tau_1^2}I_{2N} - \frac{15}{16} q(\tau_1)^2I_{2N} +\frac{1}{8}I_{2N}+\mathfrak{R}(\theta(\tau_1))\mathcal{R}_{\mathcal{P}}\mathfrak{R}^T(\theta(\tau_{1}))
\end{equation}

which is self-adjoint, closed unbounded on $L^2(\mathbb{R},\mathbb R^{2N})$ with domain $W^{2,2}(\mathbb{R},\mathbb R^{2N})$.

\begin{rem}\label{par-dec-rem}

In this paper, for $j\in\{c,k,ess\}$, let $\tilde{\gamma}^{p}_{j}$
and $\hat{\gamma}^{p}_{j}$ be the fundamental solutions associated with $ \tilde{\mathcal{B}}^{p}_{j}=\Phi_{\tilde{S}^{p}}(\mathcal{B}^{p}_{j})$ and $\hat{\mathcal{B}}^{p}_{j}=\Phi_{\hat{S}^{p}}(\tilde{\mathcal{B}}^{p}_{j})$, respectively. Denote by $\mathcal A^p(\mathcal R_j)$ the Sturm-Liouville
operator associated with $\hat{\mathcal B}^p_j$.
 Therefore, the Morse index of planar part of PRE has following decomposition
  \begin{equation}\label{par-oper-decom}
m(\mathcal{A}^p(\mathcal{R}_{\mathcal{P}}))=m(\mathcal{A}^p(\mathcal{R}_{c}))+m(\mathcal{A}^p(\mathcal{R}_{k}))+m(\mathcal{A}^p(\mathcal{R}_{ess})).
\end{equation}
\end{rem}

\textbf{(ii) The spatial part:} Let $\xi_\beta^p(\tau_1)
=\xi_{\beta,1}(\theta(\tau_1))$, where $\xi_{\beta,1}$ is the fundamental solution of
\eqref{dec spatial system} with $e=1$.
By a similar transformation, we obtain
\bea\label{spa-blow-1}
\frac{d\tilde{\xi}^{p}_{\beta}}{d\tau_{1}}(\tau_{1})=J\tilde{\mathcal{B}}^{p}_{\beta}(\tau_{1})\tilde{\xi}^{p}_{\beta}(\tau_{1}),\;\tilde{\xi}^{p}_{\beta}(0)=I_{2},
\eea
where $\tilde{\xi}^{p}_{\beta}(\tau_{1})=\tilde{S}^{p}_1(\tau_{1})\xi_{\beta}^{p}(\tau_{1})\tilde{S}^{p}_1(0)^{-1}$ with
\[\tilde{S}^{p}_{1}(\tau_{1})=\text{diag}(q^{\frac{1}{2}},q^{-\frac{1}{2}}),\; \tilde{\mathcal{B}}^{p}_{\beta}(\tau_{1})= \left( \begin{array}{cccc} 1 & \frac{Q}{4} \\
\frac{Q}{4} & q^2-\beta \end{array}\right).\]
Also, we have
\bea\label{spa-blow-2}
\frac{d\hat{\xi}^{p}_{\beta}}{d\tau_{1}}(\tau_{1})=J\hat{\mathcal{B}}^{p}_{\beta}(\tau_{1})\hat{\xi}^{p}_{\beta}(\tau_{1}),\;\hat{\xi}^{p}_{\beta}(0)=I_{2},
\eea
where $\hat{\xi}^{p}_{\beta}(\tau_{1})=\hat{S}_{1}^{p}(\tau_{1})\tilde{\xi}_{\beta}^{p}(\tau_{1})\hat{S}_{1}^{p}(0)^{-1}$ with 
\[
\hat{S}_{1}^{p}(\tau_1)=\left( \begin{array}{cc}
1  & \frac{Q(\tau_{1})}{4} \\
  0   &  1
\end{array}\right),\; \hat{\mathcal{B}}^{p}_{\beta}(\tau_1)= \left( \begin{array}{cccc} 1 & 0 \\ 0 & \frac{15}{16}q^2(\tau_1)-\frac{1}{8}-\beta \end{array} \right).\]
Moreover, the Sturm-Liouville operator corresponding to Hamiltonian system \eqref{spa-blow-2} is
\bea\label{par-spa-opera}
\mathcal{A}^{p}_{\beta} = -\frac{d^2}{d\tau_1^2} - \frac{15}{16} q(\tau_1)^2 +\frac{1}{8}+\beta,
\eea
which is self-adjoint, closed unbounded on $L^2(\mathbb R)$ with domain $W^{2,2}(\mathbb R)$.

\vspace{\baselineskip}
\subsection{The hyperbolic case} Let $q_{e}=1+e\cos\theta$, $Q_{e}=e\sin\theta$ and change the time variable to $\tau_2$, where
$d\theta=q_{e} d\tau_2$. Indeed, 
\[
q_e = \frac{\mathcal{J}}{\lambda}u_h,\; Q_e = \frac{\mathcal{J}}{\lambda}v_h, \; d\tau_2 = \frac{\lambda}{\mathcal{J}} \, d\tau_{hm}.
\]
Similar with the parabolic cases, we still use $x'=
\frac{dx}{d\tau_2}$ and $\dot{x}=\frac{dx}{d\theta}$, then direct computation shows that   linear system (\ref{ga3e}) becomes 

\textbf{(i) The planar part:}
\bea \frac{d\ga^{h}}{d\tau_{2}}(\tau_{2})=J\mathcal{B}^{h}(\tau_{2})\ga^{h}(\tau_{2}),  \quad  \ga^{h}(0)=I_{4N}, \label{blow planar hy ham}
\eea
where 
 \[\mathcal{B}^{h}(\tau_2)=\left( \begin{array}{cccc} q_{e}I_{2N} & -q_{e}\mathbb{J}_{N}\\
q_{e}\mathbb{J}_{N}& q_{e}I_{2N}- \mathcal{R}_{\mathcal{P}}
\end{array}\right).    \]
with $R_{\mathcal{P}}=\text{diag}\{I_{2},\mathcal{R}_{k},\mathcal{R}_{ess}\}$.




Since
\bea q_{e}'=-q_{e}Q_{e},\quad  Q_{e}'=q_{e}^2-q_{e},\; \text{and}\; (q_{e}-1)^2+Q_{e}^2=e^2.   \lb{hpq} \eea
Let $q_{e}(\tau_{2}), Q_{e}(\tau_{2})$be the solution of \eqref{hpq},  a direct computation shows that, on $l_+$    \bea
q_{e}(\tau_{2})=\frac{e^2-1}{e\cosh (\sqrt{e^2-1}\tau_{2})-1}, \;
Q_{e}(\tau_{2})=\frac{e\sqrt{e^2-1}\sinh(\sqrt{e^2-1}\tau_{2}) }{e\cosh (\sqrt{e^2-1}\tau_{2})-1 }.\label{hy-l+} \eea 
\begin{figure}[htbp]
\centering
\includegraphics[width=0.8\textwidth]{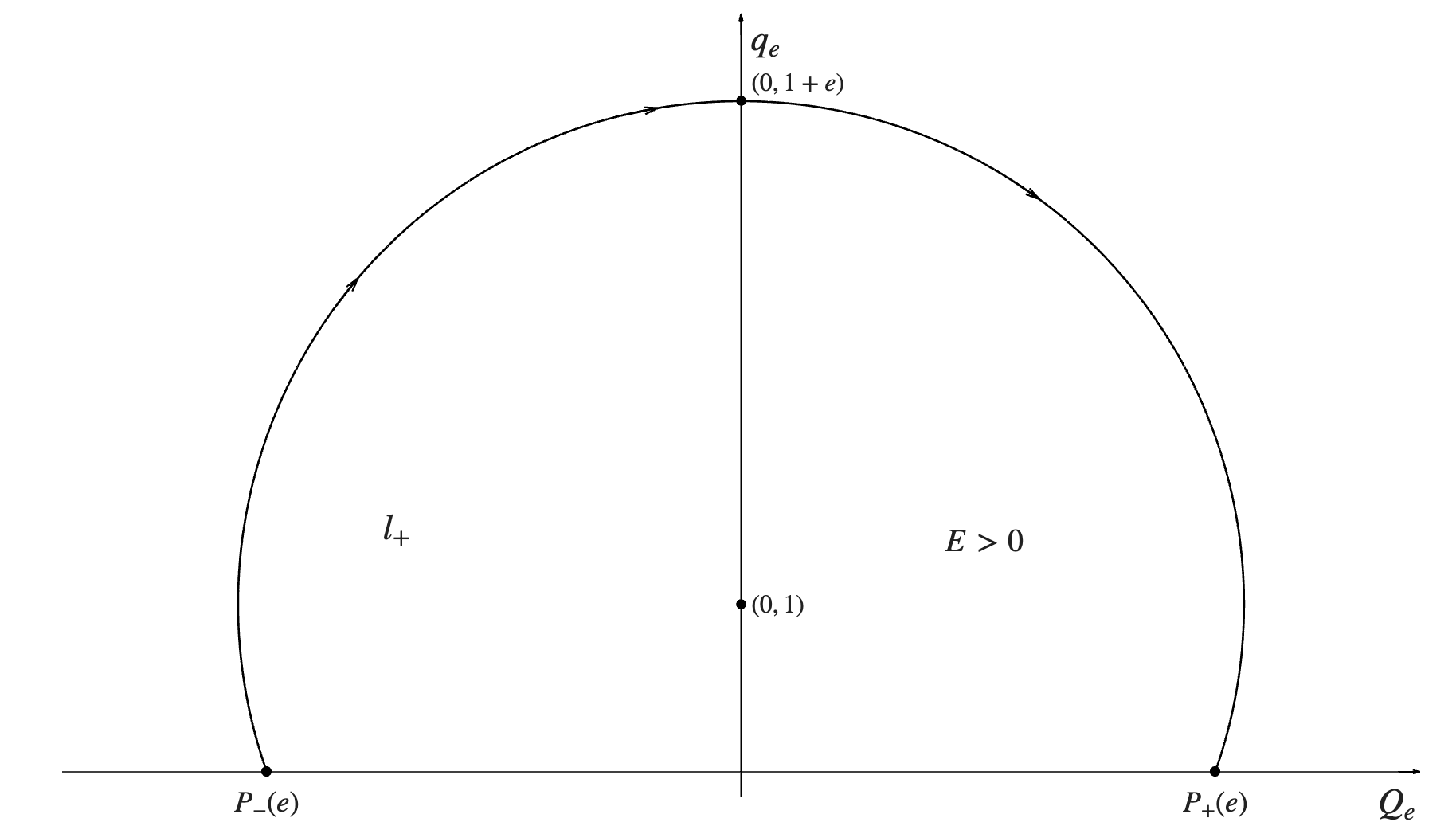}
\caption{Phase portrait of (\ref{hpq}) for $q_{e}\geq0$ with the two equilibria
$P_\pm(e)=(\pm\sqrt{e^2-1},0)$
in $(Q_e,q_e)$ coordinates.}
\label{picture of Blowup2}
\end{figure}
Change the system by letting $\tilde{S}^{h}=diag(q_{e}^{\frac{1}{2}}I,q_{e}^{-\frac{1}{2}}I)$, $\tilde{\ga}^h(\tau_{2})=\tilde{S}^{h}(\tau_{2})\ga^h(\tau_{2})\tilde{S}^{h}(0)^{-1}$ then
\bea\label{hyp-blow-1}
\frac{d\tilde{\ga}^{h}}{d\tau_{2}}(\tau_{2})=J\tilde{\mathcal{B}}^{h}(\tau_{2})\tilde{\ga}^{h}(\tau_{2}),\;\tilde{\ga}^{h}(0)=I_{4N},
\eea
where
 \[\tilde{\mathcal{B}}^{h}:=\Phi_{\tilde{S}^{h}}(\mathcal{B}^{h})= \left( \begin{array}{cccc} I_{2N} & \frac{Q_{e}}{2}I_{2N}-q_{e}\mathbb{J}_{N} \\
\frac{Q_{e}}{2}I_{2N}+q_{e}\mathbb{J}_{N} & q_{e}^2I_{2N}-q_{e}\mathcal{R}_{\mathcal{P}} \end{array}\right).\]
Let $\hat{S}^{h}(\tau_2)=\left( \begin{array}{cc}
\mathfrak{R}(\theta(\tau_2))  & \frac{Q_{e}}{2}\mathfrak{R}(\theta(\tau_2)) \\
  0   &  \mathfrak{R}(\theta(\tau_2))
\end{array}\right)$, $\hat{\ga}^h(\tau_{2})=\hat{S}^{h}(\tau_{2})\tilde{\ga}^h(\tau_{2})\hat{S}^{h}(0)^{-1}$, then
\bea\label{hyp-blow-2}
\frac{d\hat{\ga}^h}{d\tau_{2}}(\tau_{2})=J\hat{\mathcal{B}}^{h}(\tau_{2})\hat{\ga}^{h}(\tau_{2}),\;\;\hat{\ga}^{h}(0)=I_{4N},
\eea
where
\begin{equation}
   \begin{aligned}
    \hat{\mathcal{B}}^{h}(\tau_2):=\Phi_{\hat{S}^{h}}(\tilde{\mathcal{B}}^{h})
= \begin{pmatrix}
    I_{2N} & 0 \\ 0 & \frac{3}{4}q_{e}^2(\tau_2)-\frac{1}{4}(e^2-1)-q_{e}(\tau_2)\mathfrak{R}(\theta(\tau_{2}))\mathcal{R}_{\mathcal{P}}\mathfrak{R}^T(\theta(\tau_{2})) 
\end{pmatrix}
\end{aligned} 
\end{equation}
The second-order operator corresponding to Equation \eqref{hyp-blow-2} is
\begin{equation}\label{hyp-pla-oper}
\mathcal{A}^h(\mathcal{R}_{\mathcal{P}}) = -\frac{d^2}{d\tau_2^2}I_{2N} - \frac{3}{4} q_{e}(\tau_2)^2I_{2N} +\frac{1}{4}(e^2-1)I_{2N}+q_{e}(\tau_{2})\mathfrak{R}(\theta(\tau_{2}))\mathcal{R}_{\mathcal{P}}\mathfrak{R}^T(\theta(\tau_{2})),
\end{equation}
which is self-adjoint, closed unbounded on $L^2(\mathbb R,\mathbb R^{2N})$ with domain $W^{2,2}(\mathbb R,\mathbb R^{2N})$. 
\begin{rem}\label{hyp-dec-rem}
In this paper, for $j\in\{c,k,ess\}$, let
$\tilde{\gamma}^{h}_{j}$ and $\hat{\gamma}^{h}_{j}$ be the fundamental
solutions associated with $\tilde{\mathcal{B}}^{h}_{j}=\Phi_{\tilde{S}^{h}}(\mathcal{B}^{h}_{j})$, $\hat{\mathcal{B}}^{h}_{j}=\Phi_{\hat{S}^{h}}(\tilde{\mathcal{B}}^{h}_{j})$ respectively. Denote by $\mathcal A^h(\mathcal R_j)$ the
Sturm--Liouville operator associated with $\hat{\mathcal B}^h_j$. Therefore,
the Morse index of the planar part of HRE has the following decomposition
\begin{equation}\label{hyp-oper-decom}
m(\mathcal{A}^h(\mathcal{R}_{\mathcal{P}}))=m(\mathcal{A}^h(\mathcal{R}_{c}))+m(\mathcal{A}^h(\mathcal{R}_{k}))+m(\mathcal{A}^h(\mathcal{R}_{ess})).
 \end{equation}

\end{rem}

\textbf{(ii) The spatial part:} Let $\xi_{\beta,e}^h(\tau_2)
=\xi_{\beta,e}(\theta(\tau_2))$.
Similarly, we obtain
\bea\label{hyp-spa-blow-1}
\frac{d\tilde{\xi}^{h}_{\beta,e}}{d\tau_{2}}(\tau_{2})=J\tilde{\mathcal{B}}^{h}_{\beta,e}(\tau_{2})\tilde{\xi}^{h}_{\beta,e}(\tau_{2}),\;\;\tilde{\xi}^{h}_{\beta,e}(0)=I_{2},
\eea
where $\tilde{\xi}^{h}_{\beta,e}(\tau_{2})=\tilde{S}^{h}_{1}(\tau_{2})\xi_{\beta,e}^{h}(\tau_{2})\tilde{S}^{h}_{1}(0)^{-1}$ with
\[\tilde{S}^{h}_{1}(\tau_{2})=\text{diag}(q_{e}^{\frac{1}{2}},q_{e}^{-\frac{1}{2}}),\;\tilde{\mathcal{B}}^{h}_{\beta,e}(\tau_{2})= \left( \begin{array}{cccc} 1 & \frac{Q_{e}}{2} \\
\frac{Q_{e}}{2} & q_{e}^2-\beta q_{e} \end{array}\right),\]
and also we have
\bea\label{hyp-spa-blow-2}
\frac{d\hat{\xi}^{h}_{\beta,e}}{d\tau_{2}}(\tau_{2})=J\hat{\mathcal{B}}^{h}_{\beta,e}(\tau_{2})\hat{\xi}^{h}_{\beta,e}(\tau_{2}),\;\;\hat{\xi}^{h}_{\beta,e}(0)=I_{2},
\eea
where $\hat{\xi}^{h}_{\beta,e}(\tau_{2})=\hat{S}_{1}^{h}(\tau_{2})\tilde{\xi}_{\beta,e}^{h}(\tau_{2})\hat{S}_{1}^{h}(0)^{-1}$ with
\[\hat{S}_{1}^{h}(\tau_2)=\left( \begin{array}{cc}
1  & \frac{Q_e(\tau_{2})}{2} \\
  0   &  1
\end{array}\right),\; \hat{\mathcal{B}}^{h}_{\beta,e}(\tau_2)= \left( \begin{array}{cccc} 1 & 0 \\ 0 & \frac{3}{4}q_{e}^2(\tau_2)-\frac{1}{4}(e^2-1)-q_{e}(\tau_{2})\beta \end{array} \right).\]
Moreover, the Sturm-Liouville operator corresponding to Hamiltonian system \eqref{hyp-spa-blow-2} is
\bea\label{hyp-spa-opera}
\mathcal{A}^{h}_{\beta,e} = -\frac{d^2}{d\tau_2^2} - \frac{3}{4} q_{e}(\tau_2)^2+\frac{1}{4}(e^2-1)+q_{e}(\tau_{2})\beta,
\eea
which is self-adjoint, closed unbounded on $L^2(\mathbb R)$ with domain $W^{2,2}(\mathbb R)$.

\section{A Morse index theorem for Sturm-Liouville operators}
In this section we relate the Morse index of a Sturm--Liouville
operator on the real line to the Maslov index of the unstable subspaces
of the associated Hamiltonian system. We then apply the result to
the operators obtained in Section 4.

Consider the Sturm-Liouville operator,
\begin{equation} \label{opA}
(\mathcal{A}w)(\tau)
:=
-\frac{d}{d\tau}
\bigl(P(\tau)\dot{w}(\tau)+Q(\tau)w(\tau)\bigr)
+Q(\tau)^{T}\dot{w}(\tau)+R(\tau)w(
\tau
),
\quad \tau\in \mathbb{R}.
\end{equation}
where $P(\tau) \in C^1(\mathbb{R}, \mathrm{Sym}(n, \mathbb{R}))$, $Q(\tau) \in C^1(\mathbb{R}, \mathrm{Mat}(n, \mathbb{R}))$, and $R(\tau) \in C(\mathbb{R}, \mathrm{Sym}(n, \mathbb{R}))$, where $\mathrm{Mat}(n, \mathbb{R})$ is the set of all $n \times n$ matrices and $\mathrm{Sym}(n, \mathbb{R})$ is the set of all $n \times n$ symmetric matrices. Let
\begin{equation}\label{z}
z(\tau)
=
\begin{pmatrix}
P(\tau)\dot{w}(\tau)+Q(\tau)w(\tau)\\
w(\tau)
\end{pmatrix}.
\end{equation}
Then the equation $\mathcal A w=0$ is equivalent to the Hamiltonian system
\[
\dot{z}=JB(\tau)z,
\;
B(\tau):=
\begin{pmatrix}
P^{-1}(\tau) & -P^{-1}(\tau)Q(\tau)\\
-Q(\tau)^{T}P^{-1}(\tau)
&
Q(\tau)^{T}P^{-1}(\tau)Q(\tau)-R(\tau)
\end{pmatrix}.
\]
We impose the following condition:
\medskip
\noindent

\textbf{(L1)}
The matrices $P(\tau)$, $Q(\tau)$, and $R(\tau)$ converge to their respective limits $P_\pm$, $Q_\pm$, and $R_\pm$ as $\tau \to \pm\infty$. Furthermore, there exist positive constants $C_1$, $C_2$, $C_3$ and $C_{4}$ such that
    \[
        P(\tau) \ge C_1I, \quad \|Q(\tau)\| \le C_2,  \quad \|R(\tau)\| \le C_3 ,\quad
\|\dot{P}(\tau)\|+\|\dot{Q}(\tau)\|\le C_4,\quad \forall \tau \in \mathbb{R}.
    \]

\textbf{(L2)}
The block matrices
    \[
        \begin{pmatrix}
        P_- & Q_- \\
        Q_-^\top & R_-
        \end{pmatrix}
        \quad \text{and} \quad
        \begin{pmatrix}
        P_+ & Q_+ \\
        Q_+^\top & R_+
        \end{pmatrix}
    \]
are both positive definite.

Now, set $E:=W^{2,2}(\mathbb{R},\mathbb{R}^{n})$, define $\mathcal{A}:=\left.\mathcal{A}\right|_{E}$, then under condition $(L1)$, the operators $\mathcal{A}$ are self-adjoint operator and  we denote by $m(\mathcal{A})$ its \textbf{Morse index}, namely, the dimension of the maximal subspace
of $E$ on which the quadratic form associated with $\mathcal{A}$ are negative definite. Its nullity is $\nu(\mathcal A)=\dim\ker\mathcal A$.

Let \(\gamma(\tau,\tau_1)\) be the fundamental solution of
\begin{equation}\label{lins}
  \begin{cases}
\dot{\gamma}(\tau,\tau_1)
= JB(\tau)\gamma(\tau,\tau_1)
\\
\gamma(\tau_1,\tau_1)=I,
\end{cases}  
\end{equation}
\begin{defi}
At each moment \(\tau\in\mathbb{R}\), we define the
\textbf{stable subspace} \(V^{s}(\tau)\) and the
\textbf{unstable subspace} \(V^{u}(\tau)\) associated with the linear
system \eqref{lins} by
\begin{equation*}
\begin{aligned}
V^{s}(\tau)
=
\left\{
v\in\mathbb{R}^{2n}
\;\middle|\;
\lim_{\sigma\to+\infty}\gamma(\sigma,\tau)v=0
\right\},\;
V^{u}(\tau)
=
\left\{
v\in\mathbb{R}^{2n}
\;\middle|\;
\lim_{\sigma\to-\infty}\gamma(\sigma,\tau)v=0
\right\}.
\end{aligned}
\end{equation*}
\end{defi}
Let
\(\mathcal{G}(\mathbb{R}^{2n})\) be the Grassmannian of
\(\mathbb{R}^{2n}\), i.e., the set of all closed linear subspaces of
\(\mathbb{R}^{2n}\). To study the limiting behavior of the stable and unstable subspaces, we equip the space $\mathcal{G}(\mathbb{R}^{2n})$ with the gap metric
\[
\operatorname{dist}(W_1, W_2) := \| P_{W_1} - P_{W_2} \|, \quad \text{for any }
W_{1},W_{2}\in\mathcal{G}(\mathbb{R}^{2n}),
\]
where $P_W$ denotes the orthogonal projection onto $W$.

\begin{defi}
Given an arbitrary hyperbolic matrix \(A\), we define \(V^{+}(A)\)
and \(V^{-}(A)\) as the invariant linear subspaces corresponding to
the eigenvalues with positive and negative real parts, respectively.
\end{defi}
The next result gives the limits of the linear subspaces introduced above.
\begin{thm}(\cite[Theorem 2.1]{abbondandolo2003ordinary}.) \label{lim0}
Denote $V^{-}\bigl(JB(\pm\infty)\bigr)$ and $V^{+}\bigl(JB(\pm\infty)\bigr)$ by $V^{s}(\pm\infty)$ and $V^{u}(\pm\infty)$, respectively. Then, under condition $(L1)$, $(L2)$, we have
\begin{enumerate}
\item[\textup{(a)}]
Let \(W\) be an $n$-dimensional linear subspace satisfying
$ W\pitchfork V^{s}(\tau_{1})$ for some \(\tau_{1}\). Then
\[
\lim_{\tau\to+\infty}V^{s}(\tau)
=
V^{s}(+\infty),
\quad
\lim_{\tau\to+\infty}
\gamma(\tau,\tau_{1})W =
V^{u}(+\infty).
\]
\item[\textup{(b)}]
Let
\(W\) be an $n$-dimensional linear subspace satisfying
$W\pitchfork V^{u}(\tau_{1})$ for some \(\tau_{1}\). Then
\[
\lim_{\tau\to-\infty}V^{u}(\tau)
= V^{u}(-\infty),
\quad
\lim_{\tau\to-\infty}
\gamma(\tau,\tau_{1})W = V^{s}(-\infty).
\]
\end{enumerate}
\end{thm}
Let $V_d=\mathbb R^n\times\{0\}$ be the Dirichlet
Lagrangian subspace of $\mathbb R^{2n}$.
\begin{defi}\label{asym-Maslov} The asymptotic Maslov index is defined by 
\begin{align*}
&\mu_{\infty}(B) :=\lim_{\tau_2 \to +\infty} \lim_{\tau_1 \to -\infty} \mu(V_d,V^u(\tau);\tau\in [\tau_1,\tau_2])
   \\&
    \mathcal{M}_{\infty}(\mathcal{A}):=\lim_{\tau_2 \to +\infty} \lim_{\tau_1 \to -\infty}
\mu(V_{d},\gamma(\tau,\tau_1)V_{d};[\tau_1,\tau_2])-n   
\end{align*}
\end{defi}
where $\mu$ denotes the Maslov index. (See Appendix A).

In this section, combining the results from reference \cite{YX25}, we obtain the following Morse index theorem:

\begin{thm} \label{index thm 1}
 Under the assumptions (L1) and (L2),
 \[m(\mathcal{A})=\mu_{\infty}(B)= \mathcal{M}_{\infty}(\mathcal{A})\]
\end{thm}

To prove Theorem \ref{index thm 1}, we first briefly review the previous results:

\begin{lem}(\cite[Corollary C.2, Lemma C.6]{2026morseindextheoremheteroclinic}) \label{pitch}
If the matrix $\begin{pmatrix} P_{\pm} & Q_{\pm} \\ Q_{\pm}^\top & R_{\pm} \end{pmatrix}$ is positive definite, then the Hamiltonian matrix $JB(\pm\infty)$ is hyperbolic and $V^\pm(JB(\pm \infty)) \cap V_d = \{0\}$
\end{lem}
\begin{lem}(\cite{2026morseindextheoremheteroclinic})\label{fredholm}
$\mathcal{A}:=\left.\mathcal{A}\right|_{E}$ is Fredholm if and only if \(JB(\pm\infty)\) is hyperbolic.
\end{lem}
The first equality in Theorem \ref{index thm 1} follows from the
Morse index theorem of Yang and Xing \cite{YX25}.

\begin{thm}(\cite[Theorem 1.2]{YX25}) \label{YXthm}
    Under the assumptions (L1) and (L2), there exists $T_\infty \in \mathbb{R}$ such that, for all $T > T_\infty$, we have:
\[
    \mathrm{m}(\mathcal{A}) = \mu(V_d, V^u(\tau); \tau \in (-\infty, T]) = \sum_{\tau \in \mathbb{R}} \dim(V^u(\tau) \cap V_d) < +\infty.
\]
That is, 
    \[m(\mathcal{A})=\mu_{\infty}(B)\]
\end{thm}
Ou and Zhang \cite[Theorem 1.1]{oz26} extended the Morse index
formula on the real line by replacing the
condition (L2) with hyperbolicity of the limiting matrices $JB(\pm\infty)$. They also obtained Morse index formulas
on half-lines with general Lagrangian boundary conditions
\cite[Theorem 1.2]{oz26}.

\begin{lem} \label{hormander}
Under the assumptions (L1) and (L2), we have
    \[s(V^u(-\infty),V_d,V_d,V^s(-\infty))=n\]
\end{lem}
\begin{proof}
From the definition of H\"{o}mander index and triple index given in Appendix \ref{A.3}, 
\begin{align*}
s(V^u(-\infty),V_d,V_d,V^s(-\infty))&=-s(V^u(-\infty),V_d,V^s(-\infty),V_d)\\&=\iota(V_d,V^{s}(-\infty),V_d)-\iota(V^{u}(-\infty),V^{s}(-\infty),V_d)
\end{align*}
By Lemma \ref{pitch}, We know that $V_d \pitchfork V^u(-\infty)$, $V_d \pitchfork V^s(-\infty)$, since $\iota(\alpha,\beta,\alpha) = n-\dim(\alpha \cap \beta)$ for any $\alpha,\beta\in\Lambda(n)$, then
\[\iota(V_d,V^{s}(-\infty),V_d)=n\]
Moreover, we have
\begin{align*}
\iota(V^u(-\infty),V^s(-\infty),V_d)&=m^+(Q(V^u(-\infty),V^s(-\infty),V_d))+\dim(V^u(-\infty)\cap V_d) \\ & \qquad-\dim(V^u(-\infty)\cap V^s(-\infty)\cap V_d) \\&=m^+(Q(V^u(-\infty),V^s(-\infty),V_d))
\end{align*}
Under the condition $(L2)$, let
\[
V^u(-\infty) =\left\{ \begin{pmatrix} N u \\ u \end{pmatrix} : u \in \mathbb{R}^n \right\}, \quad V^s(-\infty) =\left\{ \begin{pmatrix} M u \\ u \end{pmatrix} : u \in \mathbb{R}^n \right\},
\]
with symmetric matrices $N,M$. From the definition of the triple index (see Appendix A), for any $u\in \mathbb{R}^n$, 
\[
Q(V^u(-\infty), V^s(-\infty), V_d) \left( \begin{pmatrix} N u \\ u \end{pmatrix}, \begin{pmatrix} N u \\ u \end{pmatrix} \right) = \langle (M - N)u, u \rangle,
\]
According to Lemma $3.9$ in \cite{2026morseindextheoremheteroclinic}, under the condition $(L2)$, the matrix $N$ is positive definite. By a similar argument, we have $M$ is negative definite, hence 
\[m^+(Q(V^u(-\infty),V^s(-\infty),V_d))=0\]
then \[s(V^u(-\infty),V_d,V_d,V^s(-\infty))=n\]
    
\end{proof}

\textbf{Proof of Theorem \ref{index thm 1}}. Under the assumptions (L1) and (L2),
 \[m(\mathcal{A})=\mu_{\infty}(B)= \mathcal{M}_{\infty}(\mathcal{A})\]
\begin{proof}
It remains to prove the second equality. For $\tau_1<\tau_2$, the
homotopy argument in \cite[Lemma 3.3]{HOY21} gives
\begin{equation} \label{diff}
    \mu(V_{d},\gamma(\tau,\tau_{1})V_{d};[\tau_{1},\tau_{2}])-\mu(V_{d},V^{u}(\tau);[\tau_{1},\tau_{2}])=s( V^{u}(\tau_{1}),V_{d},V_{d},\gamma(\tau_{1},\tau_{2})V_{d})
\end{equation}
     
From Theorem \ref{lim0} and Lemma \ref{pitch}, $\lim\limits_{\tau_1\to-\infty}V^{u}(\tau_1)=V^{u}(-\infty)\pitchfork V_{d}$, Furthermore, Theoorem \ref{YXthm} implies that there exists sufficiently large $\tilde{\tau}_2>0$ such that $V_d \pitchfork V^u(\tau_2), \forall \tau_2 \geq \tilde{\tau}_2$, from $(b)$ of Theorem \ref{lim0}, we have $\lim\limits_{\tau_1 \to-\infty}
\gamma(\tau_1,\tau_2)V_d = V^s(-\infty)\pitchfork V_{d}$, then we obtain \[\lim_{\tau_1\to -\infty}s(V^u(\tau_1),V_d,V_d,\gamma(\tau_1,\tau_2)V_d)=s(V^u(-\infty),V_d,V_d,V^s(-\infty))=n
\]
the last equality is from Lemma \ref{hormander}. Taking the limit of equality \eqref{diff}, we obtain 
\[ \mu_{\infty}(B)= \mathcal{M}_{\infty}(\mathcal{A})\]
Combining this with Theorem \ref{YXthm},  we complete the proof.
\end{proof}

By Lemma \ref{tran inva} and the reparametrization invariance
of the Maslov index (see Appendix \ref{sec:app-Maslov},
Property I), the transformations in Section 4 preserve the
Maslov index on corresponding finite intervals.
It follows from \eqref{eq:orbit-morse-decomposition} and
Definition \ref{asym-Maslov} that, for a PRE $q(t)$,
\begin{equation}
m^-(q)
=\mathcal M_\infty(\mathcal A^p(\mathcal R_k))
+\mathcal M_\infty(\mathcal A^p(\mathcal R_{ess}))
+\sum_{j=1}^{N-1}\mathcal M_\infty(\mathcal A^p_{\beta_j}).
\end{equation}
Since $\mathcal R_k=\operatorname{diag}(3,0)$, condition (L2)
holds for the Kepler part. By Theorem \ref{index thm 1},
\begin{equation}
\mathcal M_\infty(\mathcal A^p(\mathcal R_k))
=m(\mathcal A^p(\mathcal R_k))
=\mu_\infty(\hat{\mathcal B}^p_k).
\end{equation}
The same holds for the essential part if
$\mathcal R_{ess}+\frac18 I_{2N-4}>0$.
For the spatial part, if $\beta>-\frac18$, then
\[
\mathcal M_\infty(\mathcal A^p_\beta)
=m(\mathcal A^p_\beta)
=\mu_\infty(\hat{\mathcal B}^p_\beta).
\]

Similarly, for an HRE $q(t)$, we have
\begin{equation}
m^-(q)
=\mathcal M_\infty(\mathcal A^h(\mathcal R_k))
+\mathcal M_\infty(\mathcal A^h(\mathcal R_{ess}))
+\sum_{j=1}^{N-1}\mathcal M_\infty(\mathcal A^h_{\beta_j,e}).
\end{equation}
For any $e>1$, condition (L2) holds for all the above
subsystems. Hence, by Theorem \ref{index thm 1},
\begin{equation}
\mathcal M_\infty(\mathcal A^h(\mathcal R_k))
=m(\mathcal A^h(\mathcal R_k))
=\mu_\infty(\hat{\mathcal B}^h_k).
\end{equation}
The same holds for the essential part. Moreover, for any
$\beta\in\mathbb R$, we have
\begin{equation}
\mathcal M_\infty(\mathcal A^h_{\beta,e})
=m(\mathcal A^h_{\beta,e})
=\mu_\infty(\hat{\mathcal B}^h_{\beta,e}).
\end{equation}
This proves \eqref{eq:intro-sum} under the above conditions.

\section{Morse indices of the sta-Hill operator} \label{index s p}
\vspace{1mm}

The PRE-Spatial system (\ref{spa-blow-2}) has been studied by
Hu-Ou-Tang in \cite{HOT}, they obtained the following results of 
the Sturm-Liouville operator (\ref{par-spa-opera}),
\begin{thm}(\cite{HOT})\label{par-beta=1}
    For the parabolic case ($e=1$),  the Morse index of $\mathcal{A}^{p}_{\beta}$ is non-increasing with respect to $\beta \in \mathbb{R}$,
\[
m(\mathcal{A}^{p}_{\beta})=\left\{\begin{array}{ll}
+\infty, & \text { if }\quad \beta\in(-\infty,-1/8), \\
2, & \text { if }\quad \beta\in[-1/8,0),  \\
1, & \text { if }\quad \beta\in[0,1),\\
0, & \text { if }\quad \beta\in[1,+\infty)
\end{array}\right.
\]
and $\mathcal{A}^{p}_{\beta}$ is strictly positive definite for any $\beta>1$. Moreover, when $\beta>-1/8$, $\mathcal{A}^{p}_{\beta}$ is degenerate only at $\beta=0,1$ and $\ker(\mathcal{A}^{p}_{0})=\operatorname{span}\{q^{1/2}(\tau_{1})Q(\tau_{1})\}$, $\ker(\mathcal{A}^{p}_{1})=\operatorname{span}\{q^{3/2}(\tau_{1})\}$, where
$q(\tau_1)=\sqrt{2}/\cosh(\frac{\sqrt{2}\tau_1}{2})$, $Q(\tau_{1})=\sqrt{2}\tanh(\frac{\sqrt{2}\tau_1}{2})$.
\end{thm}
\vspace{1mm}
In this paper, we further study the HRE-Spatial system (\ref{hyp-spa-blow-2}), in order to obtain the main Theorem \ref{spatial main thm} of the Sturm-Liouville operator (\ref{hyp-spa-opera}), we need some lemmas.
\subsection{Degeneracy curves in the hyperbolic case}

\begin{lem}\label{non-decrea}
For the hyperbolic case ($e>1$), the Morse index of $\mathcal{A}^{h}_{\beta,e}$is non-increasing with respect to $\beta \in \mathbb{R}$ and there exists  $\epsilon_{0}(\beta,e)>0$  sufficiently small such that for all $\epsilon\in(0,\epsilon_{0}(\beta,e))$ 
\begin{align*}
   m(\mathcal{A}^{h}_{\beta-\epsilon,e})-m(\mathcal{A}^{h}_{\beta,e})=\nu(\mathcal{A}^{h}_{\beta,e})\leq1.
\end{align*}
\end{lem}
\begin{proof}
The non-increasing property is easy to get from the definition of
$\mathcal{A}^{h}_{\beta,e}$. Moreover, when $e>1$, then HRE-spatial system (\ref{hyp-spa-blow-2}) satisfies conditions (L1) and (L2), hence Lemma \ref{fredholm} and Theorem \ref{YXthm} tell us that $\mathcal{A}^{h}_{\beta,e}$ is Fredholm, $m(\mathcal{A}^{h}_{\beta,e})<+\infty$ and $\nu(\mathcal{A}^{h}_{\beta,e})= \dim(V_{h}^{s}(0)\cap V_{h}^{u}(0))\leq1$, where $V_{h}^{s}(0)$ and $V_{h}^{u}(0)$ are the stable subspace and unstable subspace associated with the HRE-Spatial system (\ref{hyp-spa-blow-2}). If $\mathcal{A}^{h}_{\beta,e}$ is non-degenerate, i.e., $\nu(\mathcal{A}^{h}_{\beta,e})=0$, then there exists an $\epsilon_{0}(\beta)>0$ small enough such that for all $\epsilon\in(0,\epsilon_{0}(\beta))$, there holds $\nu(\mathcal{A}^{h}_{\beta-\epsilon,e})=0$, which implies
$m(\mathcal{A}^{h}_{\beta-\epsilon,e})-m(\mathcal{A}^{h}_{\beta,e})=\nu(\mathcal{A}^{h}_{\beta,e})=0$.
If $\mathcal{A}^{h}_{\beta,e}$ degenerate, i.e., $\nu(\mathcal{A}^{h}_{\beta,e})\neq0$, then there exists a unit vector $x_{\beta,e}(\tau_{2})\in W^{2,2}(\mathbb{R})$ and $\lambda_{\beta,e}=0$ such that 
$\mathcal{A}^{h}_{\beta,e}x_{\beta,e}=\lambda_{\beta,e}x_{\beta,e}$, a direct computation shows that $\frac{\partial\lambda_{\beta,e}}{\partial\beta}>0$,
then there exists $\varepsilon_{0}=\varepsilon_{0}(\beta,e)>0$ small enough such that for all $\varepsilon\in(0,\varepsilon_{0})$, there
holds $m(\mathcal{A}^{h}_{\beta-\epsilon,e})-m(\mathcal{A}^{h}_{\beta,e})=\nu(\mathcal{A}^{h}_{\beta,e})=1.$
\end{proof}
\begin{lem}\label{hyp-beta=1}
    For hyperbolic case ($e>1$), we have $\ker(\mathcal{A}^{h}_{1,e})=\operatorname{span}\{q_{e}^{1/2}(\tau_{2})\}$, where $q_{e}(\tau_{2})=\frac{e^2-1}{e\cosh (\sqrt{e^2-1}\tau_{2})-1}$ and
    \[m(\mathcal{A}^{h}_{0,e})=1,\; m(\mathcal{A}^{h}_{1,e})=0,\]
and $\mathcal{A}^{h}_{\beta,e}$ is strictly positive definite for any $\beta>1$.
\end{lem}
\begin{proof}
    For any $e>1$ and $\beta=1$, a direct computation shows that it admits a solution $(-\frac{1}{2}q_e(\tau_{2})^{\frac{1}{2}}Q_e(\tau_{2}),q_e^{\frac{1}{2}}(\tau_2) )\in V_{h}^u(\tau_2)\cap V_{h}^{s}(\tau_{2})$,  where $V_{h}^{s}(\tau_{2})$ and $V_{h}^{u}(\tau_{2})$ are the stable subspace and unstable subspace associated with the HRE-Spatial system (\ref{hyp-spa-blow-2}), hence 
    $\ker(\mathcal{A}_{1,e}^{h})=\operatorname{span} \{q_{e}^{1/2}\}$, $\beta=1$ is a degenerate curve. Moreover, $q_e^{\frac{1}{2}}(\tau_2) \neq 0$ for all $\tau_2 \in \mathbb{R}$, this implies the path $V_{h}^u(\tau_2)$ has no crossings with $V_d$, then from the Morse index Theorem \ref{index thm 1}, we have $
 m(\mathcal{A}^{h}_{1,e})= \mu_{\infty}(\hat{\mathcal{B}}^{h}_{1,e}) = 0.$
Moreover, when $\beta > 1$, one can see that $\mathcal{A}^{h}_{\beta,e}>\mathcal{A}^{h}_{1,e}\geq0$.

For any $e>1,\beta=0$, a direct computation shows that the HRE-Spatial part (\ref{hyp-spa-blow-2}) has a fundamental solution 
\begin{align*}
   & \hat{\xi}^{h}_{0,e}(\tau_2) =(
        z_1(\tau_2) , z_2(\tau_2))
   = \begin{pmatrix}
   \frac{q_e^{\frac{3}{2}}-q_e^{\frac{1}{2}}+\frac{1}{2}q_e^{-\frac{1}{2}}Q_e^2}{e(e+1)^{\frac{1}{2}}}& \frac{-\frac{1}{2}(q_e^\frac{1}{2}+q_e^{-\frac{1}{2}})Q_e}{\frac{e}{\sqrt{e+1}}}\\
    \frac{q_e^{-\frac{1}{2}}Q_e}{e(e+1)^{\frac{1}{2}}}&\frac{ q_e^{\frac{1}{2}}-q_e^{-\frac{1}{2}}}{\frac{e}{\sqrt{e+1}
    }}
\end{pmatrix}
\\&=\begin{pmatrix}
\frac{\sqrt{e-1}
[e\cosh^2(\sqrt{e^2-1}\tau_2)-2\cosh(\sqrt{e^2-1}\tau_2)+e]}{
2[e\cosh(\sqrt{e^2-1}\tau_2)-1]^{3/2}}
&
-\frac{\sqrt{e+1}\sinh(\sqrt{e^2-1}\tau_2)[e\cosh(\sqrt{e^2-1}\tau_2)+e^2-2]}{2[e\cosh(\sqrt{e^2-1}\tau_2)-1]^{3/2}}
\\
\frac{\sinh(\sqrt{e^2-1}\tau_2)}{\sqrt{e+1}\sqrt{e\cosh(\sqrt{e^2-1}\tau_2)-1}}
&
\frac{e-\cosh(\sqrt{e^2-1}\tau_2)}{\sqrt{e-1}\sqrt{e\cosh(\sqrt{e^2-1}\tau_2)-1}}
\end{pmatrix}
\end{align*}
If $\tau_2=0$, $\hat{\xi}^{h}_{0,e}(0)=I$. We claim that $\sqrt{e+1}z_1(\tau_2) - \sqrt{e-1}z_2(\tau_2) \in V_{h}^u(\tau_2)$. Indeed, by the definitions of $z_1(\tau_2)$ and $z_2(\tau_2)$, we have
\begin{align*}
&\sqrt{e+1}z_1(\tau_2) - \sqrt{e-1}z_2(\tau_2)
\\&= \begin{pmatrix} \frac{\sqrt{e^2-1}[e\cosh^2(\sqrt{e^2-1}\tau_2)-2\cosh(\sqrt{e^2-1}\tau_2)+e +
\sinh(\sqrt{e^2-1}\tau_2)(e\cosh(\sqrt{e^2-1}\tau_2)+e^2-2)]}{
2[e\cosh(\sqrt{e^2-1}\tau_2)-1]^{3/2}}
\\
\frac{\sinh(\sqrt{e^2-1}\tau_2)+\cosh(\sqrt{e^2-1}\tau_2)-e}{\sqrt{
e\cosh(\sqrt{e^2-1}\tau_2)-1}}
\end{pmatrix}\\
&= \begin{pmatrix} 
\frac{\sqrt{e^2-1}[\frac{e}{2}\exp(2\sqrt{e^2-1}\tau_2)+(\frac{e^2}{2}-2)\exp(\sqrt{e^2-1}\tau_2)+\frac{3e}{2}-\frac{e^2}{2}\exp(-\sqrt{e^2-1}\tau_2)]}{2[e\cosh(\sqrt{e^2-1}\tau_2)-1]^{3/2}}
\\
\frac{\exp(\sqrt{e^2-1}\tau_2)-e}{\sqrt{
e\cosh(\sqrt{e^2-1}\tau_2)-1}}
\end{pmatrix}
\end{align*}
As $\tau_2\to-\infty$, we have $\sqrt{e+1}z_1(\tau_2) - \sqrt{e-1}z_2(\tau_2) \to 0$, hence \[ V_{h}^u(\tau_2)=\text{span}\{\sqrt{e+1}z_1(\tau_2) - \sqrt{e-1}z_2(\tau_2) \}\] and for any $e>1$
\[
\{\tau_2\in\mathbb R:V_{h}^u(\tau_2)\cap V_d \neq\{0\}\}=\{\tau_2\in\mathbb{R}| \exp(\sqrt{e^2-1}\tau_2)=e\}=\{\frac{\ln e}{\sqrt{e^2-1}}\}
\]
From the Morse index Theorem \ref{index thm 1}

\[m(\mathcal{A}^{h}_{0,e})= \mu_{\infty}(\hat{\mathcal{B}}^{h}_{0,e})=1.\]
This completes the proof.
\end{proof}
In the following, we study the degenerate curve $\beta(e)$ of $\mathcal{A}^{h}_{\beta, e}$, that is $\nu(\mathcal{A}^{h}_{\beta(e), e})\neq0$. Now, fix $e_0>1$, if we extend $e$ to a sufficiently small complex neighborhood $\Omega_{e_0}$ of $e_0$, then $q_e$ is holomorphic in $\Omega_{e_0}$. Hence $\mathcal{A}^{h}_{\beta,e}$ is holomorphic with respect to $e\in\Omega_{e_0}$, and it satisfies $\mathcal{A}^{h}_{\beta,\bar e}=(\mathcal{A}^{h}_{\beta,e})^{*}$. Since $e_0>1$ is arbitrary, there exists an open complex neighborhood $\Omega$ of $(1,\infty)$ such that $\mathcal{A}^{h}_{\beta,e}$ is holomorphic with respect to $e\in\Omega$(\cite{kato1966} p.365).

Now set
\[
A^{h}(e):=\mathcal{A}^{h}_{\frac{3}{4}(e+1),e}= -\frac{d^2}{d\tau_2^2} +\frac34 q_e(\tau_2)(e+1-q_e(\tau_2)) +\frac14(e^2-1).
\]
For real $e>1$, since $0<q_e(\tau_2)\le e+1$, we have
\[
A^{h}(e)\ge \frac14(e^2-1)I>0.
\]
  
For every fixed $e_0>1$, by taking $\Omega_{e_0}\subset\Omega$ sufficiently small, $A^{h}(e)$ is strictly accretive for every $e\in\Omega_{e_0}$(\cite{kato1966}p.281). That is, there exists a constant $\delta_{e_0}>0$ such that
\[
\Re (A^{h}(e)x,x) \ge \delta_{e_0}\|x\|^2, \quad e\in\Omega_{e_0}
\]    
for any $x$ in the domain $W^{2,2}(\mathbb R)$ of $A^{h}(e)$. We get $A^{h}(e)^{-1/2}$ by the Dunford--Taylor integral(\cite{kato1966},(3.43) in p.282)
\[
A^{h}(e)^{-1/2} = \frac{1}{\pi} \int_0^\infty \mu^{-1/2}(A^{h}(e)+\mu)^{-1}\,d\mu,
\]
which is bounded and holomorphic in $e\in\Omega_{e_0}$(\cite{kato1966}, p.398). Since $e_0>1$ is arbitrary, $A^{h}(e)^{-1/2}$
is bounded and holomorphic on $\Omega$, where $\Omega$ is an open complex neighborhood of $(1,\infty)$.

Let
\bea
B^{h}(e)=A^{h}(e)^{-\frac12}q_e(\tau_2)A^{h}(e)^{-\frac12}.
\eea

\begin{lem} \label{B eigen}
For $e\in\Omega$ and $\beta \neq \frac34(e+1)$, $\mathcal{A}^{h}_{\beta,e}$ is degenerate if and only if
$(\frac{3}{4}(e+1)-\beta)^{-1}$ is an eigenvalue of $B^{h}(e)$.
\end{lem}

\begin{proof}
Suppose for $e\in\Omega$, $\mathcal{A}^{h}_{\beta,e}x=0$ holds for some $0\neq x\in W^{2,2}(\mathbb R)$. Let
$y=A^{h}(e)^{\frac{1}{2}}x$. Since $\mathcal{A}^{h}_{\beta,e} =A^{h}(e)-(\frac34(e+1)-\beta)q_e(\tau_2)$, then we obtain
\begin{align*}
&A^{h}(e)^{\frac12}
\left((\frac34(e+1)-\beta)^{-1}I-B^{h}(e)\right)y \\
&\qquad= (\frac34(e+1)-\beta)^{-1}\left(A^{h}(e)-(\frac34(e+1)-\beta)q_e(\tau_2)\right)x \\
&\qquad= (\frac34(e+1)-\beta)^{-1}\mathcal A^{h}_{\beta,e}x =0.
\end{align*}
Thus $(\frac34(e+1)-\beta)^{-1}$ is an eigenvalue of $B^{h}(e)$.
Conversely, if $((\frac34(e+1)-\beta)^{-1}I-B^{h}(e))y=0$ for some $0\neq y\in L^2(\mathbb R)$, and set $x=A^{h}(e)^{-\frac12}y\neq 0$. The eigenvalue equation implies $x=(\frac34(e+1)-\beta)A^h(e)^{-1}q_ex \in D(A^h(e))=W^{2,2}(\mathbb R)$. Hence $\mathcal{A}_{\beta,e}^h x=0$.
\end{proof}

\begin{lem} \label{analytic}
There exist infinitely many analytic degeneracy curves $(\beta_j(e),e), e\in(1,\infty),j=0,1,2,\dots$. In particular, each $\beta_j(e)$ is a real analytic function in $e\in(1,\infty)$ and $\mathcal{A}^{h}_{\beta_j(e),e}$ is degenerate.
\end{lem}
\begin{proof}
For real $e>1$, $B^{h}(e)$ is positive and self-adjoint.
Since $A^{h}(e)^{-1/2}:L^2(\mathbb R)\to H^1(\mathbb R)$ is a
bounded operator and $q_e(\tau_2)\to 0$ exponentially as
$|\tau_2|\to\infty$, the multiplication operator
\[
q_e^{1/2}:H^1(\mathbb R)\longrightarrow L^2(\mathbb R)
\]
is compact by the local Rellich--Kondrachov compactness theorem
and the decay of $q_e$ at infinity. Hence $B^{h}(e)$ is compact.

From the proof of Lemma \ref{B eigen}, we know that for
$\beta\neq\frac{3}{4}(e+1)$, $x\in\ker(\mathcal{A}^{h}_{\beta,e})$
if and only if
$y=A^{h}(e)^{\frac{1}{2}}x\in
\ker(B^{h}(e)-(\frac{3}{4}(e+1)-\beta)^{-1}I)$.
By Lemma \ref{non-decrea}, $\dim\ker(\mathcal{A}^{h}_{\beta,e})=1$
whenever $\ker(\mathcal{A}^{h}_{\beta,e})\neq\{0\}$.
In this case, we have
$\dim\ker(B^{h}(e)-(\frac{3}{4}(e+1)-\beta)^{-1}I)=1$.
Combining this with the self-adjointness of $B^{h}(e)$, we know
that every nonzero eigenvalue of $B^{h}(e)$ is simple.

Moreover, the operator $B^h(e)$ has infinite rank. Indeed,
for every $0\neq f\in L^2(\mathbb R)$, we have
\begin{align*}
\langle B^h(e)f,f\rangle
&=\langle q_e A^h(e)^{-1/2}f,A^h(e)^{-1/2}f\rangle\\
&=\|q_e^{1/2}A^h(e)^{-1/2}f\|_{L^2}^2>0.
\end{align*}
Thus $\ker B^h(e)=\{0\}$, that is, $B^h(e)$ is injective.
Since $\operatorname{dom} B^h(e)=L^2(\mathbb R)$ is infinite
dimensional, $B^h(e)$ has infinite rank. Consequently, $B^h(e)$
is a positive compact self-adjoint operator of infinite rank.
By the spectral theorem, $B^h(e)$ has infinitely many positive
eigenvalues. We denote them by
\[
\mu_0(e)>\mu_1(e)>\mu_2(e)>\dots>0,\quad
\lim_{j\to\infty}\mu_j(e)=0.
\]
By Lemma \ref{hyp-beta=1} and Lemma \ref{B eigen}, we know that
each $\beta_j(e)$ given by
\[
\beta_j(e)=\frac34(e+1)-\frac{1}{\mu_j(e)},\quad
j=0,1,2,\ldots,\quad \beta_0(e)=1,
\]
is a degeneracy value of $\mathcal{A}^{h}_{\beta,e}$.
The strict monotonicity of $\mathcal A^{h}_{\beta,e}$ with
respect to $\beta$ shows that each degeneracy value $\beta_j(e)$
corresponds to a unique crossing of an eigenvalue through zero.

Since $A^{h}(e)^{-\frac{1}{2}}$ and $q_e$ are holomorphic in
$\Omega$, so is $B^{h}(e)$. On the other hand, $B^{h}(e)$ is
a compact self-adjoint operator for real $e>1$.
Since each $\mu_j(e)$ is simple and $\mu_0(e)>\mu_1(e)>\cdots>0$
for all $e>1$, it follows from \cite{kato1966}
(see Remark 3.11 on p. 393 following Theorem 3.9 on p. 392)
that $\mu_j(e)$ is real analytic in $e\in(1,\infty)$.
This implies that every $\beta_j(e)$ is a real analytic function
of $e$. This completes the proof.
\end{proof}

\subsection{The limit as \texorpdfstring{$e \to 1^+$}{e approaches 1 from above}}
Next, we study the properties of the degenerate curves $(\beta_{i}(e),e)$ as $e\to1^+$. First, we give the correspondence between the solutions of the limit hyperbolic equation (\ref{lim-equ}) as $e \to 1^+$ and the solutions of the parabolic equation (\ref{spa-blow-3-initial}). In general, we have following
transformation lemma.
\begin{lem}\label{tran} Suppose $(y_{1}(t_{2}),x_{1}(t_{2}))^{\mathcal{T}}$ satisfies
    \[\frac{d}{dt_{2}}\begin{pmatrix}
    y_1\\x_1
\end{pmatrix}=J
 \begin{pmatrix}
     1&0 \\0 &f(t_{2})
 \end{pmatrix}\begin{pmatrix}
    y_1\\x_1
\end{pmatrix},\;\frac{dt_{2}}{dt_{1}}=h(t_{1})>0, \]
then after transformation 
\[
\begin{aligned}
 \begin{pmatrix}
    y_2\\x_2
\end{pmatrix} &= F_{2}(h)F_{1}(h) \begin{pmatrix}
    y_1\\x_1
\end{pmatrix}
\end{aligned}
\]
and change the time $t_{2}$ to $t_{1}$, we have
\begin{equation*}
   \frac{d}{dt_1}\begin{pmatrix}
    y_2\\x_2
\end{pmatrix}=J
 \begin{pmatrix}
     1&0 \\0 &-\frac{3}{4}(h^{-1}h')^2+\frac{1}{2}h^{-1}h''+h^2 \tilde{f}
 \end{pmatrix}\begin{pmatrix}
    y_2\\x_2
\end{pmatrix},
\end{equation*}
where
\[F_1(h)=\begin{pmatrix}
    h^{\frac{1}{2}} &0 \\0 &h^{-\frac{1}{2}}
\end{pmatrix},\; F_2(h)=\begin{pmatrix} 1 & -\frac{1}{2}h^{-1}h'\\0&1
\end{pmatrix},\]
and $\tilde{f}(t_{1})=f(t_{2}(t_{1}))$.
\end{lem}
\begin{proof}
First, change time $t_{2}$ to $t_{1}$, then
\[\frac{d}{dt_1}\begin{pmatrix}
    y_1\\x_1
\end{pmatrix}=J
 D\begin{pmatrix}
    y_1\\x_1
\end{pmatrix},\; D=\begin{pmatrix}
     h&0 \\0 &h\tilde{f}
 \end{pmatrix}.\]
Take
\[
\begin{aligned}
 \begin{pmatrix}
    y_2\\x_2
\end{pmatrix} &= F_2F_1 \begin{pmatrix}
    y_1\\x_1
\end{pmatrix}=\begin{pmatrix} h^{\frac{1}{2}} & -\frac{1}{2}h^{-\frac{3}{2}}h'\\0&h^{-\frac{1}{2}}
\end{pmatrix}\begin{pmatrix}
    y_1\\x_1
\end{pmatrix}
\end{aligned}
\]
then from Lemma \ref{sym trans}, we have
\begin{equation*}
   \frac{d}{dt_{1}}\begin{pmatrix}
    y_2\\x_2
\end{pmatrix}=J\Phi_{F_{2}}(\Phi_{F_{1}}(D))
\begin{pmatrix}
    y_2\\x_2
\end{pmatrix} ,
\end{equation*}
direct computation shows that
\begin{align*}
\Phi_{F_{2}}(\Phi_{F_{1}}(D))&=\begin{pmatrix}
    0 &0 \\0 &-\frac{1}{2}[(h')^2h^{-2}-h^{-1}h'']
\end{pmatrix}+\begin{pmatrix}
    1 &0 \\0 &-\frac{1}{4}(h^{-1}h')^2+h^2\tilde{f}
\end{pmatrix}    \\&= \begin{pmatrix}
     1 &0 \\0 &-\frac{3}{4}(h^{-1}h')^2+\frac{1}{2}h^{-1}h''+h^2\tilde{f}
\end{pmatrix}.
\end{align*}   
\end{proof}

\begin{lem} \label{corr}
Consider the HRE-Spatial system (\ref{hyp-spa-blow-2}) with initial time $\hat{\tau}$,
\begin{equation}\label{hyp-blow-3-initial}
\frac{d\hat{\xi}^{h}_{\beta,e}(\tau_{2},\hat{\tau})}{d\tau_{2}}=J\hat{\mathcal{B}}^{h}_{\beta,e}(\tau_{2})\hat{\xi}^{h}_{\beta,e}(\tau_{2},\hat{\tau}),\;\;\hat{\xi}^{h}_{\beta,e}(\hat{\tau},\hat{\tau})=I_{2},
\end{equation}
where 
\[\hat{\mathcal{B}}^{h}_{\beta,e}(\tau_{2})=\begin{pmatrix}
1&0\\0&\frac{3}{4}q_e^2(\tau_2)-\frac{1}{4}(e^2-1)-\beta q_e(\tau_2)
\end{pmatrix},\]
with $q_e(\tau_2)=\frac{e^2-1}{e\cosh (\sqrt{e^2-1}\tau_2)-1},e>1.$ Then as $e \to 1^+$, we have following limit HRE-Spatial system,
\begin{equation}\label{lim-equ}
\frac{d\hat{\xi}^{lim}_{\beta}}{d\tau_{2}}(\tau_{2},\hat{\tau})=J\hat{\mathcal{B}}^{lim}_{\beta}(\tau_{2})\hat{\xi}^{lim}_{\beta}(\tau_{2},\hat{\tau}),\;\;\hat{\xi}^{lim}_{\beta}(\hat{\tau},\hat{\tau})=I_{2},
\end{equation}
where 
\[\hat{\mathcal{B}}^{lim}_{\beta}(\tau_{2})=\begin{pmatrix}
1&0\\0&\frac{3}{(1+\tau_2^2)^2}-\frac{2\beta}{1+\tau_2^2}
\end{pmatrix}.\]
Moreover, $\hat{\mathcal{B}}^{h}_{\beta,e}(\tau_{2})$ converge uniformly to $\hat{\mathcal{B}}^{lim}_{\beta}(\tau_{2})$ on $\mathbb{R}$ and $\hat{\eta}_{\beta}(\tau_{1},\tilde{\tau})$ satisfies
the PRE-spatial system (\ref{spa-blow-2}) with initial time $\tilde{\tau}=\sqrt{2}ln(\hat{\tau}+\sqrt{\hat{\tau}^2+1})$, 
\begin{equation} \label{spa-blow-3-initial}
\frac{d\hat{\eta}_{\beta}(\tau_{1},\tilde{\tau})}{d\tau_{1}}=J\hat{\mathcal{B}}^{p}_{\beta}(\tau_{1})\hat{\eta}_{\beta}(\tau_{1},\tilde{\tau}),\;\hat{\eta}_{\beta}(\tilde{\tau},\tilde{\tau})=I_{2},
\end{equation}
where $\hat{\eta}_{\beta}(\tau_{1},\tilde{\tau})=F(\tau_{1})\hat{\xi}^{lim}_{\beta}(\tau_{2}(\tau_{1}),\hat{\tau})F^{-1}(\tilde{\tau})$, 
\[
F(\tau_{1})=\begin{pmatrix} q^{-\frac{1}{2}} & -\frac{1}{2}q^{\frac{3}{2}}(q^{-1})'\\0&q^{\frac{1}{2}}
\end{pmatrix},\;\tau_2=\sinh (\frac{\tau_1}{\sqrt{2}}),\quad \frac{d\tau_2}{d\tau_1}=\frac{(1+\tau_2^2)^{1/2}}{\sqrt{2}}=q^{-1}(\tau_{1}).
\]
\end{lem}
\begin{proof}
We first prove as $e \to 1^+$, $q_e(\tau_2)\longrightarrow \frac{2}{1+\tau_2^2}$ uniformly for $\tau_2\in\mathbb{R}$. Fix $R>0$, for
$|\tau_2|\leq R$, Taylor's expansion gives   $q_e(\tau_2)\longrightarrow \frac{2}{1+\tau_2^2}$ uniformly on $[-R,R]$.

When $|\tau_2|\geq R$,. Since $\cosh x\geq 1+\frac{x^2}{2}, x\in\mathbb{R}$, we have
$0<q_e(\tau_2) \leq \frac{2}{e\tau_2^2} \leq \frac{2}{\tau_2^2}, \tau_2 \neq 0$. Moreover,
$0<\frac{2}{1+\tau_2^2}\leq\frac{2}{\tau_2^2}$. Hence when \(|\tau_2|\geq R\),
\[
\left|
q_e(\tau_2)-\frac{2}{1+\tau_2^2}
\right|
\leq \frac{4}{\tau_2^2}
\leq \frac{4}{R^2}.
\]

Given \(\varepsilon>0\), choose \(R>0\) sufficiently large such that $\frac{4}{R^2}<\varepsilon$. Combining this, we obtain
$\sup_{\tau_2\in\mathbb{R}}
\left|
q_e(\tau_2)-\frac{2}{1+\tau_2^2}
\right|
<\varepsilon$. Therefore,
$q_e(\tau_2)\longrightarrow\frac{2}{1+\tau_2^2}$ uniformly on \(\tau_2 \in \mathbb{R}\).
Then,
\[-\frac{3}{4}q_e^2+\beta q_e +\frac{1}{4}(e^2-1)\longrightarrow- \frac{3}{(1+\tau_2^2)^2}+\frac{2\beta}{1+\tau_2^2}\]
uniformly on $\mathbb{R}$, hence $\hat{\mathcal{B}}^{h}_{\beta,e}(\tau_{2})$ converge uniformly to $\hat{\mathcal{B}}^{lim}_{\beta}(\tau_{2})$ on $\mathbb{R}$.

In \eqref{lim-equ}, let
$\tau_2=\sinh(\frac{\tau_1}{\sqrt{2}})$.
By \eqref{ps}, we have
\begin{equation}
\frac{d\tau_2}{d\tau_1}
=\frac{1}{\sqrt{2}}
\cosh\left(\frac{\tau_1}{\sqrt{2}}\right)
=q^{-1}(\tau_1),\quad
\frac{2}{1+\tau_2^2}=q^2(\tau_1).
\end{equation}

Applying Lemma \ref{tran} with $h(\tau_{1})=q^{-1}(\tau_{1})$, and $f(\tau_{2})=\frac{3}{(1+\tau_2^2)^2}-\frac{2\beta}{1+\tau_2^2}$. By a direct computation, 
\[-\frac{3}{4}(h^{-1}(\tau_{1})h'(\tau_{1}))^2+\frac{1}{2}h^{-1}(\tau_{1})h''(\tau_{1})+h^2(\tau_{1})\tilde{f}(\tau_{1})
=\frac{15}{16}q^2(\tau_1)-\frac{1}{8}-\beta,
\]
then we obtain the conclusion.
\end{proof}
\begin{lem} \label{m=2}
    For any $-\frac{1}{8}<\beta<0$, there exists $\hat{e}(\beta)>1$ such that for any $e \in (1,\hat{e}(\beta))$ we obtain
    \[
    m(\mathcal{A}^{h}_{\beta, e})=2.
    \]
\end{lem}

\begin{proof}
Consider the fundamental solution $\hat{\xi}^{h}_{\beta,e}(\tau_{2},\hat{\tau})$ of the HRE-Spatial system (\ref{hyp-blow-3-initial}),
take $\hat{\beta}=\frac{1}{2}(\beta-\frac{1}{8})$, then $-\frac{1}{8}<\hat{\beta}<\beta<0.$ 
First, from Theorem \ref{par-beta=1} and the Morse index theorem
\ref{index thm 1}, we have
\begin{align*}
m(\mathcal{A}_{\beta}^{p})=\mathcal{M}_{\infty}(\mathcal{A}_{\beta}^{p})=2,\;
m(\mathcal{A}_{\hat{\beta}}^{p})=\mathcal{M}_{\infty}(\mathcal{A}_{\hat{\beta}}^{p})=2.
\end{align*}
Combining this with Lemma \ref{corr}, we have
\begin{equation}
\begin{aligned}\label{beta}
    \lim\limits_{\hat{\tau} \to -\infty}\mu(V_d, \hat{\xi}^{lim}_{\beta}(\tau_2, \hat{\tau})V_d;[\hat{\tau},-\hat{\tau}])&=\lim\limits_{\hat{\tau} \to -\infty}\mu(V_d, \hat{\eta}_{\beta}(\tau_{1},\tilde{\tau})V_d;[\tilde{\tau},-\tilde{\tau}])\\&=\mathcal{M}_{\infty}(\mathcal{A}_{\beta}^{p})+1\\&=3,
\end{aligned}
\end{equation}
Similarly, we have
\begin{equation}\label{hat-beta}
\begin{aligned}
    &\lim\limits_{\hat{\tau} \to -\infty}\mu(V_d, \hat{\xi}^{lim}_{\hat{\beta}}(\tau_2, \hat{\tau})V_d;[\hat{\tau},-\hat{\tau}])=\mathcal{M}_{\infty}(\mathcal{A}_{\hat{\beta}}^{p})+1=3.
    \end{aligned} 
\end{equation}
where $\hat{\xi}^{lim}_{\beta}(\tau_{2},\hat{\tau})$ satisfies the limit HRE-Spatial system (\ref{lim-equ}) and $\hat{\eta}_{\beta}(\tau_{1},\tilde{\tau})$ satisfies the PRE-spatial system (\ref{spa-blow-3-initial}).
From (\ref{beta}), we can take $-\infty<\hat{\tau}_{0}(\beta)<0$ such that  
\begin{equation} \label{lim}
    \begin{aligned}
       \lim\limits_{\hat{\tau} \to -\infty}\mu(V_d, \hat{\xi}^{lim}_{\beta}(\tau_2, \hat{\tau})V_d;[\hat{\tau},-\hat{\tau}]) = \mu(V_d, \hat{\xi}^{lim}_{\beta}(\tau_2, \hat{\tau}_{0}(\beta))V_d;[\hat{\tau}_{0}(\beta),-\hat{\tau}_{0}(\beta)])=3
    \end{aligned}
\end{equation}
and $\hat{\xi}^{lim}_{\beta}(-\hat{\tau}_{0}, \hat{\tau}_{0})V_d \pitchfork V_d$.

Based on Lemma \ref{corr}, from the homotopy property, we can find $e_1(\hat{\tau}_{0})=:\hat{e}_{1}(\beta) >1$ such that for any $e \in (1,\hat{e}_{1}(\beta))$, we have 
\begin{equation} \label{e 1}
    \mu(V_d, \hat{\xi}^{h}_{\beta,e}(\tau_{2},\hat{\tau}_{0})V_d;[\hat{\tau}_{0}(\beta),-\hat{\tau}_{0}(\beta)])=\mu(V_d, \hat{\xi}^{lim}_{\beta}(\tau_2, \hat{\tau}_{0}(\beta))V_d;[\hat{\tau}_{0}(\beta),-\hat{\tau}_{0}(\beta)])=3.
\end{equation}
On the other hand, a direct estimate gives
\begin{equation}
    \begin{aligned}
       & -\frac{3}{4}q_e^2(\tau_2)+\frac{1}{4}(e^2-1)+\beta q_e(\tau_2)-(-\frac{3}{(1+\tau_2^2)^2}+\frac{2\hat{\beta}}{1+\tau_2^2}) \\&\geq\frac{(-\frac{3}{4}(e+3)+\beta)(e-1)+\beta+\frac{1}{8}}{1+\tau_2^2}
    \end{aligned}
\end{equation}
since $\beta+\frac{1}{8}>0$, there exists $\hat{e}_{2}(\beta)>1$ such that for any $e\in (1,\hat{e}_{2}(\beta))$, we have $(-\frac{3}{4}(e+3)+\beta)(e-1)+\beta+\frac{1}{8}>0$, hence for $\forall e \in (1,\hat{e}_{2}(\beta))$, we have 
\begin{equation} \label{mon}
    \hat{\mathcal{B}}^{h}_{\beta,e}\leq\hat{\mathcal{B}}^{lim}_{\hat{\beta}}, \forall \tau_2 \in \mathbb{R},
\end{equation}

From the above analysis, we take $\hat{e}(\beta)=\min\{\hat{e_1}(\beta),\hat{e_2}(\beta)\}$, then for any $e\in (1,\hat{e}(\beta))$, we have (\ref{e 1}) and (\ref{mon}) hold.
In the following, we can give our estimate.
First, for any $e\in (1,\hat{e}(\beta))$, we have 
\begin{equation}
\begin{aligned}
  m(\mathcal{A}^{h}_{\beta,e})+1 &= \lim\limits_{\hat{\tau} \to -\infty}\mu(V_d, \hat{\xi}^{h}_{\beta,e}(\tau_{2},\hat{\tau})V_d;[\hat{\tau},-\hat{\tau}]) \\&\leq \lim\limits_{\hat{\tau} \to -\infty}\mu(V_d, \hat{\xi}^{lim}_{\hat{\beta}}(\tau_2, \hat{\tau})V_d;[\hat{\tau},-\hat{\tau}])\\&=3,
\end{aligned}
\end{equation}
where the first equality follows from the Morse index Theorem \ref{index thm 1}, the second inequality follows from \eqref{mon}, and the last equality follows from \eqref{hat-beta}.

Second, for any $e\in (1,\hat{e}(\beta))$, we have
\begin{equation}
\begin{aligned}
  m(\mathcal{A}^{h}_{\beta,e})+1 &= \lim\limits_{\hat{\tau} \to -\infty}\mu(V_d,\hat{\xi}^{h}_{\beta,e}(\tau_{2},\hat{\tau})V_d;[\hat{\tau},-\hat{\tau}]) \\&\geq  \mu(V_d, \hat{\xi}^{h}_{\beta,e}(\tau_{2},\hat{\tau}_{0}(\beta))V_d;[\hat{\tau}_{0}(\beta),-\hat{\tau}_{0}(\beta)]) \\&= \mu(V_d, \hat{\xi}^{lim}_{\beta}(\tau_2, \hat{\tau}_{0}(\beta))V_d;[\hat{\tau}_{0}(\beta),-\hat{\tau}_{0}(\beta)]) \\&=3
\end{aligned}
\end{equation}
where the third equality follows from equation (\ref{e 1}) and the last follows from \eqref{lim}. Hence, we have 
\begin{equation}
    m(\mathcal{A}^{h}_{\beta,e})=2, \;\forall \;e\in (1,\hat{e}(\beta)), \; -\frac{1}{8}<\beta<0.
\end{equation}
\end{proof}

\begin{lem} \label{m=infty}
 For any $\beta < -1/8$, 
\begin{equation}
    \lim_{e \to 1^+} m(\mathcal{A}^{h}_{\beta, e}) = +\infty
\end{equation}
\end{lem}
\begin{proof}
By Lemma \ref{corr}, as $e \to 1^+$, $V^{h}_{\beta, e}(\tau_2) := \frac{3}{4} q_e^2(\tau_2) - \frac{e^2 - 1}{4} - \beta q_e(\tau_2)$ converges uniformly  to
\begin{equation*}
    V^{lim}_{\beta}(\tau_2) = \frac{3}{(1+\tau_2^2)^2} - \frac{2\beta}{1+\tau_2^2}.
\end{equation*}
Since $\beta < -\frac{1}{8}$, we have $-2\beta > \frac{1}{4}$, we can choose $c_0$ and $c_1$ satisfies $\frac{1}{4} < c_0 < c_1 < -2\beta.$
Since $\tau_2^2V^{lim}_{\beta}(\tau_2)\to-2\beta$ as $\tau_2 \to \infty$, there exists $\tau_* > 0$ large enough such that
\begin{equation} \label{eq:lower_bound_inf}
    V_{\beta}^{lim}(\tau_2) \ge \frac{c_1}{\tau_2^2} \quad \text{for all } \tau_2 \ge \tau_*.
\end{equation}
Let $N$ be a fixed large number, We define $I_N := [\tau_*, \tilde{\tau}(N)]$, since $V^{h}_{\beta, e}(\tau_2)$ converges uniformly to $V_{\beta}^{lim}(\tau_2)$ on $I_N$ as $e \to 1^+$, for $\varepsilon = \frac{c_1 - c_0}{\tilde{\tau}^2(N)} > 0$, there exists $e_N > 1$ such that for any $1 < e < e_N$
\begin{equation}
    V^{h}_{\beta, e}(\tau_2) \ge V^{lim}_{\beta}(\tau_2) - \varepsilon \ge \frac{c_1}{\tau_2^2} - \frac{c_1 - c_0}{\tilde{\tau}^2(N)} \geq \frac{c_0}{\tau_2^2}  \quad \text{for all } \tau_2 \in I_N.
\end{equation}
Therefore, we obtain that 
\begin{equation}
\hat{\mathcal{B}}^{h}_{\beta,e}(\tau_2)
\geq
\mathcal{B}_0(\tau_2) \quad \text{for all } \tau_2 \in I_N ,\; \text{where} \; \mathcal{B}_0(\tau_2)=\begin{pmatrix}
1 & 0\\
0 & c_0/\tau_2^2
\end{pmatrix}
\end{equation}
By the monotone property of the Maslov index, 
\begin{equation}
    \mu(V_d,\hat{\xi}^{h}_{\beta,e}(\tau_{2},\tau_*)V_d,\tau_2 \in I_N) \geq 
\mu(V_d,\xi_0(\tau_2, \tau_*)V_d,\tau_2 \in I_N)
\end{equation}
where $\xi_0(\tau_2,\tau_*)$ satisfy 
\begin{equation} 
    \begin{cases}
    \xi_0'(\tau_2,\tau_*)=J\mathcal{B}_0(\tau_2)\xi_0(\tau_2,\tau_*) \\
        \xi_0(\tau_*,\tau_*)=I
    \end{cases}
\end{equation}
Letting $\xi_0(\tau_2, \tau_*)V_d=(y(\tau_2),x(\tau_2))^T$ and we can choose $\tilde{\tau}(N)$ such that $x(\tilde{\tau}(N)) \neq 0$, then 
\begin{equation}
    \mu(V_d,\xi_0(\tau_2, \tau_*)V_d,\tau_2 \in I_N) = \#\{\tau_2: x(\tau_2)=0, \tau_2 \in I_N\}
\end{equation}\
Direct computations show that $x(\tau_2)$ satisfies 
\begin{equation} \label{x equation}
    \begin{cases}
        x''(\tau_2) + \frac{c_0}{\tau_2^2} x(\tau_2) = 0 \\
        x(\tau_*) = 0 \\
        x'(\tau_*) = 1.
    \end{cases}
\end{equation}
Solving \eqref{x equation}, we obtain the solution
\begin{equation}
    x(\tau_2) = \frac{\sqrt{\tau_* \tau_2}}{\sqrt{c_0-\frac{1}{4}}} \sin(\sqrt{c_0-\frac{1}{4}} \log \frac{\tau_2}{\tau_*}).
\end{equation}
            
Thus,\begin{equation}
\#\{\tau_2: x(\tau_2)=0, \tau_2 \in I_N\} =\bigg[\frac{\sqrt{c_0-\frac{1}{4}}}{\pi} \log \frac{\tilde{\tau}(N)}{\tau_*}\bigg]+1
\end{equation}
By choosing $\tilde{\tau}(N)$ large enough such that $\bigg[\frac{\sqrt{c_0-\frac{1}{4}}}{\pi} \log \frac{\tilde{\tau}(N)}{\tau_*}\bigg] \geq N$.

Therefore, for every sufficiently large $N$, there exists $e_N>1$ such that $1<e<e_N$, we have $\forall \tau_2 \in I_N=[\tau_*, \tilde{\tau}(N)]$ 
\begin{equation}
\mu(V_d,\hat{\xi}^{h}_{\beta,e}(\tau_2, \tau_*)V_d,\tau_2 \in I_N) \geq N +1  
\end{equation}
Using Theorem \ref{index thm 1}, we have
\begin{equation}
m(\mathcal{A}^{h}_{\beta,e})=\mathcal{M}_{\infty}(\mathcal{A}^{h}_{\beta,e}) \geq \mu(V_d,\hat{\xi}^{h}_{\beta,e}(\tau_2, \tau_*)V_d,\tau_2 \in I_N)-1 \geq  N.   
\end{equation}
This completes the proof.
\end{proof}
Combining the above lemmas, we can prove the main theorem of 
the HRE-Spatial system (\ref{hyp-spa-blow-2}).
\begin{proof}[\textbf{Proof of Theorem \ref{spatial main thm}:}]
The existence of degenerate curves follows from Lemma \ref{analytic}. Lemma \ref{hyp-beta=1} tells us that
when $\beta>1$, $\mathcal{A}^{h}_{\beta,e}$ has no degenerate curves and the first degenerate curve is $\beta_{0}(e)=1$. From
 the monotonicity Lemma \ref{non-decrea}, for $\beta\in[\beta_{j}(e),\beta_{j-1}(e))$, we know
$m(\mathcal{A}^{h}_{\beta,e})=j$,
combining this with Lemma \ref{m=2}, we have
\[\lim\limits_{e \to 1^+}\beta_1(e)=0,\;\varlimsup_{e \to 1^+}\beta_j(e)\leq-1/8,\; \text{for}\; j\geq2.\]
Furthermore, if 
$\varliminf_{e \to 1^+}\beta_{j_{0}}(e)<-1/8$ for some $j_{0}\geq2$, then for any $\varliminf_{e \to 1^+}\beta_{j_{0}}(e)<\beta<-1/8$, there exists $e_k \to 1^+$ such that $\beta_{j_0}(e_k)<\beta$ for any sufficiently large $k$, then $m(\mathcal{A}^{h}_{\beta,e_k})\leq j_{0}$, this contradict with
Lemma \ref{m=infty}. Therefore, we have $\varliminf_{e \to 1^+}\beta_{j}(e)\geq-1/8$ for any $j\geq2$, then
\[\lim\limits_{e \to 1^+}\beta_j(e)=-1/8,\; \text{for}\; j\geq2.\]
This completes the proof.
\end{proof}

\section{The Morse indices of the  planar part} \label{index s plane}
In the following, we continue to study the Morse index of the planar part of PRE and HRE. From the decomposition formulas (\ref{par-oper-decom}) of Remark \ref{par-dec-rem} and (\ref{hyp-oper-decom}) of Remark \ref{hyp-dec-rem}, we need to study the Morse index of the Sturm-Liouville operators,
$$\mathcal{A}^p(\mathcal{R}_{c}), \mathcal{A}^p(\mathcal{R}_{k}), \mathcal{A}^p(\mathcal{R}_{ess})$$ for PRE and $$\mathcal{A}^h(\mathcal{R}_{c}), \mathcal{A}^h(\mathcal{R}_{k}), \mathcal{A}^h(\mathcal{R}_{ess})$$ for
HRE. For  $\mathcal{A}^p(\mathcal{R}_{c})$ and $\mathcal{A}^h(\mathcal{R}_{c})$,
It is easy to obtain their Morse index from the results of the
spatial part, we have
\begin{cor} For the PRE and HRE,
\[
m(\mathcal{A}^p(\mathcal{R}_{c}))=0,m(\mathcal{A}^h(\mathcal{R}_{c}))=0.
\]
\end{cor}
\begin{proof} 
Recall that $\mathcal{R}_{c}=I_{2}$, hence
\[\mathcal{A}^p(\mathcal{R}_{c}) = -\frac{d^2}{d\tau_1^2}I_{2} - \frac{15}{16} q(\tau_1)^2I_{2} +\frac{1}{8}I_{2}+I_{2}=\mathcal{A}^{p}_{\beta}\oplus\mathcal{A}^{p}_{\beta},\]
and
\[
\mathcal{A}^h(\mathcal{R}_{c}) = -\frac{d^2}{d\tau_2^2}I_{2} - \frac{3}{4} q_{e}(\tau_2)^2I_{2} +\frac{1}{4}(e^2-1)I_{2}+q_{e}(\tau_{2})I_{2}=\mathcal{A}^{h}_{\beta,e}\oplus\mathcal{A}^{h}_{\beta,e},
\]
where $\beta=1$. Moreover, from Theorem \ref{par-beta=1} and Lemma \ref{hyp-beta=1}, we know $m(\mathcal{A}^{p}_{1})=0$ and $m(\mathcal{A}^{h}_{1,e})=0$, hence we get our results.
\end{proof}
\subsection{The index of the planar Kepler problem}
First, we need to study the fundamental solution of Kepler orbit. From (\ref{ga3e}), we know
\bea \dot{\ga}_{k}(\theta)=JB_{k}(\theta)\ga_{k}(\theta),  \quad  \ga_k(0)=I_{4}, \label{kep}
\eea 

where
\[
B_{k}(\theta) =
\begin{pmatrix}
I_2 & -J_2 \\
J_2 & I_2 - \frac{\mathcal{R}_{k}}{1 + e\cos\theta}
\end{pmatrix}, \quad
\mathcal{R}_{k} =
\begin{pmatrix}
3 & 0 \\
0 & 0
\end{pmatrix}.
\]
According to \cite[Theorem 3.2]{hu2025quantitative}, 
the following solutions satisfy the linear system \eqref{kep}, \begin{equation}
    \begin{split}
        \xi_1(\theta) &= (-1 - e\cos\theta - e^2\sin^2\theta, -e\sin\theta - e^2\sin\theta\cos\theta, e\sin\theta + e^2\cos\theta\sin\theta, (1 + e\cos\theta)^2)^T \\
        \xi_2(\theta)&= (-1,0,0,1)^T\\
        \xi_3(\theta)
        &=(\cos\theta + e(1 + \sin^2\theta), \sin\theta(1 + e\cos\theta), -\sin\theta(1 + e\cos\theta), -2\cos\theta - e(1 + \cos^2\theta))^T\\
        \xi_4(\theta)&=(\sin\theta - e\sin\theta\cos\theta, e\sin^2\theta - \cos\theta, \cos\theta + e\cos^2\theta, -2\sin\theta - e\sin\theta\cos\theta)^T\\
        \xi_5(\theta)
        &=(\frac{e\sin\theta}{1+e\cos\theta} - \rho_0(e,\theta)(1 + e\cos\theta + e^2\sin^2\theta), \frac{1}{3} - \rho_0(e,\theta)(e\sin\theta + e^2\sin\theta\cos\theta),\\ &  \qquad-\frac{2}{3} + \rho_0(e,\theta)(e\sin\theta + e^2\cos\theta\sin\theta), \rho_0(e,\theta)(1 + e\cos\theta)^2)^T
    \end{split}
\end{equation}
where $\rho_0(e,\theta) = \int_0^\theta \frac{d\tau}{(1 + e\cos\tau)^2}.$
\begin{lem}
    For $e=0$, $\xi_1(\theta),\xi_3(\theta),\xi_4(\theta),\xi_5(\theta)$ are linearly independent and form a fundamental basis.
    For $e\neq 0, 1$, $\xi_1(\theta),\xi_2(\theta),\xi_4(\theta),\xi_5(\theta)$ are linearly independent and form a fundamental basis. For $e=1$,  $\xi_1(\theta),\xi_2(\theta),\xi_4(\theta)$ are linearly independent.
\end{lem}
\begin{proof}
   It suffices to verify at $\theta=0$ the linear independence asserted in each case of the Lemma. By direct computation, 
for $\theta=0$,
\begin{equation}
    \begin{split}
        &\xi_1(0)=(-1-e,0, 0 ,(1+e)^2)^T,\;\; \xi_2(0)=(-1, 0, 0, 1)^T,\\
         &\xi_3(0)= (1+e, 0, 0, -2(1+e))^T, \;\; \xi_4(0)= (0,-1,1+e,0)^T\\
         &\xi_5(0)=(0,\frac{1}{3},-\frac{2}{3},0)^T
    \end{split}
\end{equation}
Then for $e\neq 0$, $\xi_3(\theta) \in span\{\xi_1(\theta), \xi_2(\theta)\} $, $\xi_2(0)$ and $\xi_3(0)$ are also linearly independent. $\xi_1(0)$ and $\xi_2(0)$ are linearly dependent if and only if $e=0$, and $\xi_1(0)$ and $\xi_3(0)$ are linearly dependent if and only if $e=1$, $\xi_4(0)$ and $\xi_5(0)$ are  linearly dependent if and only if $e=1$.
This completes the proof.
\end{proof}

\begin{lem}
\label{lem: J orthogonal xi} \bea \omega(\xi_1, \xi_5)=\frac{1-e^2}{3} \eea
For any $1 \le i < j \le 4$, if $(i,j) \notin \{(2,4) , (3,4)\}$, $\lan J \xi_i(\theta), \xi_j(\theta) \ran =0$. Meanwhile
\begin{equation*}
\lan J \xi_2(\theta), \xi_4(\theta) \ran \begin{cases}
=0, \; & \text{ if } e =0, \\
\ne 0, \; & \text{ if } e \ne 0,
\end{cases} \;\; \forall \theta \in (\theta^-, \theta^+),
\end{equation*}
and
\begin{equation*}
\lan J \xi_3(\theta), \xi_4(\theta) \ran \begin{cases}
=0, \; & \text{ if } e =1, \\
\ne 0, \; & \text{ if } e \ne 1,
\end{cases} \;\; \forall \theta \in (\theta^-, \theta^+).
\end{equation*}
\end{lem}






\textbf{1) The parabolic case:} In  \cite{HY18}, Hu and Yu studied Morse index of zero energy orbits in  the anisotropic Kepler planar problem, and they had proved the Morse index of parabolic orbit for the Kepler problem is zero, here we give a more direct proof. From the blow up
transformation (\ref{blow-1}) and Remark \ref{par-dec-rem}, we know
\bea\label{kep-blow-1}
\frac{d\tilde{\ga}^{p}_{k}}{d\tau_{1}}(\tau_{1})=J\tilde{\mathcal{B}}^{p}_{k}(\tau_{1})\tilde{\ga}^{p}_{k}(\tau_{1}),\;\tilde{\ga}^{p}_{k}(0)=I_{4},
\eea
where $\tilde{S}^{p}(\tau_{1})=diag(q^{\frac{1}{2}}I,q^{-\frac{1}{2}}I)$, $\tilde{\ga}^{p}_k(\tau_{1})=\tilde{S}^{p}(\tau_{1})\ga_{k}(\theta(\tau_{1}))\tilde{S}^{p}(0)^{-1}$ and
\[\tilde{\mathcal{B}}^{p}_{k}(\tau_{1}):=\Phi_{\tilde{S}^{p}}(\mathcal{B}^{p}_{k})= \left( \begin{array}{cccc} I_{2} & \frac{Q}{4}I_2-qJ_{2} \\
\frac{Q}{4}I_2+qJ_{2} & q^2I_{2}-\mathcal{R}_{k} \end{array}\right).\]
Then $\eta_i(\tau_1)= \tilde{S}^{p}(\tau_1) \xi_i(\tau_1)$, $i=1, \dots, 4$ are  solutions of  \eqref{kep-blow-1}, where
\begin{equation*}
\begin{cases}
\eta_1 (\tau_1)&=(-q^{\frac52}(3-q^2),-q^{\frac72}Q, q^{\frac52}Q,q^{\frac72})^T\\
\eta_2 (\tau_1)&= (-q^{\frac12},0,0,q^{-\frac12})^T \\
\eta_3 (\tau_1)&= (q^{\frac52}(3-q^2),q^{\frac72}Q,-q^{\frac52}Q,-q^{\frac72})^T\\
\eta_4(\tau_1) &=(2q^{\frac32}Q-q^{\frac72}Q, q^{\frac12}(1+q^2-q^4),q^{\frac32}(q^2-1),-q^{\frac12}Q(q^2+1))^T
\end{cases}
\end{equation*}
Since $\eta_1$ and $\eta_4$ are linearly independent and satisfy $\lim_{\tau\to-\infty} \eta_i=0$ for $i=1,4$, we know that the unstable subspace of system (\ref{kep-blow-1}) is \bea \label{paum} V^{u}_{p}(\mathcal{R}_{k},\tau_1) = \text{Span}\{\eta_1(\tau_1), \eta_4(\tau_1)\}. \eea
Then we have
\begin{thm}\label{par-kep}
The Morse index of the parabolic Kepler solution is zero, that is
\[
m(\mathcal{A}^p(\mathcal{R}_{k}))=0.
\]
\end{thm}
\begin{proof}
Let $e_{1}=(1,0,0,0)^{T}, e_{2}=(0,1,0,0)^{T}$, a direct computation gives 
\begin{align*}
    f(\tau_1)& :=\det(e_{1},e_{2},\eta_{1},\eta_{4})\\
&= \det \begin{pmatrix}
                    q^{\frac52}Q & q^{\frac32}(q^2-1) \\
                     q^{\frac72}& -q^{\frac12}Q(q^2+1) \\
        \end{pmatrix}\\
&= -2q^3(\tau_1).
\end{align*}
Since $q(\tau_1)>0$ for any $\tau_1 \in \mathbb{R}$, hence $f(\tau_1)<0$ in $\mathbb{R}$. We have 
\[V^{u}_{p}(\mathcal{R}_{k},\tau_1) \cap V_d =\{0\}, \forall \tau_1 \in \mathbb{R}\]

By Definition \ref{asym-Maslov},
\[\mu_{\infty}(\tilde{\mathcal{B}}^{p}_{k}(\tau_{1}))=\lim\limits_{\hat{\tau}\to -\infty} \mu (V_d,V^{u}_{p}(\mathcal{R}_{k},\tau_1);[\hat{\tau},-\hat{\tau}])=0\]
From the Morse index Theorem \ref{index thm 1} and Lemma  \ref{tran inva}, we have
\bea
m(\mathcal{A}^p(\mathcal{R}_{k}))=\mu_{\infty}(\hat{\mathcal{B}}^{p}_{k}(\tau_{1}))=\mu_{\infty}(\tilde{\mathcal{B}}^{p}_{k}(\tau_{1}))=0,
\eea         
\end{proof}

\textbf{2) The hyperbolic case:} 
From the blow up
transformation (\ref{hyp-blow-1}) and Remark \ref{hyp-dec-rem}, we know
\bea\label{kep-hyp-blow-1}
\frac{d\tilde{\ga}^{h}_{k}}{d\tau_{2}}(\tau_{2})=J\tilde{\mathcal{B}}^{h}_{k}(\tau_{2})\tilde{\ga}^{h}_{k}(\tau_{2}),\;\tilde{\ga}^{h}_{k}(0)=I_{4},
\eea
where $\tilde{S}^{h}=diag(q_{e}^{\frac{1}{2}}I,q_{e}^{-\frac{1}{2}}I)$, $\tilde{\ga}_{k}^h(\tau_{2})=\tilde{S}^{h}(\tau_{2})\ga_{k}(\tau_{2})\tilde{S}^{h}(0)^{-1}$ and
 \[\tilde{\mathcal{B}}^{h}_{k}:=\Phi_{\tilde{S}^{h}}(\mathcal{B}^{h}_{k})= \left( \begin{array}{cccc} I_{2} & \frac{Q_{e}}{2}I_2-q_{e}J_{2} \\
\frac{Q_{e}}{2}I_2+q_{e}J_{2} & q_{e}^2I_{2}-q_{e}\mathcal{R}_{k} \end{array}\right).\]


Then $\eta_i(\tau_2)= \tilde{S}^{h}(\tau_2) \xi_i(\tau_2)$, $i=1, \dots, 4$ are  solutions of  \eqref{kep-hyp-blow-1}, where
\begin{equation*}
\begin{cases}
\eta_1 (\tau_2)&=(-q_e^{1/2}(q_e+Q_e^2),-q_e^{3/2}Q_e,q_e^{1/2}Q_e,q_e^{3/2})^T\\
\eta_2 (\tau_2)&= (-q_e^{1/2},0,0,q_e^{-1/2})^T \\
\eta_3 (\tau_2)&= (q_e^{1/2}(q_e+Q_e^2-1+e^2),q_e^{3/2}Q_e,-q_e^{1/2}Q_e,q_e^{-\frac{1}{2}}(1-e^2-q_e^2))^T\\
\eta_4(\tau_2) &=(q_e^{1/2}Q_e(2-q_e),q_e^{1/2}(Q_e^2-q_e+1),q_e^{1/2}(q_e-1),-q_e^{-\frac{1}{2}}Q_e(q_e+1))^T
\end{cases}
\end{equation*}
Obviously $\lim_{\tau_2 \to -\infty} \eta_1(\tau_2)=0$. Moreover we show that
\begin{lem}
    $\eta_6(\tau_2):=-\sqrt{e^2-1}\eta_2 (\tau_2)+\eta_4(\tau_2) \to 0$, as $\tau_2 \to -\infty$.
\end{lem}
\begin{proof}
Since $\frac{1}{2}(q_e^2+Q_e^2)-q_e=\frac{e^2-1}{2}$, By a simple computation,
\[\eta_6(\tau_2)=q_e^{1/2}(Q_e(2-q_e)+\sqrt{e^2-1},Q_e^2-q_e+1,q_e-1,-Q_e-\frac{\sqrt{e^2-1}+Q_e}{q_e})^T\]
As $\tau_2 \to -\infty$, $q_e(\tau_2) \to 0$, $Q_e(\tau_2)\to -\sqrt{e^2-1}$, and $Q_e=-\sqrt{e^2-1+2q_e-q_e^2}$, we have
\begin{align*}
    \frac{\sqrt{e^2-1}+Q_e}{q_e}&=\frac{\sqrt{e^2-1}-\sqrt{e^2-1+2q_e-q_e^2}}{q_e}\\&=\frac{q_e-2}
{\sqrt{e^2-1}+\sqrt{e^2-1+2q_e-q_e^2}} \to -\frac{1}{\sqrt{e^2-1}}, \quad \text{as  } \tau_2 \to -\infty
\end{align*}
then $\eta_6(\tau_2) \to 0$, as $\tau_2 \to -\infty$.
\end{proof}
Then  the unstable subspace of system (\ref{kep-hyp-blow-1}) is
\bea \label{hyum}
V^{u}_{h}(\mathcal{R}_{k},\tau_2)= \text{span}\{\eta_1(\tau_2), \eta_6(\tau_2)\}. 
\eea
\begin{thm}\label{hyp-kep}
The Morse index of the hyperbolic Kepler solution is zero, that is
\[
m(\mathcal{A}^h(\mathcal{R}_{k}))=0.
\]
\end{thm}
\begin{proof}
Let $e_{1}=(1,0,0,0)^{T}, e_{2}=(0,1,0,0)^{T}$, a direct computation gives 
\begin{align*}
    f(\tau_2)& :=\det(e_{1},e_{2},\eta_{1},\eta_{6})\\
&= \det \begin{pmatrix}
                    q_e^{1/2}Q_e &q_e^{1/2}( q_e-1 )\\
                     q_e^{3/2}&-\frac{Q_e(q_e+1)+\sqrt{e^2-1}}{\sqrt{q_e}}
                      \\
        \end{pmatrix}\\
&= -(e^2 + 1)q_e - (e^2 - 1) - \sqrt{e^2 - 1} Q_e\\ 
&=  -(e^2 + 1)q_e- \sqrt{e^2 - 1}( \sqrt{e^2 - 1}+Q_e)
\end{align*}
If $Q_e(\tau_2)\geq-\sqrt{e^2 - 1}$, then $\sqrt{e^2 - 1}+Q_e\geq0$, hence $f(\tau_2)<0$. If $Q_e(\tau_2)<-\sqrt{e^2 - 1}$, by \eqref{hpq}, we have $Q_e^2-(e^2-1)=q_e(2-q_e)$ and 
\[
- \sqrt{e^2 - 1}(\sqrt{e^2 - 1}+Q_e)=\frac{ \sqrt{e^2 - 1}q_e(2-q_e)}{ \sqrt{e^2 - 1}-Q_e}<\frac{q_e(2-q_e)}{2}<q_e
\]
Hence $f(\tau_2)<-e^2q_e<0, \forall \tau_2 \in \mathbb{R}$, which implies 
\[V^{u}_{h}(\mathcal{R}_{k},\tau_2)\cap V_{d}=\{0\}\]

By Definition \ref{asym-Maslov},
\[\mu_{\infty}(\tilde{\mathcal{B}}^{h}_{k}(\tau_{2}))=\lim\limits_{\hat{\tau}\to -\infty} \mu (V_d,V^{u}_{h}(\mathcal{R}_{k},\tau_2);[\hat{\tau},-\hat{\tau}])=0\]
From the Morse index Theorem \ref{index thm 1} and Lemma  \ref{tran inva}, we have
\bea
m(\mathcal{A}^h(\mathcal{R}_{k}))=\mu_{\infty}(\hat{\mathcal{B}}^{h}_{k}(\tau_{2}))=\mu_{\infty}(\tilde{\mathcal{B}}^{h}_{k}(\tau_{2}))=0,
\eea  
\end{proof}
\subsection{The index of the essential part.}
From Section \ref{sec-homographic}, we know $\mathcal{R}_{ess}=I+\mathcal{D}_{ess}$, where $\mathcal{D}_{ess}=\frac{1}{\lambda}A^\mathcal{T}D^2U(a)A\big|_{w\in\mathbb{R}^{k}}$ 
depends on the central configuration, in general it is very complicated and it is difficult to obtain generic conclusions. In the following, we prove Theorem \ref{thm 3} and apply this to several typical classes of ERE, PRE and HRE.

\begin{proof} [\textbf{Proof of Theorem \ref{thm 3}:}]
We only prove the hyperbolic case $e>1$, the other cases are similar. The hypothesis gives
\[
\mathcal{A}^h(\mathcal{R}_{ess}) \geq 
\lambda\bigoplus_{j=1}^{N-2}\mathcal{A}^h(R_j\mathcal R_k R_j^T)+(1-\lambda)\mathcal{A}^h(I_{2N-4})
\]
Since $\mathcal{A}^h(R_j \mathcal{R}_k R_j^T) = R_j \mathcal{A}^h(\mathcal{R}_k)R_j^T$, then by Theorem \ref{hyp-kep}, we know \[m(\mathcal{A}^h(R_j \mathcal{R}_k R_j^T))=m(\mathcal{A}^h(\mathcal{R}_{k}))=0.\] On the other hand, $\mathcal{A}^h(I_{2N-4})=\bigoplus_{l=1}^{2N-4}\mathcal{A}^{h}_{\beta_{l},e}$
where $\beta_{l}=1, e>1$, Lemma \ref{hyp-beta=1} tells us that 
$m(\mathcal{A}^{h}_{1,e})=0$ for any $e>1$, then we have
\[
m(\mathcal{A}^h(I_{2N-4}))=0
\]
hence $\mathcal{A}^h(\mathcal{R}_{ess})\geq0$, for any $e >1 $. 
In particular, the strong minimal central configuration is just
the special case with $\lambda=0$.
\end{proof}

In the following, we apply Theorem \ref{thm 3} to the Lagrange configuration, the regular $4$-gon, and regular $(1+3)$-gon configuration to obtain some results.\\

\textbf{Example 1. The Lagrangian orbits}

For the Lagrange central configuration with $\beta \in [0, 9]$, let $\lambda = \frac{\sqrt{9-\beta}}{3} \in \left[0, 1\right]$. The matrix $R$ is given by
\[
\mathcal{R}_{lag,\beta} = \lambda\mathcal{R}_{k}+(1-\lambda)\frac{3}{2}I_{2}\geq\lambda\mathcal{R}_{k}+(1-\lambda)I_{2}.
\]
From Theorem \ref{thm 3}, we obtain  the Morse index of the  planar subsystem associated with the Lagrange configuration is $0$ for any $\beta \in [0, 9]$ and $e \in [0, +\infty)$, i.e.,
\[
m(\mathcal{A}(\mathcal{R}_{lag,\beta},e))=0.
\]

\textbf{Example 2. The regular $4$-gon orbits}
According to \cite{2013estimation}, for the $4$-gon central configuration, suppose $x_1=(0,1),\quad x_2=(-1,0),\quad x_3=(0,-1),\quad x_4=(1,0),$ and the mass $m_i=1$. 
\[
\mathcal{R}_{4\text{-gon}}
= \operatorname{diag}\left(\dfrac{\frac12+2\sqrt{2}}{\frac12+\sqrt{2}},\dfrac{\frac12+2\sqrt{2}}{\frac12+\sqrt{2}},\dfrac{\frac32}{\frac12+\sqrt{2}},\dfrac{3\sqrt{2}}{\frac12+\sqrt{2}}\right)
\]
We can decompose the linear system into two subsystems: $\mathcal{R}_{4-gon} = \mathcal{R}_1 \oplus \mathcal{R}_2$, where
\[
\mathcal{R}_1 =\operatorname{diag}\left(
\frac{\frac12+2\sqrt{2}}{\frac12+\sqrt{2}},
\frac{\frac12+2\sqrt{2}}{\frac12+\sqrt{2}}
\right),
\quad 
\mathcal{R}_2=\operatorname{diag}\left(
\frac{\frac32}{\frac12+\sqrt{2}},
\frac{3\sqrt{2}}{\frac12+\sqrt{2}}
\right).
\]
If we fix $\beta=\beta_1=9-(\frac{27-12\sqrt{2}}{7})^2$, then $\mathcal{R}_2=J_2^T \mathcal{R}_{lag,\beta_{1}}J_2$, hence the subsystem corresponding to $\mathcal{R}_2$ is just a special case of the Lagrangian system with $\beta=\beta_1$. From the above discussion, $m(\mathcal{A}(\mathcal{R}_{lag,\beta},e))=0$, for any $\beta \in [0, 9]$ and $e \in [0, +\infty)$, then 
\[m(\mathcal{A}(\mathcal{R}_{4-gon},e))=m(\mathcal{A}(\mathcal{R}_1,e))+m(\mathcal{A}(\mathcal{R}_2,e)),\; m(\mathcal{A}(\mathcal{R}_2,e))=m(\mathcal{A}(\mathcal{R}_{lag,\beta_1},e))=0\]
Since $R_1> I_2$, by Theorem \ref{thm 3}, let $\lambda=0$, we have $m(\mathcal{A}(\mathcal{R}_{4-gon},e))=0$, for any $e \ge 0$.


\subsection{The regular (1+3)-gon }

We consider the regular $1+3$-gon central configuration, with a unit mass at each vertex of an equilateral triangle and a body of mass $m_c > 0$ at its center.
As shown in \cite{huou2016collision},

\begin{equation}\label{1+3 ess matrix}
    \mathcal{R}_{ess} = \begin{pmatrix}
b+1 & 0 & a & 0 \\
0 & b+1 & 0 & -a \\
a & 0 & \frac{3}{2} & 0 \\
0 & -a & 0 & \frac{3}{2}
\end{pmatrix},
\end{equation}

where $a = \frac{3\sqrt{3m_{c}(3+m_{c})}}{2(1+\sqrt{3}m_{c})}, b = \frac{\sqrt{3}(3+m_{c})}{2(1+\sqrt{3}m_{c})}$. 
The eigenvalues of $\mathcal{R}_{ess}$ (see \cite{huou2016collision}) are 
\begin{equation}
\lambda^{\pm}_{ess} = \frac{1}{2}(1+\sqrt{3}m_{c})^{-1} \left[ \sqrt{3}m_{c} + \frac{3\sqrt{3} + 1}{2} \pm \left( 27(m_{c}^2 + 3m_{c}) + ( \frac{3\sqrt{3} - 1}{2})^2 \right)^{\frac{1}{2}}\right]+1.
\end{equation} and all eigenvalues of $\mathcal{R}_{ess}$ have multiplicity $2$.
That is, 
\begin{equation} \label{1+3 ess}
    \begin{cases}
\lambda^-_{ess} > 1 & \text{if } m_{c} \in (0, \frac{\sqrt{3}}{24})\\
0 < \lambda^-_{ess} < 1 & \text{if } m_c \in (\frac{\sqrt{3}}{24}, \frac{81+64\sqrt{3}}{249})\\
-\frac{1}{8} < \lambda^-_{ess} < 0 & \text{if } m_c \in (\frac{81+64\sqrt{3}}{249}, +\infty).
\end{cases}
\end{equation}

Consequently, the configuration is planar minimal for $0<m_c\leq \frac{81+64\sqrt{3}}{249}$, and is a strong minimizer for $0<m_c<\sqrt3/24$.

\begin{figure}[htbp]
\centering
\includegraphics[width=0.89\textwidth]{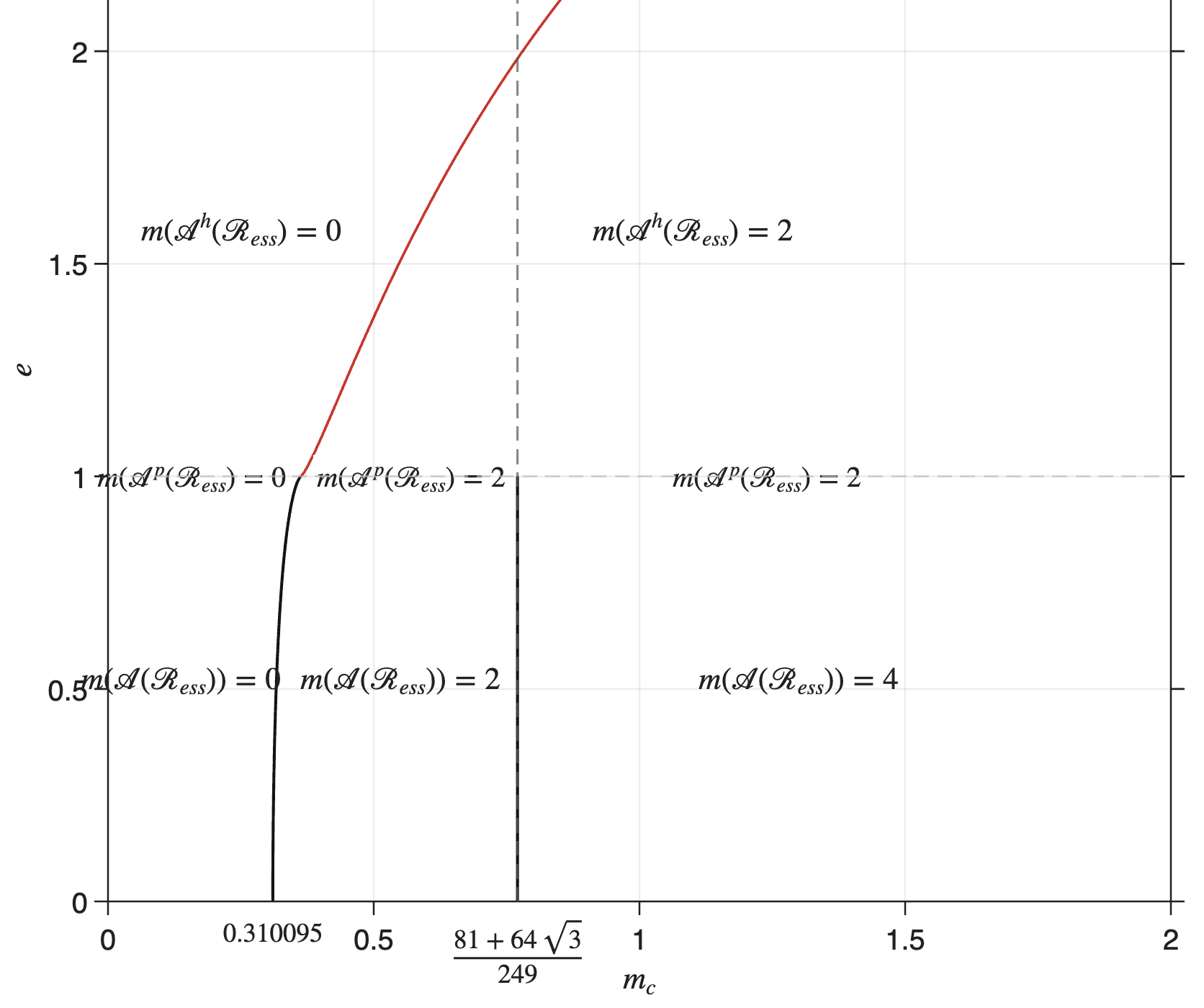}
\caption{Degenerate curves and the Morse index of the essential planar subsystem of the regular $(1+3)$-gon. The black curves represent the $+1$ degeneracy curves, the red curves represent the degeneracy curves of $\mathcal A^h(\mathcal R_{ess})$. }
\label{the (1+3)-gon}
\end{figure}

 A natural question is whether the planar Morse indices of RE, ERE, PRE and HRE generated by a palanar minimal central configuration must be zero. The regular $(1 + 3)$-gon gives counterexamples for RE and ERE. The numerical results in Figure \ref{the (1+3)-gon} suggest the same for PRE and HRE.

First, we apply Theorem \ref{RE morse index}, \ref{min-cen-con} to the regular $(1+3)$-gon RE and obtain the following conclusion.
\begin{thm} \label{(1+3) e=0}
    For the regular $(1+3)$-gon with central mass $m_c>0$, the RE has essential planar Morse index
\begin{equation*}
m(\mathfrak{A}(\mathcal{R}_{ess},0)) =
 \begin{cases}
    0 & \text{if } m_c\in (0,\frac{729+352\sqrt{3}}{4317}],\\
    2 & \text{if } m_c\in (\frac{729+352\sqrt{3}}{4317},\frac{81+64\sqrt{3}}{249}],\\
    4 & \text{if }  m_c\in (\frac{81+64\sqrt{3}}{249}, +\infty).
 \end{cases}
\end{equation*}
In particular, for $\frac{729+352\sqrt{3}}{4317}<m_c\leq \frac{81+64\sqrt{3}}{249}$ the
central configuration is planar minimal, but its RE has morse index $2$.
\end{thm}

\begin{proof}
By Theorem \ref{RE morse index}, \[\mathcal{R}_1=\frac{\mathcal{R}_{ess}-\mathbb{J}\mathcal{R}_{ess}\mathbb{J}}{2}=\begin{pmatrix}
    (b+1)I_2 &0 \\ 0&  \frac{3}{2}I_2
\end{pmatrix},\quad \mathcal{R}_2=\frac{\mathcal{R}_{ess}+\mathbb{J}\mathcal{R}_{ess}\mathbb{J}}{2}=\begin{pmatrix}
    0 &aN \\aN &0
\end{pmatrix}\]
where $N=\begin{pmatrix} 1 & 0 \\0 & -1\end{pmatrix}$, and 
\begin{align*}
    \mathfrak{A}(\mathcal{R}_{ess},0)|_{\hat{V_1}} = \begin{pmatrix}
     3I_4+\mathcal{R}_1 & \mathcal{R}_2\\
     \mathcal{R}_2& -I_4+\mathcal{R}_1
 \end{pmatrix}=\begin{pmatrix}
     (b+4)I_2 &0 & 0 &aN\\
     0 &\frac{9}{2}I_2 &aN &0 \\
      0 &aN &bI_2&0\\
      aN &0 &0 &\frac{1}{2}I_2
 \end{pmatrix}
\end{align*}
admits the direct sum decomposition
\begin{align*}
    \mathfrak{A}(\mathcal{R}_{ess},0)|_{\hat{V_1}} &= \hat{\mathcal{R}}_{1}^{1} \oplus  \hat{\mathcal{R}}_{1}^{2}\\ &=
    \begin{pmatrix}
      (b+4)I_2 &   aN \\ aN &\frac{1}{2}I_2 
    \end{pmatrix} \oplus \begin{pmatrix}
        \frac{9}{2}I_2 &aN\\aN &bI_2
    \end{pmatrix}
\end{align*}  
Clearly, all eigenvalues of $ \hat{\mathcal{R}}_{1}^{1}$, $\hat{\mathcal{R}}_{1}^{2}$ have multiplicity $2$. Direct computation shows that the eigenvalues of $\hat{\mathcal{R}}_{1}^{1}$ are 
\[\lambda_1^{\pm}=\frac{b+\frac{9}{2}\pm\sqrt{(b+\frac{7}{2})^2+4a^2}}{2}\]
 the eigenvalues of $\hat{\mathcal{R}}_{1}^{2}$ are 
\[\lambda_2^{\pm}=\frac{b+\frac{9}{2}\pm\sqrt{(b-\frac{9}{2})^2+4a^2}}{2}\]

Since $a^2<\frac{9b}{2}$ for any $m_{c}\geq 0$, which is equivalent to $\lambda_2^{-}>0$, hence we have $\hat{\mathcal{R}}^{2}_{1}$ is positive. Moreover, $\hat{\mathcal{R}}_{1}^{1}$ is positive if and only if $b>2a^2-4$, i.e. 
\begin{equation} \label{eigen1}
    \begin{cases}
\lambda_1^->0, & \text{if } m_{c}<\frac{729+352\sqrt{3}}{4317}\approx0.310095\\
\lambda_1^-<0,& \text{if } m_{c}>\frac{729+352\sqrt{3}}{4317}\approx0.310095
\end{cases}
\end{equation}
For $k \geq 2$,
\begin{align*}
    &\mathfrak{A}(\mathcal{R}_{ess},0)|_{\hat{V_k}}=\hat{\mathcal{R}}_k^1 \oplus  \hat{\mathcal{R}}_k^2 \\=&\begin{pmatrix}
     [(k+1)^2+b]I_2 & aN\\
     aN & [(k-1)^2+\frac{1}{2}]I_2
 \end{pmatrix} \oplus \begin{pmatrix}
     [(k+1)^2+\frac{1}{2}]I_2 & aN\\
     aN & [(k-1)^2+b]I_2
 \end{pmatrix}.
\end{align*}
The eigenvalues of $\hat{\mathcal{R}}_k^1$, $\hat{\mathcal{R}}_k^2$ are 
\begin{align*}
    \lambda_{k,1}^\pm=\frac{2k^2+b+\frac{5}{2}\pm\sqrt{(4k+b-\frac{1}{2})^2+4a^2}}{2} \\
     \lambda_{k,2}^\pm=\frac{2k^2+b+\frac{5}{2}\pm\sqrt{(4k-b+\frac{1}{2})^2+4a^2}}{2}
\end{align*}
this implies for any $k \geq 2$, $m > 0$,  $\mathfrak{A}(\mathcal{R}_{ess},0)|_{\hat{V_k}}$ is positive. Theorem \ref{RE morse index} shows 
\[
m(\mathcal{A}(\mathcal{R}_{ess},0))=m(\mathcal{R}_{ess})+ \sum_{k=1}^{+\infty} m(\mathfrak{A}(\mathcal{R}_{ess},0)|_{\hat{V_k}})\]
Combining these with \eqref{1+3 ess}, \eqref{eigen1}, we obtain the result.
\end{proof}

\begin{rem}
    For the ERE ($e>0$), when $m_{c}\in(\frac{729+352\sqrt{3}}{4317},\frac{81+64\sqrt{3}}{249}]$, take $e>0$ small enough,
    by the lower semi-continuity of Morse index, we have $m(\mathfrak{A}(\mathcal{R}_{ess},e))\geq m(\mathfrak{A}(\mathcal{R}_{ess},0))=2$, hence for the ERE generated by a minimal central configuration, its Morse index can still be nonzero.
    In view of this, We pose the following question:
\end{rem}
\textbf{Question. } 
Is the Morse index of the ERE associated with any non-degenerate global minimal central configuration zero?
\begin{rem}
 Moeckel's conjecture (see \cite[Problem 16]{albouy2012some}) asks whether every linearly stable planar relative equilibrium arises from a central configuration that is a nondegenerate local minimum
of $U|_{\hat{\mathcal E}}$, hence $\mathcal{M}(a)=0$. Recently, Seamons  \cite{seamons_2026_22683550} gave a computer-assisted nine-body counterexample:
the corresponding relative equilibrium is linearly stable, while the corresponding central configuration is a nondegenerate saddle point with
$\mathcal \mathcal{M}(a)=2$.
\end{rem}
In the following, we apply Theorem \ref{thm 3} to the regular $(1+3)$-gon orbits.

\begin{thm}
  For any $m\in (0,  m_*]$, $m_*\approx 0.2449847$, the regular $(1+3)$-gon satisfy
    \[
    m(\mathcal{A}(\mathcal{R}_{ess}),e)=0, \; \forall e\geq0
    \]
\end{thm}
\begin{proof}
Let $
 T=\frac1{\sqrt2}\begin{pmatrix}I_2&-I_2\\I_2&I_2\end{pmatrix}$, then 
 
\[\hat{\mathcal{R}}_{ess}=T\mathcal R_{ess}T^T=\frac{3}{2}I_4 + a\begin{pmatrix} -N & 0 \\ 0 & N \end{pmatrix} + \gamma \begin{pmatrix} I_2 & I_2 \\ I_2 & I_2 \end{pmatrix}, \quad N=\begin{pmatrix} 1 & 0 \\0 & -1\end{pmatrix}\]
where
\[
a = \frac{3\sqrt{3m(3+m)}}{2(1+\sqrt{3}m)},\;\gamma=\frac{b-\frac{1}{2}}{2},\; b = \frac{\sqrt{3}(3+m)}{2(1+\sqrt{3}m)}.
\]
and $m(\mathcal{A}(\mathcal{R}_{ess}),e)=m(\mathcal{A}(\hat{\mathcal{R}}_{ess}),e), e\geq 0$

Let $\mathcal{R}_{k}= diag (3, 0)$ and $ \bar {\mathcal{R}}_{k}=diag (0,3)=R(\pi/2)\mathcal R_kR(\pi/2)^T$. Apply Theorem \ref{thm 3} with $\theta_1=\pi/2$ and $\theta_2=0$, direct computation yields
\begin{equation} \lb{matric}
\begin{split}
\hat{\mathcal{R}}_{ess}-\lambda \begin{pmatrix} \bar {\mathcal{R}}_{k} & 0 \\0 & \mathcal{R}_{k}\end{pmatrix} & =
\begin{pmatrix}
\frac{3}{2} - a + \gamma & 0 & \gamma & 0 \\
0 & \frac{3}{2} + a + \gamma - 3\lambda & 0 & \gamma \\
\gamma & 0 & \frac{3}{2} + a + \gamma - 3\lambda & 0 \\
0 & \gamma & 0 & \frac{3}{2} - a + \gamma
\end{pmatrix}\\
& = \begin{pmatrix} \gamma - t & \gamma \\ \gamma & \gamma+t+3s \end{pmatrix} \diamond \begin{pmatrix} \gamma+t+3s & \gamma \\ \gamma & \gamma - t \end{pmatrix}
\end{split}
\end{equation}
where $t=a-\frac{3}{2}$, $s=1-\lambda \in [0,1]$

Since the two matrices on the right-hand side of Equation (\ref{matric}) are similar, according to the condition of Theorem \ref{thm 3}, it suffices to prove that the matrix 
\[
M = \begin{pmatrix} \gamma - t & \gamma \\ \gamma & \gamma+t+3s \end{pmatrix} \geq sI_{2} 
\]
for some $s\in [0,1]$.  Given that $\text{tr}(M-sI_2) = 2\gamma+s > 0$, it reduces to ensuring that 
\begin{align*}
      \det(M-sI_2) & = (\gamma - t-s)(\gamma+t+2s)-\gamma^2   \\
      &= -2s^2+(\gamma-3t)s-t^2 \geq 0
\end{align*}
for some $s\in [0,1]$.
\[ \Delta=(\gamma-(3-2\sqrt{2})t)(\gamma-(3+2\sqrt{2})t)\]

For $m>0$, a direct calculation shows that $\Delta\geq0$ if and only if $0< m \leq m_*$, $m_*\approx 0.2449847$. Moreover, for  $0< m \leq m_*$, $s_-(m):=\frac{\gamma-3t-\sqrt{\Delta}}{4}\in [0,1]$. Taking $s=s_-(m)$, we have $\det(M-sI)=0$, $\text{tr}(M-sI)>0$. Hence $M\geq sI_2$. When $m=m_*$, $s_*=\frac{\sqrt{2}}{2}t(m_*)\approx 0.0893543$, $\lambda_*=1-s_*\approx 0.9106457$. Consequently, for $m\in (0,  m_*]$, the Morse index of the  planar subsystem associated with the regular $(1+3)$-gon configuration is $0$ for $\forall e\in[0,\infty)$.

\end{proof}

Figure \ref{the (1+3)-gon} shows the numerical results for the essential planar Morse index of PRE and HRE arising from the regular $1+3$-gon central configuration. The figure indicates that both PRE and HRE generated by planar minimal central configurations have a region where the Morse index is nonzero. The numerical details are given in Appendix B.

\vspace{2mm}

\appendix

\vspace{2mm}

\section{A quick recap of the Maslov index}\label{sec:app-Maslov}

In this section, we briefly recall the definition and the basic properties of the Maslov index. Our basic references are \cite{CLM} and \cite{RS1} and references therein.

In the standard symplectic space $(\mathbb{R}^{2k},\omega)$ a Lagrangian subspace
is a linear subspace $L$ such that $L=L^\omega$ where $L^\omega$ denotes the symplectic orthogonal. We denote by $\Lambda(k)$ the set of all Lagrangian subspaces and we recall that $\Lambda(k)$ is a  compact and connected $k(k+1)/2$-dimensional smooth submanifold   of the Grassmannian of the $k$-dimensional subspaces of $\mathbb{R}^{2k}$.


\subsection{An axiomatic definition}

Given  two continuous paths of Lagrangian subspaces $t\mapsto L_1(t)$ and $t \mapsto L_2(t)$ with  $t\in[a,b]$, it is possible to define an integer-valued homotopy invariant known as {\bf  Maslov index for Lagrangian paths} and denoted by $\mu(L_1,L_2; [a, b])$. This  invariant is uniquely determined by a set of axioms listed as Property I to VII below. (For further details, we refer the interested reader to \cite{CLM} and references therein).

\textbf{Property I. (Reparametrization invariance) }
Let $\vr:[c,d]\rightarrow [a,b]$ be a continuous and piecewise smooth function satisfying $\vr(c)=a$, $\vr(d)=b$, then
 \begin{equation*}
\mu(L_1(t), L_2(t); [a,b])=\mu(L_1(\vr(\tau)), L_2(\vr(\tau));[c,d]).
\end{equation*}

\textbf{Property II. (Homotopy invariant with end points)} If two continuous
families of Lagrangian paths $(s,t) \mapsto L_1(s,t)$ and $(s,t)\mapsto L_2(s,t)$,
with $(s,t)\in [0,1] \times [a,b]$ satisfy the following property
$
\dim\big(L_1(s,a)\cap L_2(s,a)\big)=C_1,\; \dim(L_1(s,b)\cap L_2(s,b)) = C_2
$
for $\forall s \in[0,1]$ where $C_1, C_2$ are two constants integers,  then
\begin{equation*}
\mu(L_1(0,t), L_2(0,t))=\mu(L_1(1,t),L_2(1,t)).
\end{equation*}

\textbf{Property III. (Path additivity)}  If $a<c<b$, then
\begin{equation*}
\mu(L_1(t),L_2(t))=\mu(L_1(t),L_2(t); [a,c])+\mu(L_1(t),L_2(t); [c,b]).
\label{adp1.3}
\end{equation*}

\textbf{Property IV. (Symplectic invariance)} Let $\gamma \in C^0([a,b], \Sp(2k))$. Then 
\begin{equation*}
\mu(L_1(t),L_2(t); [a,b])=\mu(\ga(t)L_1(t), \ga(t)L_2(t); [a,b]).
\end{equation*}

\textbf{Property V. (Symplectic additivity)} For $i=1,2$ let $(W_i, \omega_i)$ be  two symplectic spaces and we assume that  $L_i \in  C^0([a,b], \Lambda(W_1))$ and $\hat{L}_i \in  C^0([a,b], \Lambda(W_2))$ for $i =1, 2$.  Then
\begin{equation*}
\mu(L_1(t)\oplus \hat{L}_1(t),L_2(t)\oplus \hat{L}_2(t); [a,b])= \mu(L_1(t),L_2(t))+
\mu(\hat{L}_1(t),\hat{L}_2(t); [a,b]).
\end{equation*}

\textbf{Property VI. (Symmetry)} For $i=1,2$ we let  $L_i \in  C^0([a,b],\Lambda(k))$. Then
\begin{equation*}  \mu(L_1(t), L_2(t); [a,b])= \dim L_1(a)\cap L_2(a)-\dim L_1(b)\cap L_2(b)  -\mu(L_2(t),L_1(t)).
\end{equation*}

\textbf{Property VII (Monotone property)}   For $j=1,2$, let $L_j(t)=\gamma_j(t)\,V$, where
\[
\begin{cases}
\dot \gamma_j(t)=JB_j(t)\gamma_j(t)\\
\ga_j(a)=I_{2k}.
\end{cases}
\]
If $B_1(t)\ge B_2(t)$ meaning that the quadratic form associated to $B_1(t)-B_2(t)$ is positive semidefinite, then for any $V_0,V_1\in \Lambda(k)$, we get
\begin{equation*}
 \mu(V_0, \gamma_1(t)V_1;[a,b])\ge  \mu(V_0, \gamma_2(t)V_1;[a,b]).
       \end{equation*}
Here is the additional property of Maslov index:

    \textbf{Property (Nullity)}  For a path of Lagrangian pairs $(L_1(t), L_2(t))$, $a \le t \le b$,  if $\dim (L_1(t) \cap L_2(t))$ is independent of $t$, and $L_1(t) \cap L_2(t)$ varies continuously, then \[\mu(L_1(t),L_2(t); [a,b])=0.\]


\subsection{Crossing forms and the Maslov index}

An efficient way to compute  the Maslov index is through the crossing forms introduced in \cite{RS1}.  For simplicity and since it is  enough for our purpose, we only briefly recall this procedure for the computation of the Maslov index for a path of Lagrangian subspaces with respect to a fixed Lagrangian subspace.

Let $\Lambda(t)$ be a
$ C^1$-curve of Lagrangian subspaces with $\Lambda(0)=\Lambda$ and
let $V$ be a fixed Lagrangian subspace which is transversal to
$\Lambda$. For $v\in \Lambda$ and for small $t$, we define $w(t)\in V$ by requiring that $v+w(t)\in \Lambda(t)$. Then it is easy to check that
the  quadratic form  $Q$ defined by
\begin{equation}
Q(v)=\left.\dfrac{d}{dt}\right|_{t=0}\omega (v,w(t))
 \end{equation} is
independent of the choice of $V$ (cf.\cite{RS1} for further details). Now, given a Lagrangian subspace $W$, we say that $t$ is a {\bf crossing instant} of the path $t\mapsto \Lambda(t)$ with $W$ if $\dim\big(\Lambda(t)\cap W) \ge 1$.   At each crossing, we define  the {\bf crossing form} as follows
 \begin{equation}
 \Gamma(\Lambda(t),W,t)=Q|_{\Lambda(t)\cap W}
 \end{equation}
and we say that a crossing is  {\bf  regular} if the crossing
form is non-degenerate.
\begin{rem}
It is worth observing that in applications, the Lagrangian path $t\mapsto \Lambda(t)$ is usually defined pointwise  by $\Lambda(t)= \gamma(t)\, L$ where $t \mapsto \gamma(t)$ is a path of symplectic matrices corresponding to the fundamental solution of a Hamiltonian system. In this case the crossing form can be explicitly written in terms of the entries of the path $\gamma$. In fact, if the path is given by $\Lambda(t)=\gamma(t)\,L$ with $\gamma(t)\in \Sp(2k)$ and
$L\in Lag(k)$, then the crossing form is equal to
\[
\langle -\gamma(t)^TJ\dot{\gamma}(t)v,v\rangle \qquad \textrm{ for  } v\in
\gamma(t)^{-1}(\Lambda(t)\cap W)
\]
where $\langle\cdot, \cdot\rangle $ denotes the standard inner product of
$\mathbb{R}^{2k}$.
\end{rem}
Assuming that $t\mapsto \Lambda(t)$ is a regular path, meaning that each crossing
with $W$ is regular, the authors of \cite{LZ} proved that  the Maslov index can be computed as follows
\begin{equation}\label{eq:CLM-index}
 \mu(W,\Lambda(t);[a,b])=m^{+}(\Gamma(\Lambda(a),W,a))+\sum_{a<t<b}  \text{sgn}
(\Gamma(\Lambda(t),W,t))-m^-(\Gamma(\Lambda(b),W,b)),
\end{equation}
where the sum runs over all crossings $t\in(a,b)$ and where $m^{+},m^{-}$ denote the dimension of  positive and negative spectral subspaces whilst $\text{sgn}=m^{+}-m^{-} $ denote the signature.
\begin{rem}
We observe that by a sufficiently small perturbation a $ C^1$-path of
Lagrangian subspaces with fixed end points is regular.
\end{rem}
In several interesting cases, for instance in the case of Lagrangian systems satisfying the classical Legendre convexity condition, the curve of Lagrangian subspaces induced by the action of the phase flow of the corresponding Hamiltonian system on a fixed Lagrangian subspace is a  \textbf{plus curve} with respect to the Dirichlet Lagrangian subspace $V_d$. This means that the local contribution to the Maslov index is provided by the dimension of the intersection of the path with respect to $V_d$. So, in this specific case, we get that Equation~\eqref{eq:CLM-index} reduces to the following
\begin{equation*}
\mu(V_{d} ,\Lambda(t);[a,b])=\text{dim}(\Lambda(a)\cap V_{d} )+\sum_{a<t<b} \text{dim}(\Lambda(t)\cap V_{d} ).
\end{equation*}
For more details we refer the interested reader to
\cite{RS1}, \cite{huou2016collision}.

\subsection{Triple index and H\"ormander index}\label{A.3}

We now recall the triple index and the H\"ormander index, and their relation. Our main reference is \cite{zhou2018hormander}.

Let \(\alpha, \beta, \delta\) be isotropic subspaces of \((\mathbb{R}^{2n}, \omega)\). Define the quadratic form
\[
Q = Q(\alpha, \beta; \delta) : \alpha \cap (\beta + \delta) \to \mathbb{R}
\]
by
\[
Q(x_1, x_2) = \omega(y_1, z_2),
\]
where \(x_j \in \alpha \cap (\beta + \delta)\) is decomposed as \(x_j = y_j + z_j\) with \(y_j \in \beta\), \(z_j \in \delta\) (\(j = 1, 2\)). This is well defined; see \cite[Lemma 3.3]{zhou2018hormander}.

If \(\alpha, \beta, \delta\) are Lagrangian, then \cite[Lemma 3.3]{zhou2018hormander} shows
\[
\ker Q(\alpha, \beta; \delta) = \alpha \cap \beta + \alpha \cap \delta.
\]

\begin{defi}
   Let \(\alpha, \beta, \kappa \in \Lambda (n)\). The \textbf{triple index} of \((\alpha, \beta, \kappa)\) is
\[
\iota(\alpha, \beta, \kappa) = m^- (Q(\alpha, \delta; \beta)) + m^- (Q(\beta, \delta; \kappa)) - m^- (Q(\alpha, \delta; \kappa)),
\]
where \(\delta \in \Lambda (n)\) is any Lagrangian satisfying
\[
\delta \cap \alpha = \delta \cap \beta = \delta \cap \kappa = \{0\}.
\]
The right-hand side is independent of the choice of \(\delta\). 
\end{defi} 

A more direct expression is given in \cite[Lemma 3.13]{zhou2018hormander}:
\[
\iota(\alpha, \beta, \kappa) = m^+ (Q(\alpha, \beta; \kappa)) + \dim(\alpha \cap \kappa) - \dim(\alpha \cap \beta \cap \kappa),
\]
where \(m^+(\cdot)\) denotes the positive index of inertia. In particular, for any $\alpha,\beta \in \Lambda (n)$, we have \cite[Corollary 3.14]{zhou2018hormander}
\[
\iota(\alpha,\alpha,\beta)=\iota(\beta,\alpha,\alpha)=0,
\quad
\iota(\alpha,\beta,\alpha) =n-\dim(\alpha\cap\beta).
\]

We now turn to the H\"ormander index, which measures the change of Maslov index when the reference Lagrangian is varied.

Let \(V_0, V_1, L_0, L_1 \in \Lambda (n)\) and
\[
L \in \mathcal{C}^0([0, 1], \Lambda (n)), \quad L(0) = L_0, \quad L(1) = L_1,
\]
\[
V \in \mathcal{C}^0([0, 1], \Lambda (n)), \quad V(0) = V_0, \quad V(1) = V_1.
\]

\begin{defi}
 The \textbf{H\"ormander index} is
\begin{align*}
    s(L_0, L_1; V_0, V_1)& = \mu(V_1, L(t); t \in [0, 1]) - \mu(V_0, L(t); t \in [0, 1])\\
&= \mu(V(t), L_1; t \in [0, 1]) - \mu(V(t), L_0; t \in [0, 1]).
\end{align*}

\end{defi}
By homotopy invariance, this does not depend on the particular paths \(L, V\) connecting the endpoints; see \cite{RS1}.

For four given Lagrangian subspaces $\lambda_1, \lambda_2, \kappa_1, \kappa_2 \in \Lambda (n)$, Theorem 1.1 of \cite{zhou2018hormander} gives an efficient way to compute the H\"ormander index $s(\lambda_1, \lambda_2; \kappa_1, \kappa_2)$ by 
\[
s(\lambda_1, \lambda_2; \kappa_1, \kappa_2) = \iota(\lambda_1, \lambda_2, \kappa_2) - \iota(\lambda_1, \lambda_2, \kappa_1) = \iota(\lambda_1, \kappa_1, \kappa_2) - \iota(\lambda_2, \kappa_1, \kappa_2).
\]

Moreover, the triple index is symplectically invariant: for \(\alpha, \beta, \kappa \in \Lambda (n)\) and \(\phi \in \mathrm{Sp}(2n, \mathbb{R})\),
\[
\iota(\phi\alpha, \phi\beta, \phi\kappa) = \iota(\alpha, \beta, \kappa).
\]

\section{Numerical Illustration}
This appendix details the numerical procedure for Figures \ref{picture of dege-curves} and \ref{the (1+3)-gon}. We first discuss the spatial system  (Figure \ref{picture of dege-curves}) and then the essential planar system of the regular $(1+3)$-gon (Figure \ref{the (1+3)-gon}). 

\textbf{1. The spatial system (Figure \ref{picture of dege-curves})}

 For elliptic case $0\leq e<1$, let $\Phi_{\beta,e}(\theta)$ be the fundamental matrix of \eqref{dec spatial system}. The Sturm-Liouville operator \eqref{spatial operator} associated with \eqref{dec spatial system} admits a nonzero solution $ x\in \mathcal{D}(2\pi,\pm1)$ if and only if $\det(\Phi_{\beta,e}(2\pi)\mp I_2)=0$. Let $\lambda_j(\beta,e)$ be the eigenvalues of
$\Phi_{\beta,e}(2\pi)$, and define
\[
d_\pm(\beta,e):=\min_j|\lambda_j(\beta,e)\mp1|.
\]
Then $d_\pm(\beta,e)=0$ characterizes the $\pm1$ degenerate curves. For each fixed $e$, a computed value of $\beta$ is identified as an approximate $\pm1$ degeneracy value whenever $d_{\pm}(\beta,e)<2\times10^{-6}$.

For hyperbolic case $e>1$, let $\hat{\xi}^{h}_{\beta,e}(\tau_{2},-T)$ be the fundamental matrix satisfying
\begin{equation} \label{hyp-spatial-ini}
\frac{d\hat{\xi}^{h}_{\beta,e}}{d\tau_{2}}(\tau_{2},-T)=J\hat{\mathcal{B}}^{h}_{\beta,e}(\tau_{2})\hat{\xi}^{h}_{\beta,e}(\tau_{2},-T),\;\;\hat{\xi}^{h}_{\beta,e}(-T,-T)=I_{2}
\end{equation}
where \[\hat{\mathcal{B}}^{h}_{\beta,e}(\tau_2)= \left( \begin{array}{cc} 1 & 0 \\ 0 & \frac{3}{4}q_{e}^2(\tau_2)-\frac{1}{4}(e^2-1)-q_{e}(\tau_{2})\beta \end{array} \right)\]
The Sturm-Liouville operator corresponding to Hamiltonian system \eqref{hyp-spa-blow-2} is
\bea
\mathcal{A}^{h}_{\beta,e} = -\frac{d^2}{d\tau_2^2} - \frac{3}{4} q_{e}(\tau_2)^2+\frac{1}{4}(e^2-1)+q_{e}(\tau_{2})\beta,
\eea

By Morse index theorem \ref{index thm 1},
\[m(\mathcal{A}^{h}_{\beta,e})=\lim_{T\to +\infty}\mu(V_d,\hat{\xi}^{h}_{\beta,e}(\tau_2,-T)V_d,\tau_2 \in [-T,T])-1\]

Suppose $\hat{\xi}^{h}_{\beta,e}(\tau_{2},-T)V_d = \mathrm{Span}\{z(\tau_2,-T)\}$, where $z(\tau_2,-T)=(y(\tau_2,-T),x(\tau_2,-T))$ satisfies equation \eqref{hyp-spatial-ini} and $z(-T,-T)=(1,0)^T$. According to Lemma \ref{non-decrea} and $P\equiv1$, $\nu(\mathcal{A}^{h}_{\beta,e})\leq1$ and the crossing form is positive. We define
\begin{align*}
    I_T(\beta,e) &:=\# \{\tau_2 \in [-T,T) : V_d \cap \hat{\xi}^{h}_{\beta,e}(\tau_2,-T)V_d \neq \{0\}\}-1\\& = \# \{\tau_2 \in [-T,T) : x(\tau_2,-T)= 0\}-1.
\end{align*}

Since $q_e(\tau_2)= O(e^{-\sqrt{e^2-1}|\tau_2|})$ as $|\tau_2|\to\infty$, we start with $T_0 = \max\{ 8,\frac{22}{\sqrt{e^2-1}}\}$, such that $e^{-\sqrt{e^2-1}T_0}\leq e^{-22}$. The interval length is considered numerically stable if the following conditions hold: the index $I_T(\beta,e)$ at $ \beta=-20,2$ is constant, the number of degenerate values $\beta$ is unchanged when evaluated at $1.5T$ and $T$, and $\max_{j} |\beta_j^{(1.5T)}(e)-\beta_j^{(T)}(e)|< 5\times10^{-6}$. For fixed $e>1$, denote the jump points of
$I_T(\cdot,e)$ by $\beta_j^{(T)}(e)$.
We use these points to approximate the degeneracy values $\beta_j(e)$.
    Moreover, based on \cite{CHARDARD20111334}, to prevent numerical instability caused by the exponential growth or decay of solutions, we segment the integration interval and perform an "economy QR" algorithm in MATLAB  at the end of each segment which does not change the Maslov index.
    
Indeed, in general, let $Z_j\in\mathbb R^{2n\times n}$ be a Lagrangian frame at $\tau_j$,  $\text{rank } Z_j=n$ and let $Z_j=Q_jR_j$ be its QR decomposition, where $Q_j^TQ_j=I_n$ and $R_j \in GL(n,\mathbb R)$ is an invertible upper triangular matrix. Then, we have $\text{Ran }Q_j=\text{Ran }Z_j$. Let $\Phi(\tau,\tau_j)$ be the fundamental matrix,
\[
\tilde Z(\tau)=\Phi(\tau,\tau_j)Q_j=\Phi(\tau,\tau_j)Z_jR_j^{-1}=Z(\tau)R_j^{-1}
\]
Since $R_j^{-1}$ is invertible, $\text{Ran }\tilde Z(\tau) = \text{Ran }Z(\tau)$, hence, the QR algorithm preserves the Lagrangian path, and thus the Maslov index is invariant.

\textbf{2. The regular $(1+3)$-gon (Figure \ref{the (1+3)-gon})}

For $0\le e<1$, the numerical method is analogous to the elliptic case in Figure \ref{picture of dege-curves}, so we omit the details.

For $e>1$, let $\gamma_{m,e}(\tau_2,-T)$ satisfy
 \[ \frac{d}{d\tau_2}\gamma_{m,e}(\tau_2,-T)
=
J\tilde{\mathcal B}^{h}_{m,e}(\tau_2) \gamma_{m,e}(\tau_2,-T),
\quad
\gamma_{m,e}(-T,-T) =I_8\]
where
\[\tilde{\mathcal{B}}^{h}_{m,e}= \left( \begin{array}{cccc} I_4 & \frac{Q_{e}}{2}I_4-q_{e}\mathbb{J}_{2} \\
\frac{Q_{e}}{2}I_{4}+q_{e}\mathbb{J}_{2} & q_{e}^2I_{4}-q_{e}\mathcal{R}_{(1+3)-gon} \end{array}\right)\]
where $\mathcal{R}_{(1+3)-gon}$ is given by \eqref{1+3 ess matrix}. Denote $Z_{m,e}(\tau_2,-T):=\gamma_{m,e}(\tau_2,-T)V_d=(X_{m,e}(\tau_2,-T),Y_{m,e}(\tau_2,-T))^T\in\mathbb{R}^{8\times4}$  and $Z_{m,e}(-T,-T) =\begin{pmatrix}
I_4\\
0
\end{pmatrix}$, according to \cite{CHARDARD20111334}, define unitary matrix
\[
W_{m,e}(\tau_2):=(X_{m,e}(\tau_2,-T)+iY_{m,e}(\tau_2,-T))(X_{m,e}(\tau_2,-T)-iY_{m,e}(\tau_2,-T))^{-1}.
\]
and denote the 4 eigenvalues of $W_{m,e}(\tau_2)$ by $e^{i\theta_j(\tau_2)}$ for $j=1,2,3,4$, 
$\dim(V_d \cap \gamma_{m,e}(\tau_2,-T)V_d)=k$ at $\tau_2$ if and only if $W_{m,e}(\tau_2)$ has the eigenvalue $1$ with multiplicity $k$, that is $\theta_j(\tau_2) \in 2\pi \mathbb{Z}$. 

For fixed $e > 1$, define $N_T(m,e) = \mu( V_d, \gamma_{m,e}(\tau_2,-T)V_d; \tau_2\in[-T,T])-4$, we compute it by counting the crossings of the four
eigenphases through $2\pi\mathbb{Z}$, with multiplicity.

 We mark the values of $m$ at which $N_T(m,e)$ changes and record the corresponding $N_T(m,e)$ for each region. Moreover, $T_0= \max\{20,\frac{40}{\sqrt{e^2-1}}\}$ and QR algorithm is likewise applied.

For $e=1$, we apply the same QR algorithm to the essential part of \eqref{blow-1} and count the crossings
with $V_d$ for $-T<\tau_1<T$. 

\hfill\newline
\noindent{\bf Acknowledgements.}
X.Hu and C.Zhang are partially supported by the Taishan Scholars Climbing Program of Shandong Province (Grant number: TSPD20240802). Y.Ou is supported by the National Natural Science Foundation of China (Grant number: 12371192), the Young Taishan Scholars Program of Shandong Province (Grant number: tsqn202312055), and the Qilu Young Scholar Program of Shandong University. G. Yu is supported by the NSFC (No. 12671224), Nankai Zhide Fundation and the Fundamental Research Funds for the Central Universities.

 AI tools were used for language polishing and to assist
in checking the manuscript. The ideas and results presented
in this paper are the authors' own. The authors take full
responsibility for the content of this paper.
\bibliographystyle{abbrv}
\bibliography{ref_singular}

\end{document}